\documentclass[11pt,reqno,fleqn]{amsart}

\usepackage{cmap}
\usepackage[T1]{fontenc}
\usepackage[utf8]{inputenc}
\usepackage{amsmath,amssymb,amsthm,mathtools}
\usepackage{bm}
\usepackage{graphicx}
\usepackage{lmodern}
\usepackage{enumitem}
\usepackage[numbers,sort&compress]{natbib}

\usepackage{xcolor}
\definecolor{DarkSlateGrey}{rgb}{0.18,0.31,0.31}
\usepackage{hyperref}
\hypersetup{
  colorlinks=true,
  linkcolor=DarkSlateGrey,
  citecolor=DarkSlateGrey,
  urlcolor=DarkSlateGrey,
  pdftitle={Sharp maximal estimates for the Zakharov-Kuznetsov group and applications to fractional dispersive equations},
  pdfauthor={Ailton C. Nascimento},
  pdfsubject={Sharp maximal estimates and local well-posedness for fractional dispersive equations},
  pdfkeywords={Zakharov-Kuznetsov equation, Benjamin-Ono equation, maximal estimates, Strichartz estimates, local smoothing, local well-posedness}
}

\usepackage{aliascnt}
\usepackage[nameinlink,capitalise,noabbrev]{cleveref}

\newtheorem{theorem}{Theorem}[section]
\newaliascnt{proposition}{theorem}
\newtheorem{proposition}[proposition]{Proposition}
\aliascntresetthe{proposition}
\newaliascnt{lemma}{theorem}
\newtheorem{lemma}[lemma]{Lemma}
\aliascntresetthe{lemma}
\newaliascnt{corollary}{theorem}
\newtheorem{corollary}[corollary]{Corollary}
\aliascntresetthe{corollary}
\newaliascnt{claim}{theorem}

\aliascntresetthe{claim}
\theoremstyle{definition}
\newaliascnt{definition}{theorem}

\aliascntresetthe{definition}
\theoremstyle{remark}
\newaliascnt{remark}{theorem}
\newtheorem{remark}[remark]{Remark}
\aliascntresetthe{remark}
\numberwithin{equation}{section}

\newcommand{\R}{\mathbb R}
\newcommand{\Z}{\mathbb Z}

\newcommand{\supp}{\operatorname{supp}}
\newcommand{\sgn}{\operatorname{sgn}}
\newcommand{\Op}{\operatorname{Op}}
\newcommand{\dd}{\,d}
\newcommand{\eps}{\varepsilon}

\newcommand{\N}{\mathbb N}
\newcommand{\D}{\mathbb D}

\newcommand{\wh}{\widehat}
\newcommand{\wt}{\widetilde}
\newcommand{\la}{\langle}
\newcommand{\ra}{\rangle}
\newcommand{\dal}{\delta_\alpha}
\newcommand{\nal}{\nu_\alpha}
\newcommand{\Ann}{\mathcal A}
\usepackage[a4paper,hmargin=2.5cm,vmargin=3cm]{geometry}
\newcommand{\ack}[1]{\section*{Acknowledgments}#1}
\newcommand{\funding}[1]{\section*{Funding}#1}
\newcommand{\data}[1]{\section*{Data availability}\begingroup\raggedright\setlength{\parindent}{1.2em}#1\par\endgroup}

\begin{document}

\title[Sharp maximal estimates for the Zakharov--Kuznetsov group]
  {Sharp maximal estimates for the\\
   Zakharov--Kuznetsov group and applications\\
   to fractional dispersive equations}

\author{Ailton C. Nascimento}
\address{Departamento de Matem\'atica, Universidade Federal do Piau\'i,
Campus Universit\'ario Ministro Petr\^onio Portella, Ininga, Teresina, PI, 64049-550, Brazil}
\email{ailton.nascimento@ufpi.edu.br}

\subjclass[2020]{Primary 35Q53; Secondary 35A01, 35B30, 35B65, 42B20}

\keywords{\raggedright Zakharov--Kuznetsov equation, Benjamin--Ono equation,
maximal estimates, Strichartz estimates, local smoothing, local well-posedness}

\begin{abstract}
Linares and Ramos conjectured that the planar Zakharov--Kuznetsov
group maps $H^s(\R^2)$ into $L^3_xL^\infty_{y,t}$ on a unit time
interval for every $s>2/3$. We prove the estimate at $s=2/3$.
For $2<p<4$ we show that the sharp Sobolev index for the
$L^p_xL^\infty_{y,t}$ estimate is
$\max\{1-1/p,\,2/p-1/4\}$. For $4\le p<\infty$ the critical
index $1-1/p$ was already known. We prove the estimate at the
critical index for every $2<p<\infty$.
The condition $s\ge1-1/p$ comes from the initial trace.
For $p<12/5$ a wave packet concentrated near a line of vanishing
curvature forces the stronger condition $s\ge2/p-1/4$.
The same transition occurs for the fractional phases
$\xi(\eta^2+|\xi|^\alpha)$, $1\le\alpha\le2$. For these phases
we determine the sharp dependence of the maximal and Strichartz
estimates on frequency and on the length of the time interval.
We apply the estimates to the dispersion-generalized
Benjamin--Ono--Zakharov--Kuznetsov equations with phases
$\xi(\eta^2\pm|\xi|^\alpha)$ and nonlinearity $u\partial_xu$.
For the plus sign we prove local well-posedness in
$H^{\alpha\ell,2\ell}$ for $1\le\alpha<4/3$ and
$\ell>3(4-\alpha)/(8\alpha)$. For the minus sign we obtain
local well-posedness in $H^s$ for $1\le\alpha<2$ and $s>2-3\alpha/4$.
\end{abstract}

\maketitle

\section{Introduction}
\label{sec:intro}

Consider a long ion-acoustic wave travelling along a uniform
magnetic field in a plasma. In a frame moving with the wave, let
$x$ denote the coordinate along the field and $y$ a transverse
coordinate. In suitable units the Zakharov--Kuznetsov (ZK)
equation reads
\[
 u_t+uu_x+u_{xxx}+u_{xyy}=0.
\]
For a wave independent of $y$ this is the Korteweg--de Vries
equation. For a wave of finite transverse extent, the mixed
derivative $u_{xyy}$ allows the profile to spread also in $y$. Zakharov and Kuznetsov
\cite{ZakharovKuznetsov1974} proposed the equation for a
magnetized plasma. Lannes, Linares and Saut
\cite{LannesLinaresSaut2013} justified the long-wave approximation
starting from the Euler--Poisson system.

Suppose we record, at each fixed $x$, the largest amplitude
attained anywhere on the transverse line during a given time
interval. The peaks at two different values of $x$ may occur at
different times. In particular, a single travelling pulse can
contribute to the record over a long interval in $x$, even if
it remains sharply localized at each instant. How much regularity
of the initial profile is needed to control this record for the
linear evolution? The conjecture of Linares and Ramos
\cite[Conjecture~4.1]{LinaresRamos2021} concerns its $L^3_x$ norm.

\subsection{The planar maximal estimate}
\label{subsec:linear-results}

Let $U(t)$ denote the group associated with the linear
Zakharov--Kuznetsov equation on $\R^2$,
\[
 \wh{U(t)u_0}(\xi,\eta)
 = e^{it\xi(\xi^2+\eta^2)}\,\wh u_0(\xi,\eta).
\]
Following Linares and Ramos \cite{LinaresRamos2021}, we ask
which pairs $(p,s)$ satisfy the maximal estimate
\begin{equation}\label{eq:zk-question}
 \|U(t)u_0\|_{L^p_xL^\infty_{y,T}}\lesssim\|u_0\|_s,
 \qquad \|u_0\|_s=\|\langle\nabla\rangle^su_0\|_2,\quad 0<T\le1.
\end{equation}
Here $L^\infty_{y,T}$ denotes the essential supremum over
$\R_y\times[0,T]$. We use $L^r_T$ for integration in time.

Faminskii \cite{Faminskii1995} proved \eqref{eq:zk-question}
for $p=2$ and $s>3/4$. Linares and Pastor \cite{LinaresPastor2009}
obtained the same range of $s$ at $p=4$. Interpolation with
the Sobolev bound $\|U(t)u_0\|_{L^\infty_{x,y,T}}\lesssim_\eps
\|u_0\|_{1+\eps}$ gives $s>1-1/p$ for $p>4$. Farah, Linares
and Pastor \cite[Proposition~2.2(i)]{FarahLinaresPastor2012}
used this argument for $p=k/2$ with $k>8$. Linares and Ramos
\cite[Theorem~1.2]{LinaresRamos2021} stated the full range
$p\ge4$. The initial trace forces $s\ge1-1/p$ for every
$2\le p<\infty$ by \cite[Proposition~1.1]{LinaresRamos2021}.
Thus for $4\le p<\infty$ the remaining issue was equality.

For $2<p<4$, interpolation between $p=2$ and $p=4$ gives
$s>3/4$. At $p=3$ the necessary condition from the initial
trace is $s\ge2/3$. Linares and Ramos
\cite[Conjecture~4.1]{LinaresRamos2021} conjectured that
\eqref{eq:zk-question} holds for $p=3$ and every $s>2/3$.
For $2<p<3$ they left open whether the trace condition
continues to give the critical index or whether the index
rises to $3/4$ as $p\downarrow2$. We prove
\begin{equation}\label{eq:zk-answer}
 \|U(t)u_0\|_{L^p_xL^\infty_{y,T}}\lesssim_p\|u_0\|_{s(p)},
 \qquad
 s(p)=\max\left\{1-\frac1p,\frac2p-\frac14\right\},
 \qquad 2<p<\infty .
\end{equation}
Neither exponent can be lowered where it dominates. In particular,
\eqref{eq:zk-answer} proves the conjecture and includes $s=2/3$
at $p=3$. For $2<p<3$ the trace condition suffices down to
$p=12/5$. Below $12/5$ the index is $2/p-1/4$ and increases
to $3/4$ as $p\downarrow2$. For $4\le p<\infty$ we obtain
the endpoint $s=1-1/p$.

Why does $p=3$ arise in the nonlinear theory? In the quartic
generalized ZK equation one has to estimate a product with three
undifferentiated factors. H\"older's inequality gives
\[
 \|v_1v_2v_3\,\partial_x w\|_{L^1_xL^2_{y,T}}
 \le \left(\prod_{j=1}^3\|v_j\|_{L^3_xL^\infty_{y,T}}\right)
       \|\partial_x w\|_{L^\infty_xL^2_{y,T}} .
\]
The last factor is the one controlled by local smoothing.
As Linares and Ramos explain in \cite[Section~4.1]{LinaresRamos2021},
the conjectured estimate recovers local well-posedness for the
quartic equation in $H^s(\R^2)$ for $s>1/3$. Gr\"unrock
\cite{Grunrock2015} had already obtained this range by a different
method. The endpoint $s=2/3$ in \eqref{eq:zk-answer} concerns the
linear estimate.

With $\Delta_k$ the usual Littlewood--Paley
projection to $|(\xi,\eta)|\sim2^k$, the two obstructions are already
visible on one annulus. For $k\ge1$ the best constant in
\[
 \|U(t)\Delta_k u_0\|_{L^p_xL^\infty_{y,T}}
 \le C_{k,p}(T)\|\Delta_k u_0\|_2
\]
satisfies
\begin{equation}\label{eq:zk-dyadic}
 C_{k,p}(T)\asymp
 2^{k(1-1/p)}(1+T2^{3k})^{(1/p-5/12)_+},
 \qquad 2\le p\le\infty .
\end{equation}
We take a fixed smooth radial cutoff, and $a_+=\max(a,0)$.

The first factor in \eqref{eq:zk-dyadic} is attained at time zero.
To see the origin of the second, write $\omega=\xi(\xi^2+\eta^2)$.
Since $\det D^2\omega=4(3\xi^2-\eta^2)$, the Hessian loses rank on
the lines $\eta=\pm\sqrt3\,\xi$ away from the origin. Near a point
of either line, follow the ray with velocity $-\nabla\omega$ at
that point. In the moving frame the linear part of the phase
cancels. The leading term is quadratic along one principal
direction and cubic along the other. Thus a packet at unit
frequency can remain coherent up to time $S\gg1$ with frequency
widths $S^{-1/2}$ and $S^{-1/3}$ in the two directions.
After $L^2$ normalization its size along the group ray is
$S^{-5/12}$. The ray covers an interval of length comparable to $S$
in $x$. Taking the $L^p_x$ norm gives the power $S^{1/p-5/12}$,
which exceeds the time-zero bound precisely when $p<12/5$.

There is still a difficulty in passing from \eqref{eq:zk-dyadic}
to \eqref{eq:zk-answer}. The peak of a sum need not occur where
any of its individual terms is largest. Estimating the peaks
separately would cost regularity. Instead, at each $x$ we choose
one observation point $(y(x),t(x))$ for the entire solution. Two
such observations, at $x$ and $x'$, can lie on the same group ray
at frequency $2^k$ only if
\[
 |x-x'|\sim 2^{2k}|t(x)-t(x')|,
\]
since $3\xi^2+\eta^2\sim 2^{2k}$ on the annulus. For $x\ne x'$
this leaves at most a bounded number of dyadic scales. The other
scales give a summable tail. This observation allows us to retain
equality at the critical index, even at $p=12/5$.

At $p=2$ the packet gives the necessary condition $s\ge3/4$
directly. Linares and Ramos \cite[Theorem~1.2]{LinaresRamos2021}
deduced it from the modified Zakharov--Kuznetsov equation.
We leave open the estimate in $H^{3/4}$ after summing over $k$
at $p=2$.

\subsection{The two dispersive equations}
\label{subsec:equation}

The same packet works for fractional dispersion. We study the Cauchy
problem
\begin{equation}
\label{eq:main}
 \begin{cases}
 \partial_tu-\sigma D_x^\alpha\partial_xu
 +\partial_x\partial_y^2u+u\partial_xu=0,
 &(x,y)\in\R^2,\ t\in\R,\\[2pt]
 u(0,x,y)=u_0(x,y).
 \end{cases}
\end{equation}

Here $1\le\alpha\le2$, $\sigma=\pm1$ and the nonlinear solutions
are real. The linear estimates allow complex data. We use
\[
 \wh f(\xi,\eta)=\int_{\R^2}e^{-i(x\xi+y\eta)}f(x,y)\dd x\dd y,
 \qquad \wh{D_x^\alpha f}=|\xi|^\alpha\wh f.
\]

Changing $u$ to $-u$ reverses the sign of the nonlinearity.
The two signs of the dispersion yield different linear groups,
\begin{equation}
\label{eq:propagator}
 \wh{U_\sigma(t)f}(\xi,\eta)=e^{it\omega_\sigma(\xi,\eta)}\wh f(\xi,\eta),
 \qquad
 \omega_\sigma(\xi,\eta)=\xi\bigl(\eta^2+\sigma|\xi|^\alpha\bigr).
\end{equation}

Write $U_\pm=U_{\pm1}$ and set
\begin{equation}
\label{eq:rho}
 \rho_\alpha(\xi,\eta):=|\xi|^\alpha+\eta^2.
\end{equation}

In this notation the two phases are
\begin{equation}
\label{eq:phases}
 \omega_+(\xi,\eta)=\xi\,\rho_\alpha(\xi,\eta),
 \qquad
 \omega_-(\xi,\eta)=\xi\bigl(\eta^2-|\xi|^\alpha\bigr).
\end{equation}

At $\alpha=1$, since
$D_x\partial_x=\mathcal H_x\partial_x^2$ with
$\wh{\mathcal H_xf}=-i\sgn(\xi)\wh f$, the two equations read
\begin{equation}
\label{eq:alpha1-forms}
 \begin{aligned}
 u_t-\mathcal H_xu_{xx}+u_{xyy}+uu_x&=0 &&(\sigma=+1),\\
 u_t+\mathcal H_xu_{xx}+u_{xyy}+uu_x&=0 &&(\sigma=-1).
 \end{aligned}
\end{equation}
The longitudinal dispersion is now that of the Benjamin--Ono
(BO) equation, which describes long internal waves in a stratified
fluid \cite{Benjamin1967,Ono1975}. Latorre, Minzoni, Vargas and Smyth
\cite{LatorreEtAl2006} studied how weak lateral dispersion of ZK
type affects a BO solitary wave. A related question arises in
electromigration. An electric field can drive the transport of
atoms along the surface of a thin conductor. Jorge and coauthors
\cite{JorgeEtAl2005} studied localized surface disturbances in
a model that couples a ZK equation for the surface displacement
to an elliptic equation for the electric potential. The equations
in \eqref{eq:alpha1-forms} have no such coupling.

At $\alpha=2$ the plus sign gives the ZK equation. We use
$1<\alpha<2$ to interpolate between the two orders of longitudinal
dispersion while keeping the same local transverse term. We do
not assume a common physical derivation for the intermediate
orders. The two contributions to the phase have comparable size
when $|\eta|\sim|\xi|^{\alpha/2}$. Thus a packet with longitudinal
wavelength of order $N^{-1}$ has a corresponding transverse
scale $N^{-\alpha/2}$. This is the reason for the two different
Sobolev exponents below. For a comparison with KdV and its
transverse extensions, including the KP equations, see
\cite{KortewegDeVries1895,EhrnstromGroves2018,KadomtsevPetviashvili1970,Saut-Klein}.

We refer to the components of $\nabla\omega_\sigma$ as velocities,
suppressing the common minus sign in the ray equation.
The longitudinal velocity $\partial_\xi\omega_+$ is positive
away from the origin. For $\omega_-$ it vanishes along
$\eta^2=(\alpha+1)|\xi|^\alpha$, where the transverse velocity
$2\xi\eta$ is nonzero. This distinction determines the direction in
which we prove local smoothing. The Hessian determinants also
distinguish the two groups. Only the first changes sign, a property
preserved by an invertible linear change of coordinates and a
rescaling of time.

We call the plus sign \emph{defocusing} and the minus sign
\emph{focusing}. This convention refers to the quadratic part of
the Hamiltonian. For smooth, decaying solutions the conserved
quantities are
\begin{equation}
\label{eq:conservation}
 M(u)=\int_{\R^2}u^2,\qquad
 \mathcal H_\sigma(u)=\int_{\R^2}
 \Bigl(\sigma\,|D_x^{\alpha/2}u|^2+u_y^2-\tfrac13u^3\Bigr).
\end{equation}
Indeed, $u_t=\frac12\partial_x\mathcal H_\sigma'(u)$.
The quadratic part is positive for $\sigma=+1$ and indefinite for
$\sigma=-1$. The terminology concerns dispersion alone. For example,
the plus equation admits solitary waves \cite{EsfahaniPastorBona2015}.

\subsection{Sharp estimates for the fractional family}
\label{subsec:spaces}

In the linear estimates we follow \cite{LinaresRamos2021} and use
$p$ for the maximal norm in $x$, and $r$ for the time exponent in
$L^r_TL^q_{x,y}$. We take $q=\infty$ in the Strichartz estimates.
Throughout the paper $\ell$ denotes the Sobolev index in the
anisotropic scale. Put $J=\langle\nabla\rangle$,
$\langle z\rangle=(1+|z|^2)^{1/2}$ and $\zeta=(\xi,\eta)$. Define
\begin{equation}\label{eq:Er}
 \|f\|_{E^\ell_\alpha}
 =\|\langle\rho_\alpha\rangle^\ell\wh f\|_{L^2_{\xi,\eta}},
 \qquad E^\ell_\alpha=H^{\alpha\ell,2\ell}(\R^2),
 \qquad E^\ell_2=H^{2\ell}(\R^2).
\end{equation}
For $\ell\ge0$ the first space is $H_x^{\alpha\ell}L_y^2\cap
L_x^2H_y^{2\ell}$ with equivalent norms. Let $\D=\{2^k:k\in\N_0\}$.
Write $P_{2^k}=\Delta_k$ and use $P^\rho_H$ for a smooth
Littlewood--Paley projection to
\begin{equation}\label{eq:annulus}
 \Ann_H=\{\zeta:\rho_\alpha(\zeta)\sim H\},\qquad H\in\D,\quad H\ge2.
\end{equation}
Its symbol is $\psi(\varrho_\alpha/H)$, where $\psi\in C_c^\infty((0,\infty))$
is a fixed nonzero dyadic profile and the smooth
radius $\varrho_\alpha$ is determined off the origin by
$\xi^2/\varrho_\alpha^{2/\alpha}+\eta^2/\varrho_\alpha=1$.
It is comparable to $\rho_\alpha$ by Lemma~\ref{lem:gauge}.
In either decomposition the block of index one contains the origin.
For $\alpha=2$ the choice $H=2^{2k}$ gives a radial cutoff of the
form $\psi(|2^{-k}\zeta|^2)$. The single-annulus estimates below
apply to any such fixed nonzero profile, including the profile of
$\Delta_k$ in \eqref{eq:zk-dyadic}.

Write
\begin{equation}
\label{eq:measure}
 d_\alpha=\frac1\alpha+\frac12,\qquad
 |\Ann_H|\sim H^{d_\alpha},\qquad
 L_H=H^{1+1/\alpha},\qquad S=T L_H .
\end{equation}
For $H\ge2$ let $\mathfrak M_p(H,T)$ and $\mathfrak S_r(H,T)$ denote
the best constants in
\begin{align*}
 \|U_+(t)g\|_{L^p_xL^\infty_{y,T}}&\le\mathfrak M_p(H,T)\|g\|_2,\\
 \|U_+(t)g\|_{L^r_TL^\infty_{x,y}}&\le\mathfrak S_r(H,T)\|g\|_2,
 \qquad g=P_H^\rho f .
\end{align*}
We use the fixed smooth annular profile in
\S\ref{subsec:LP}. The constants in $\asymp$ may depend on this
profile, $\alpha$ and the indicated Lebesgue exponents, but not on
$H$ or $T$.

\begin{theorem}\label{thm:intro-maximal}
Fix $1\le\alpha\le2$ and $T>0$. Let $H\ge2$ be dyadic.
For $2\le p\le\infty$ and $1\le r\le\infty$ we have
\begin{align}
\label{eq:intro-maximal-def}
 \mathfrak M_p(H,T)
 &\asymp H^{d_\alpha/2-1/(\alpha p)}
 (1+S)^{(1/p-5/12)_+},\\
\label{eq:sharp-strichartz}
 \mathfrak S_r(H,T)
 &\asymp H^{d_\alpha/2}T^{1/r}
 (1+S)^{-\min\{1/r,\,5/12\}} .
\end{align}
Here $a_+=\max\{a,0\}$ and $1/\infty=0$.
In particular,
\begin{equation}\label{eq:kappa-max}
 \mathfrak M_2(H,T)\asymp H^{1/4}(1+TL_H)^{1/12},
 \qquad
 \mathfrak M_2(H,1)\asymp H^{\kappa_\alpha},\qquad
 \kappa_\alpha=\frac{4\alpha+1}{12\alpha}.
\end{equation}
For the minus sign, let $N\ge2$ be dyadic, $0<T\le1$ and $\eps>0$. Then
\begin{equation}
\label{eq:intro-maximal-foc}
 \|U_-(t)P_Nf\|_{L^2_xL^\infty_{y,T}}
 +\|U_-(t)P_Nf\|_{L^2_yL^\infty_{x,T}}
 \lesssim_{\alpha,\eps} N^{1/2+\eps}\|P_Nf\|_2 .
\end{equation}
No power below $1/2$ suffices in \eqref{eq:intro-maximal-foc}.
\end{theorem}

For $\alpha=1$ and the minus sign, the author's earlier
BO--ZK estimate \cite[Theorem~1.2]{NascimentoBOZK} gives
\eqref{eq:intro-maximal-foc} with $N^{1/2}(1+\log N)$ in place of
$N^{1/2+\eps}$. The product block estimate in
Proposition~\ref{prop:hyp-kernel} and the decomposition according
to the signs of the velocity components in Lemma~\ref{lem:velocity}
also appear in \cite{NascimentoBOZK} for $\alpha=1$.
We give the arguments for $1\le\alpha\le2$.

For the plus sign, a nearly stationary profile attains the
bounds in \eqref{eq:intro-maximal-def} and \eqref{eq:sharp-strichartz}
when $S\le1$. When $S$ is large, the fold changes
the power in the maximal estimate precisely for $p<12/5$.
In the Strichartz estimate it is the range $r<12/5$ that requires a
larger frequency power on $[0,1]$. The two estimates include their
common transition exponent without a logarithm.

Ribaud and Vento \cite[Section~3]{RibaudVento2017} obtained the
decay $|t|^{-5/6}$ and a global Strichartz estimate on $|\xi|\sim N$.
At time exponent $12/5$ their factor is $N^{-(2\alpha-1)/12}$.
For $N\sim H^{1/\alpha}$ this agrees with
$H^{d_\alpha/2}L_H^{-5/12}$ in \eqref{eq:sharp-strichartz}.
Here we include the portion of the annulus near $\xi=0$ and obtain
matching lower bounds for both norms on every time scale.

\begin{corollary}\label{cor:full-maximal}
Let $1\le\alpha\le2$ and $2\le p\le\infty$. Put
\begin{equation}\label{eq:rq}
 \ell_\alpha(p)=
 \max\left\{\frac{d_\alpha}2-\frac1{\alpha p},\
                \frac1p-\frac{2\alpha-1}{12\alpha}\right\}.
\end{equation}
The estimate
\begin{equation}\label{eq:full-maximal}
 \|U_+(t)f\|_{L^p_xL^\infty_{y,[0,1]}}
 \lesssim \|f\|_{E^\ell_\alpha}
\end{equation}
holds for $\ell>\ell_\alpha(p)$ and fails for $\ell<\ell_\alpha(p)$.
At $\ell=\ell_\alpha(p)$ it holds for every $2<p<\infty$
and fails for $p=\infty$.
\end{corollary}

At $p=2$ the estimate with $\ell=\kappa_\alpha$ remains open.
When $\alpha=2$, the identities $2\ell_2(p)=s(p)$ and
$L_{2^{2k}}=2^{3k}$ reduce \eqref{eq:full-maximal} and
\eqref{eq:intro-maximal-def} to \eqref{eq:zk-answer} and
\eqref{eq:zk-dyadic}, respectively.

\begin{figure}[!htbp]
\centering
\includegraphics[width=.94\linewidth]{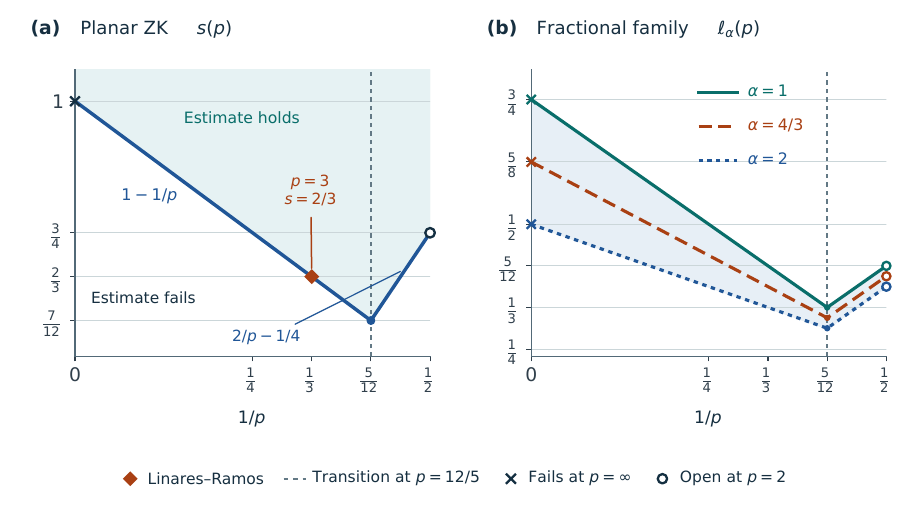}
\caption{Critical regularity for the maximal estimate of $U_+(t)$ on
$[0,1]$, plotted against $1/p$.
(a) The shaded region lies above the planar threshold $s(p)$.
The diamond marks the endpoint of the Linares--Ramos conjecture.
(b) The band spans the thresholds $\ell_\alpha(p)$ for
$1\le\alpha\le2$, with $s(p)=2\ell_2(p)$. For each fixed $\alpha$
the estimate holds above its curve and fails below it. In both
panels equality holds for $2<p<\infty$, fails at $p=\infty$
(crosses) and remains open at $p=2$ (circles).
ChatGPT and Codex (OpenAI) assisted in writing the Python code
used to draw the curves in Matplotlib directly from
\eqref{eq:zk-answer} and \eqref{eq:rq}.}
\label{fig:regularity}
\end{figure}

The two branches meet at the same value of $p$ for every $\alpha$,
as Figure~\ref{fig:regularity} illustrates. Indeed, the second
entry in \eqref{eq:rq} minus the first is
\[
 \left(1+\frac1\alpha\right)\left(\frac1p-\frac5{12}\right).
\]
The minimum of $s(p)$ is therefore $7/12$, attained at $p=12/5$.
The point $p=3$ lies on the branch determined by the initial trace.

\subsection{Local well-posedness}
\label{subsec:results}

For the plus sign we work in $E^\ell_\alpha$, since the
longitudinal velocity has size
$\rho_\alpha$. For the minus sign we use isotropic Sobolev spaces
and choose the smoothing direction separately on each part of
the annulus.

\begin{theorem}
\label{thm:main}
Let $1\le\alpha<2$.
\begin{enumerate}[label=\textup{(\roman*)},leftmargin=2.7em]
\item If $\sigma=-1$,
\begin{equation}
\label{eq:sfoc}
 s>s^-_\alpha:=2-\frac{3\alpha}4,
\end{equation}
and $u_0\in H^s(\R^2)$, then there is a
unique solution of \eqref{eq:main} in the class
\begin{equation}
\label{eq:foc-class}
 u\in C([0,T];H^s),
 \qquad
 \nabla u\in L^2([0,T];L^\infty(\R^2)).
\end{equation}
\item If $\sigma=+1$, $1\le\alpha<4/3$,
\begin{equation}
\label{eq:rdef}
 \ell>\ell_\alpha^+:=\frac{3(4-\alpha)}{8\alpha},
\end{equation}
and $u_0\in E^\ell_\alpha(\R^2)$, then there is a unique solution of \eqref{eq:main} in the
class
\begin{equation}
\label{eq:def-class}
 u\in C([0,T];E^\ell_\alpha),
 \qquad
 \sum_{H\in\D}\bigl\|\la\varrho_\alpha(D)\ra^{1/\alpha}P^\rho_Hu
 \bigr\|_{L^2([0,T];L^\infty(\R^2))}<\infty .
\end{equation}
\end{enumerate}
In both cases $T$ depends only on the displayed parameters and the norm
of the datum.  On the ball of radius $R$ in the data space the
existence time $T_R$ can be chosen uniformly, and the data-to-solution
map is continuous from that ball, with the data norm, into
$C([0,T_R];H^s)$ in case~\textup{(i)} and into
$C([0,T_R];E^\ell_\alpha)$ in case~\textup{(ii)}.  One may take
\begin{equation}
\label{eq:intro-lifespan}
 T_R\ge c_{\alpha,\varsigma}(1+R)^{-\frac{4(\alpha+1)}{3\alpha-2}},
\end{equation}
where $\varsigma=s$ in case~\textup{(i)} and $\varsigma=\ell$ in
case~\textup{(ii)}.
\end{theorem}

\begin{remark}\label{rem:def-class}
We use the dyadic sum in \eqref{eq:def-class} to control
$\nabla u$ in $L^2_TL^\infty$. On each annulus the ratios of
$i\xi$ and $i\eta$ to $\langle\varrho_\alpha\rangle^{1/\alpha}$,
localized by an enlarged cutoff, have uniformly integrable
convolution kernels. Summing the block bounds gives the gradient
estimate needed for uniqueness. Boundedness of the unlocalized
symbols alone would give no such $L^\infty$ multiplier estimate.
\end{remark}

For the minus sign the threshold decreases from $5/4$ at
$\alpha=1$ to $1/2$ as $\alpha\uparrow2$. It passes through $1$
at $\alpha=4/3$. In particular, when $4/3<\alpha<2$ the result
includes data below $H^1$. The exponent $s^-_\alpha$ coincides
with the longitudinal index $\alpha\widetilde \ell_\alpha$ in
\eqref{eq:RV} for the opposite sign. The data spaces differ in the
transverse regularity they require.

At $\alpha=1$, part~\textup{(i)} recovers the range of
\cite{Nascimento2020} and the exponent in \eqref{eq:intro-lifespan}
is $8$. The stronger result
for $s>19/16$ in \cite{NascimentoBOZK} uses a normal form near
the curve where the longitudinal velocity vanishes. Here we
estimate the transition commutator directly throughout the range
$1\le\alpha<2$.

For the plus sign, Ribaud and Vento \cite[Theorem~1.1 and Corollary~1.1]{RibaudVento2017} proved
local well-posedness in $E^\ell_\alpha$ for
\begin{equation}
\label{eq:RV}
 \ell>\widetilde \ell_\alpha:=\frac2\alpha-\frac34,
\end{equation}
and global well-posedness in $E^{1/2}_\alpha$ for $8/5<\alpha\le2$.
In the same scale, part~\textup{(ii)} gives
\begin{equation}
\label{eq:RV-comparison}
 \ell_\alpha^+-\widetilde \ell_\alpha
 =\frac{3(4-\alpha)}{8\alpha}
  -\left(\frac2\alpha-\frac34\right)
 =\frac{3\alpha-4}{8\alpha}.
\end{equation}

The gain is strict for $1\le\alpha<4/3$. At $\alpha=1$ the
threshold drops from $5/4$ to $9/8$. The two indices agree at
$\alpha=4/3$. The result is local and leaves the global range
of \cite{RibaudVento2017} unchanged.

The sharpness assertions in this paper concern the linear
estimates. We do not claim that either regularity threshold in
Theorem~\ref{thm:main} is optimal.

\subsection{How the estimates enter the proof}
\label{subsec:previous}

To compare two solutions of \eqref{eq:main} in $L^2$, the energy
estimate asks for an integrable bound on $\|\partial_xu(t)\|_\infty$.
We estimate the derivative in $L^2_TL^\infty_{x,y}$ by applying
the Strichartz estimate on short time intervals. The Duhamel
term brings back the derivative in $\partial_x(u^2)$. When the
two factors have widely separated frequencies we use
\[
 \|v_{\rm low}u_{\rm high}\|_{L^2_{x,y,T}}
 \le \|v_{\rm low}\|_{L^2_xL^\infty_{y,T}}\,
      \|u_{\rm high}\|_{L^\infty_xL^2_{y,T}} .
\]
The high frequency gains regularity by local smoothing. The low
frequency is measured by the maximal function, now with $p=2$
because the product is quadratic. We apply the maximal estimate
on each annulus separately. The strict inequalities in
\eqref{eq:sfoc} and \eqref{eq:rdef} leave room for the frequency
sums, so we do not need the open endpoint in
Corollary~\ref{cor:full-maximal}. The maximal estimates for
$p>2$, including \eqref{eq:zk-answer}, play no role in the
proof of Theorem~\ref{thm:main}.

The short-time argument follows Koch and Tzvetkov
\cite{KochTzvetkov2003} and Kenig and Koenig \cite{KenigKoenig2003}.
For the mixed norms see Kenig, Ponce and Vega
\cite{KenigPonceVega1991}, Kenig and Ziesler \cite{KenigZiesler2005}
and Linares and Ramos \cite{LinaresRamos2021}.

For the plus sign, Ribaud and Vento \cite{RibaudVento2017} used
a cubic correction to the energy. Here the smoothing estimate
requires a correction with a spatial weight. The derivative of
the correction cancels the term with two derivatives on the high
frequency. When a derivative falls on the weight, the order of the
two remaining operations matters. We integrate in time at a fixed
center before taking the supremum over centers.

For the minus sign, interchanging $x$ and $y$ in the product
estimate lets us use the transverse velocity near its longitudinal
zero set. At frequency $N$ the cutoff for this change of direction
varies on the transverse scale $N^{\alpha/2}$. The commutator with
transport costs $N^{1-\alpha/2}$.

The direct transition estimate of
Proposition~\ref{prop:foc-direct-commutator} requires the smoothing
index $\tau$ to satisfy
\begin{equation}
\label{eq:foc-gap}
 \tau\le s-\frac12+\frac\alpha4 ,
\end{equation}
while the use of Proposition~\ref{prop:hyp-product} with the
maximal estimate calls for $\tau>(3-\alpha)/2$. The interval
between these two bounds has length $s-s^-_\alpha$ whenever
$s>s^-_\alpha$. We give the calculation in \S\ref{subsec:where}.

\subsection{Related results}

\emph{The two signs at the Benjamin--Ono endpoint.}
For the minus sign at $\alpha=1$, Cunha and Pastor studied
weighted spaces \cite{CunhaPastor2014} and obtained local
well-posedness for $s>11/8$ in $H^s$ \cite{CunhaPastor2016}.
For $1<\alpha<2$ their work on persistence and unique continuation
\cite{CunhaPastor2021} uses $\omega_-$ with parameter
$a=\alpha-1$. For the plus sign, Freire, Mendez and Ria\~no
\cite{FreireMendezRiano2022} proved isotropic local well-posedness
for $s>(19-2\alpha)/12$ when $1\le\alpha<2$, in our notation.
The embedding $H^s\subset E^\ell_\alpha$ for $\ell\ge0$ requires
$s\ge2\ell$, so the comparison in \eqref{eq:RV-comparison} is specific
to the anisotropic scale.

For the plus sign at $\alpha=1$, Esfahani and Pastor
\cite{EsfahaniPastor2011a} showed that the flow map fails to be
twice differentiable at the origin in every anisotropic Sobolev
space $H^{s_1,s_2}$.

For $1<\alpha<2$ and $\sigma=+1$, Ribaud and Vento
\cite[Theorem~1.2]{RibaudVento2017} proved the corresponding
failure of twice differentiable dependence in $E^\ell_\alpha$ for every
$\ell\in\R$. These results rule out a smooth Picard iteration for the
original Duhamel equation in those spaces.
Our results establish continuity of the data-to-solution map by
a priori estimates and approximation.

Other questions for this equation include unique continuation
\cite{EsfahaniPastor2011b}, the sharp anisotropic
Gagliardo--Nirenberg inequality \cite{EsfahaniPastor2017}
and the stability of solitary waves
\cite{EsfahaniPastor2009,EsfahaniPastorBona2015}.

\emph{Zakharov--Kuznetsov equations.} In two
dimensions the local theory was developed by Faminskii
\cite{Faminskii1995}, by Linares and Pastor \cite{LinaresPastor2009}
for the modified equation, and independently by Gr\"unrock and Herr
\cite{GrunrockHerr2014} and by Molinet and Pilod
\cite{MolinetPilod2015}, who reached $s>1/2$.  Kinoshita
\cite{Kinoshita2021} then proved local well-posedness for $s>-1/4$,
hence global well-posedness in $L^2(\R^2)$.  His method combines a
nonlinear Loomis--Whitney inequality, in the sense of
\cite{BennettCarberyWright2005,BejenaruHerrTataru2010}, with an almost
orthogonal decomposition of the resonant set.

In three dimensions Ribaud and Vento \cite{RibaudVento2012} obtained
low-regularity results and Gr\"unrock \cite{Grunrock2013} treated the
modified equation.  Herr and Kinoshita \cite{HerrKinoshita2023}
reached the full subcritical range $s>(d-4)/2$ in every dimension
$d\ge3$.  Schippa \cite{Schippa2019} studied fractional
Zakharov--Kuznetsov equations by transversality and
frequency-dependent time localization, and Kinoshita and Schippa
\cite{KinoshitaSchippa2020} proved Loomis--Whitney-type inequalities in
the periodic setting.

\emph{Related one-dimensional results.}
For the BO equation, the failure of twice differentiable
dependence at the origin \cite{MolinetSautTzvetkov2001} explains
one difficulty with direct iteration. For the development of its
Cauchy theory see \cite{Iorio1986,KochTzvetkov2003,Tao2004,IonescuKenig2007,BurqPlanchon2008,MolinetPilod2012,IfrimTataru2019,KillipLaurensVisan2023}. For dispersion between BO
and KdV we refer to
\cite{CollianderKenigStaffilani2003,Herr2007,Guo2012,HerrIonescuKenigKoch2010,AiLiu2024}
and, for a related $L^2$-critical family, to
\cite{KenigMartelRobbiano2011}. Of particular relevance here are the
short-time spaces of \cite{IonescuKenigTataru2008} and the modified
energy arguments of Molinet, Pilod and Vento
\cite{MolinetPilodVento2018,MolinetPilodVento2025}.

\subsection{Organization and verification of the estimates}
\label{subsec:organization}

Section~\ref{sec:maximal} contains the proof of the sharp maximal
estimates for $U_+$, including the planar result
\eqref{eq:zk-answer}. It can be read independently of the nonlinear
argument. Remark~\ref{rem:global-minus} gives the corresponding
estimates on the whole time axis for both signs.
Sections~\ref{sec:notation} and~\ref{sec:kernels} treat
frequency localization and the estimates for $U_-$. We finish the
proof of Theorem~\ref{thm:intro-maximal} in Section~\ref{sec:blocks}.
Section~\ref{sec:refined} explains the choice of time intervals.
Sections~\ref{sec:weights} and~\ref{sec:smoothing} give the weighted
estimates. We combine them in Section~\ref{sec:closure} and prove
Theorem~\ref{thm:main} in Section~\ref{sec:proofs}.

The author used Claude and ChatGPT to help determine the packet
widths in \eqref{eq:packet-box}, estimate the kernel near and away
from $\xi=0$, and sum the contributions from the scales in
\eqref{eq:matched-scales}.  The
companion Lean~4 project verifies the two Wiener algebra lemmas
and several algebraic identities, as detailed in the data
availability statement.

\section{Sharp maximal estimates for the positive phase}
\label{sec:maximal}
\subsection{Curvature and velocity}
\label{sec:geometry}

There are two separate issues in the maximal estimate. Curvature
governs the size of the oscillatory integral at a given time.
Velocity determines which times can contribute at a given spatial
separation. We record both quantities for comparison.

On each half-plane $\pm\xi>0$ a direct computation gives
\begin{align}
\label{eq:grad-ell}
 \nabla\omega_+(\xi,\eta)
 &=\bigl((\alpha+1)|\xi|^\alpha+\eta^2,\ 2\xi\eta\bigr),
 &\det D^2\omega_+(\xi,\eta)
 &=2\alpha(\alpha+1)|\xi|^\alpha-4\eta^2,\\
\label{eq:grad-hyp}
 \nabla\omega_-(\xi,\eta)
 &=\bigl(\eta^2-(\alpha+1)|\xi|^\alpha,\ 2\xi\eta\bigr),
 &\det D^2\omega_-(\xi,\eta)
 &=-2\alpha(\alpha+1)|\xi|^\alpha-4\eta^2 .
\end{align}

\begin{proposition}
\label{prop:exchange}
Let $1\le\alpha\le2$ and $(\xi,\eta)\ne(0,0)$.
For the plus sign, $\partial_\xi\omega_+\sim\rho_\alpha$ and
$\det D^2\omega_+$ vanishes precisely on
$\Gamma^+_\alpha=\{2\eta^2=\alpha(\alpha+1)|\xi|^\alpha\}$.
For the minus sign, $-\det D^2\omega_-\sim\rho_\alpha$ and
$\partial_\xi\omega_-$ vanishes precisely on
$\Gamma^-_\alpha=\{\eta^2=(\alpha+1)|\xi|^\alpha\}$.
On this last curve $|\partial_\eta\omega_-|=2|\xi\eta|
\sim|\xi|^{1+\alpha/2}$. At $\alpha=1$ the determinants on the
axis are understood by continuity.
\end{proposition}

\begin{proof}
The assertions follow from \eqref{eq:grad-ell} and
\eqref{eq:grad-hyp}. When $\alpha=1$ the Hessian itself need not
exist on $\xi=0$, but its determinant has a continuous extension.
On $\Gamma^+_\alpha$ one has $|\xi|^\alpha\sim\eta^2\sim\rho_\alpha$,
so the curve meets each annulus where $|\xi|\sim H^{1/\alpha}$
and $|\eta|\sim H^{1/2}$.
\end{proof}

For $\omega_+$ we can use the $x$ direction throughout the smoothing
argument. For $\omega_-$ the direction must change near
$\Gamma^-_\alpha$.

\subsection{A packet on the curve of vanishing curvature}
\label{subsec:packet}

We first prove necessity. The normalization below also applies to
the upper bound. Put $D_H=\operatorname{diag}(H^{1/\alpha},H^{1/2})$
and $\Omega(X,Y)=X(|X|^\alpha+Y^2)$. Then
$\omega_+(D_H z)=L_H\Omega(z)$.

If
$g(x,y)=H^{d_\alpha/2}G(H^{1/\alpha}x,H^{1/2}y)$, then
$\|g\|_2=\|G\|_2$ and
\begin{equation}\label{eq:packet-rescale}
 U_+(t)g(x,y)=H^{d_\alpha/2}
 (U_+(L_Ht)G)(H^{1/\alpha}x,H^{1/2}y).
\end{equation}
Thus the maximal norm acquires the factor
$H^{d_\alpha/2-1/(\alpha p)}$.

\begin{proposition}\label{prop:packet}
The lower bounds in \eqref{eq:intro-maximal-def} and
\eqref{eq:sharp-strichartz} hold for all the indicated parameters.
\end{proposition}

\begin{proof}
By \eqref{eq:packet-rescale} we need only prove the bounds in
normalized variables. For the time norm the factor on returning
to the original variables is $H^{d_\alpha/2}L_H^{-1/r}$.
We use data supported where the fixed projection profile has modulus
bounded below. Dividing the Fourier transform by that profile
therefore realizes every such datum as a projected input.

First choose $\widehat G$ to be a nonnegative smooth bump on a small
fixed ball in this region, with $\|G\|_2=1$. Then $|U_+(s)G(u,v)|$
is bounded below by a positive constant on a fixed neighborhood of
$(u,v,s)=(0,0,0)$. This gives a lower bound of order one for the
maximal norm and of order $\min(1,S)^{1/r}$ for the time norm.
It suffices for $S\le1$, and also for $p\ge12/5$ or $r\ge12/5$
in the respective estimates when $S\ge1$.

Suppose now that $S\ge1$. Choose $z_*=(X_*,Y_*)$ on
$\Gamma_\alpha^+$ with $X_*>0$ and $\psi(\varrho_\alpha(z_*))\ne0$.
Such a point exists since the anisotropic dilation preserves the
fold. The matrix $D^2\Omega(z_*)$ has rank one, as its determinant
vanishes and $\Omega_{YY}(z_*)=2X_*\ne0$. Let $e_0$ span its
kernel and let $e_1$ be the other unit eigenvector, with $|e_0|=1$.
For a small fixed $c>0$ take
\begin{equation}\label{eq:packet-box}
 B_S=\{z_*+a e_1+b e_0:\ |a|\le cS^{-1/2},\
                       |b|\le cS^{-1/3}\},\qquad
 \widehat G_S=|B_S|^{-1/2}\mathbf1_{B_S}.
\end{equation}
Here $\|G_S\|_2\sim1$, and the support stays where the projection
profile is bounded away from zero. Evaluate the solution on the ray
\[
 (u,v)=-s\nabla\Omega(z_*),\qquad 0\le s\le S .
\]
After removing the phase at $z_*$, Taylor's formula with
$h=a e_1+b e_0$ bounds the absolute phase by
\[
 s\,|\Omega(z_*+h)-\Omega(z_*)-\nabla\Omega(z_*)\cdot h|
 \le CS(a^2+|h|^3)\le C'(c^2+c^3).
\]
The phase is smooth near $z_*$ even for $\alpha=1$. Choose $c$
so that the last expression is at most $\pi/4$. Taking real parts
after the constant rotation gives
\begin{equation}\label{eq:ray-lower}
 |(U_+(s)G_S)(-s\nabla\Omega(z_*))|
 \gtrsim |B_S|^{1/2}\sim S^{-5/12}.
\end{equation}
The ray covers an interval of $u$-length
$S\partial_X\Omega(z_*)\sim S$. Continuity permits point evaluation
in each essential supremum, including the evaluations on the ray.
Thus the maximal and time norms are bounded below, respectively, by
\[
 c_p S^{1/p-5/12}\qquad\hbox{and}\qquad c_r S^{1/r-5/12}.
\]
Combining these with the fixed bump and restoring the scale proves
both estimates. In particular, for $T=1$ the maximal power at $p=2$
is $\frac14+\frac1{12}(1+1/\alpha)=\kappa_\alpha$.
\end{proof}

\subsection{Decay on the whole annulus}
\label{subsec:whole-shell}

The packet suggests a kernel bound of order $|s|^{-5/6}$ at
normalized time $s$. To see the two contributions to this power,
first integrate in the variable of nonzero curvature.

\begin{lemma}
\label{lem:fold}
Let $t\ne0$ and $\xi>0$. The stationary point in $\eta$ is
$\eta_*=-y/(2t\xi)$. The reduced phase
\[
 \Psi(\xi)=x\xi+t\xi^{\alpha+1}-\frac{y^2}{4t\xi}
\]
satisfies
\[
 \Psi''(\xi)=\frac{t}{2\xi}\det D^2\omega_+(\xi,\eta_*),
 \qquad
 \Psi^{\prime\prime\prime}(\xi)=t\Bigl[\alpha(\alpha+1)(\alpha-1)\xi^{\alpha-2}
 +\frac{6\eta_*^2}{\xi^2}\Bigr].
\]
In particular $|\Psi^{\prime\prime\prime}(\xi)|\gtrsim_\alpha |t|\xi^{\alpha-2}$
whenever $\eta_*^2\gtrsim\xi^\alpha$. On the fold one has
$\Psi^{\prime\prime\prime}(\xi)=t\alpha(\alpha+1)(\alpha+2)\xi^{\alpha-2}\ne0$.
\end{lemma}

\begin{proof}
Differentiate with $y,t$ fixed. The last term in $\Psi$ contributes
$-y^2/(2t\xi^3)$ to $\Psi''$ and $3y^2/(2t\xi^4)$ to $\Psi^{\prime\prime\prime}$.
Substituting $y=-2t\xi\eta_*$ gives the identities. Both terms
in $\Psi^{\prime\prime\prime}/t$ are nonnegative, and on the fold
$2\eta_*^2=\alpha(\alpha+1)\xi^\alpha$. Reflection in $\xi$ reduces
the other half-plane to this one by changing $(x,t)$ to $(-x,-t)$.
\end{proof}

For a smooth amplitude $a$ supported in
$c\le\varrho_\alpha\le C$ let
\[
 k(u,v,s)=\int_{\R^2}e^{i(uX+vY+s\Omega(X,Y))}a(X,Y)\dd X\dd Y .
\]

Write $K_H$ for the kernel integral with phase
$x\xi+y\eta+t\omega_+$ and amplitude $a\circ D_H^{-1}$.
Up to the common Fourier normalization,
\[
 K_H(x,y,t)=H^{d_\alpha}k(H^{1/\alpha}x,H^{1/2}y,L_Ht).
\]
Constants below are uniform on bounded families of smooth
amplitudes with the same support bounds.

\begin{lemma}\label{lem:whole-shell}
For every real $s$,
\begin{equation}\label{eq:whole-decay}
 \sup_{u,v}|k(u,v,s)|\lesssim (1+|s|)^{-5/6}.
\end{equation}
On a closed subset of the annulus disjoint from the fold the
right-hand side can be replaced by
$C\log(2+|s|)/(1+|s|)$ for amplitudes supported there.
There exist $0<c_0<C_0$ such that
\begin{equation}\label{eq:whole-tail}
 |k(u,v,s)|\lesssim (1+|u|+|s|)^{-2}
 \quad\text{if } |u|\notin[c_0|s|,C_0|s|].
\end{equation}
In particular, for $S>0$,
\begin{equation}\label{eq:whole-max}
 \sup_{v,\,|s|\le S}|k(u,v,s)|
 \lesssim (1+|u|)^{-5/6}\mathbf1_{\{|u|\le C_0(1+S)\}}
             +(1+|u|)^{-2}.
\end{equation}
\end{lemma}

\begin{proof}
\emph{Near the fold.} Assume $|s|\ge2$. On the part of the
annulus a fixed distance from $X=0$ and from $\Gamma^+_\alpha$,
two-dimensional stationary phase gives $O(|s|^{-1})$ uniformly in
the linear terms. Cover the remaining part away from the axis by
finitely many small rectangles meeting the fold. By reflection
we can take $X>0$. Both $X$ and $|Y|$ are bounded away from zero
on slightly larger rectangles.

Set $Y_*=-v/(2sX)$. Insert a smooth cutoff to the region where
$Y_*$ is close to the transverse support of the rectangle.
On the complement integration by parts in $Y$ gives $O(|s|^{-1})$.
On the support of the cutoff the quadratic stationary phase
formula in $Y$ gives
\[
 |s|^{-1/2}\int e^{i(uX+sX^{\alpha+1}-v^2/(4sX))}
                    A(X)\dd X+O(|s|^{-3/2}).
\]
Here $A$ is the product of $a(X,Y_*)$, the cutoff and a constant
multiple of $X^{-1/2}$. Its first derivative is uniformly bounded
since $Y_*'=-Y_*/X$. The remainder is uniform by the quadratic
formula with smooth compactly supported amplitude. On each such
interval the reduced phase has third derivative of magnitude at
least $c|s|$ by Lemma~\ref{lem:fold}. Van der Corput's lemma thus
gives the additional factor $|s|^{-1/3}$. This argument includes
$\alpha=1$, for which the transverse contribution alone gives
the third derivative.

\emph{Near the axis.} It remains to consider $|X|\le c_*$, where $|Y|\sim1$ if $c_*$
is small enough. The part $|X|\le |s|^{-1}$ has measure
$O(|s|^{-1})$. On each of the remaining strips $|X|\sim h$ set
$X=hZ$. After division by $sh$, the nonlinear part of the phase is
\[
 ZY^2+h^\alpha Z|Z|^\alpha.
\]
Its Hessian determinant is
$2\alpha(\alpha+1)h^\alpha |Z|^\alpha-4Y^2$, bounded away from
zero for $h\le 2c_*$. All derivatives on the rescaled support are
uniformly bounded, apart from the harmless linear terms. The
stationary phase bound is $Ch(|s|h)^{-1}$, including the Jacobian.
Summing the dyadic strips gives $C|s|^{-1}\log(2+|s|)$,
which is bounded by $C'|s|^{-5/6}$. The strips are counted in terms
of $|s|$, before the frequency scale is restored, so no power or
logarithm of $H$ is lost.

For \eqref{eq:whole-tail} we use that
$0<m\le\Omega_X\le M$ on a fixed enlargement of the support.
Take $c_0=m/2$ and $C_0=2M+2$. With $B=|u|+|s|\ge1$ we have
\[
 D=u+s((\alpha+1)|X|^\alpha+Y^2),\qquad |D|\gtrsim B
\]
there whenever $|u|$ lies outside the indicated interval. Fix $Y$.
The first $X$ derivative of $D$ is bounded by $C|s|$, and the
second derivative is a measure of total variation $O(|s|)$ on the
fixed frequency box. For $\alpha>1$ its density is
$s(\alpha+1)\alpha(\alpha-1)|X|^{\alpha-2}$, which is integrable near
$X=0$, while for $\alpha=1$ the second derivative of $|X|$ is
$2\delta_0$. Two integrations by parts in
$X$ bound the integral by the total variation of
$\partial_X(D^{-1}\partial_X(a/D))$, integrated in $Y$. The quotients
are taken on the enlarged support and extended by zero where the
amplitude vanishes outside it. The resulting bound is
\[
 C\bigl(B^{-2}+|s|B^{-3}+s^2 B^{-4}\bigr)\lesssim B^{-2}.
\]
The measure term includes the boundary contribution at $X=0$.
For $B<1$ use the size bound. In the remaining region
$|u|\sim |s|$ we apply \eqref{eq:whole-decay}, proving
\eqref{eq:whole-max}.
\end{proof}

\subsection{The upper bound on one annulus}

The estimate \eqref{eq:whole-max} has two useful consequences.
Its right-hand side has integral $O((1+S)^{1/6})$ in $u$, and it is
bounded by $C|u|^{-5/6}$ independently of $S$. The first gives
$p=2$ and the second gives $p=12/5$.

\begin{proposition}\label{prop:ell-max}
The upper bound in \eqref{eq:intro-maximal-def} holds. In particular,
if $\partial_tw-i\omega_+(D)w=F$, $0<T\le1$ and $H\ge1$, then
\begin{equation}\label{eq:def-max-retarded}
 \|P_H^\rho w\|_{L^2_xL^\infty_{y,T}}
 \lesssim H^{\kappa_\alpha}
 \bigl(\|P_H^\rho w(0)\|_2+\|P_H^\rho F\|_{L^1_TL^2}\bigr).
\end{equation}
\end{proposition}

\begin{proof}
By \eqref{eq:packet-rescale} it suffices to work at unit
frequency on $[0,S]$.

Choose a smooth cutoff $\chi$ equal to one on the normalized
annulus. For measurable $v(u)$ and $s(u)\in[0,S]$, put
$\mathcal TG(u)=(U_+(s(u))\chi(D)G)(u,v(u))$.
The kernel of $\mathcal T\mathcal T^*$ is, up to the Fourier
normalization,
\[
 k\bigl(u-u',v(u)-v(u'),s(u)-s(u')\bigr)
\]
with amplitude $|\chi|^2$. The majorant in \eqref{eq:whole-max}
has $L^1$ norm $O((1+S)^{1/6})$. Young's inequality gives
$\|\mathcal T\|_{2\to2}\lesssim(1+S)^{1/12}$.
On the other hand the same kernel is bounded by $C|u-u'|^{-5/6}$
for all $S$. The Hardy--Littlewood--Sobolev inequality \cite{Lieb1983} gives
\[
 \|\mathcal T\mathcal T^*h\|_{12/5}\lesssim\|h\|_{12/7},
 \qquad \|\mathcal T G\|_{12/5}\lesssim\|G\|_2.
\]
Interpolation gives the factor $(1+S)^{1/p-5/12}$ for
$2\le p\le12/5$. For larger $p$ interpolate with the pointwise
$L^2$ bound on the fixed annulus. All constants are independent of
the measurable choices. To take the supremum, first maximize over
a finite subset of a countable dense set in $\R\times[0,S]$,
then use continuity and monotone convergence.

For \eqref{eq:def-max-retarded} use the bound at $p=2$ on each
translated interval $[s,T]$ in Duhamel's formula, followed by
Minkowski's inequality. For $H=1$, Bernstein in $y$ and the
fundamental theorem of calculus in time give the homogeneous bound
by $C(\|g\|_2+T\|\omega_+(D)g\|_2)\lesssim\|g\|_2$ on the low block.
\end{proof}

\subsection{Summing the annuli at the critical index}

For the planar group, write
\[
 U(t)u_0=\sum_{k\ge0}U(t)\Delta_k u_0,\qquad
 \|u_0\|_s^2\sim\sum_{k\ge0}2^{2ks}\|\Delta_k u_0\|_2^2 .
\]
At $s=s(p)$ the triangle inequality in the maximal norm would
require an $\ell^1$ sum where the data give only $\ell^2$.
Instead we linearize the supremum once, before summing. For fixed
$x,x'$ the time difference $h=|t(x)-t(x')|$ is then the same for
every $k$. Only those frequencies with $2^{2k}h\sim|x-x'|$ can
contribute a stationary point. We give the argument for the whole
fractional family.

\begin{proof}[Proof of Corollary~\ref{cor:full-maximal}]
Propositions~\ref{prop:packet} and~\ref{prop:ell-max} establish
the two bounds in \eqref{eq:intro-maximal-def} of
Theorem~\ref{thm:intro-maximal}. Taking $T=1$ gives
\[
 \mathfrak M_p(H,1)\asymp H^{\ell_\alpha(p)}.
\]
On a single annulus $\|g\|_{E^\ell_\alpha}\sim H^\ell\|g\|_2$,
so the lower bound forces $\ell\ge\ell_\alpha(p)$.
Conversely, if $\ell>\ell_\alpha(p)$, the upper bound and
Cauchy--Schwarz give
\begin{align*}
 \sum_{H\ge2}\|U_+(t)P_H^\rho f\|_{L^p_xL^\infty_{y,[0,1]}}
 &\lesssim \sum_{H\ge2}H^{\ell_\alpha(p)}\|P_H^\rho f\|_2\\
 &\lesssim
 \left(\sum_{H\ge2} H^{-2(\ell-\ell_\alpha(p))}\right)^{1/2}
 \|f\|_{E^\ell_\alpha}.
\end{align*}
For the low block we interpolate between the $p=2$ estimate
in the proof of Proposition~\ref{prop:ell-max} and the
pointwise bound from Bernstein's inequality.

At $\ell=\ell_\alpha(p)$ the numerical series on the
right diverges. For $p=\infty$ equality fails already at $t=0$. Indeed, take
$L^2$-normalized bumps $g_H$ obtained by anisotropic dilation from a
fixed bump with nonnegative Fourier transform in a unit annulus.
On $m$ disjoint annuli the sum $\sum_H H^{-d_\alpha/2}g_H$
has $E^{d_\alpha/2}_\alpha$ norm comparable to $\sqrt m$ and
value comparable to $m$ at the origin.

For $2<p<\infty$ we return to the kernel estimates of
Lemma~\ref{lem:whole-shell}. Set $\ell=\ell_\alpha(p)$ and
linearize the supremum on $[0,1]$ once for the entire sum.
For finitely many high annuli consider the operator on sequences
\[
 (g_H)_H\longmapsto
 \sum_{H\ge2}H^{-\ell}
 (U_+(t(x))\chi_H(D)g_H)(x,y(x)),
\]
where $\chi_H$ equals one on the support of $\psi_H$ and has fixed
rescaled profile. Its composition with its adjoint has a sum of
kernels, one per annulus, since the domain is $\ell^2_H(L^2)$.
Write $z=|x-x'|>0$, $h=|t(x)-t(x')|\le1$ and
$b=d_\alpha-2\ell$. We claim that the resulting kernel $K$ satisfies
\begin{equation}\label{eq:summed-majorant}
 |K(x,x')|\lesssim_p z^{-2/p}.
\end{equation}
Keep the same $h$ in all the summands. In normalized variables the
absolute longitudinal and time differences are $H^{1/\alpha}z$
and $L_Hh$, respectively. Thus \eqref{eq:whole-tail} applies unless
\begin{equation}\label{eq:matched-scales}
 c_0 Hh\le z\le C_0 Hh .
\end{equation}
The sum outside \eqref{eq:matched-scales} is bounded by
\[
 C\sum_{H\ge2} H^b(1+H^{1/\alpha}z)^{-2}
 \le C\sum_{H\ge2} H^{2/(\alpha p)}(1+H^{1/\alpha}z)^{-2}
 \lesssim_p z^{-2/p},
\]
where the first branch of \eqref{eq:rq} gives $b\le2/(\alpha p)$.
The last inequality follows by splitting at $H=z^{-\alpha}$.

If $h=0$, no scales remain. Otherwise \eqref{eq:matched-scales}
allows only a bounded number of dyadic $H$, all comparable to $z/h$.
By \eqref{eq:whole-decay}, each term is bounded by
\[
 C H^b(1+H^{1/\alpha}z)^{-5/6}.
\]
For $p\ge12/5$, use $b\le2/(\alpha p)$ and $2/p\le5/6$.
For $2<p<12/5$ the second branch in \eqref{eq:rq} gives
$b-5/(6\alpha)=5/6-2/p<0$. Since $H\gtrsim z$, the bound becomes
\[
 C z^{-5/6}H^{5/6-2/p}\lesssim z^{-2/p}.
\]
This proves \eqref{eq:summed-majorant}, including $p=12/5$.
At $p=12/5$ the last majorant for an individual scale gives
only $O(z^{-2/p})$ when $H\ge z^{-\alpha}$, with no further decay
in $H$. The bounded number of scales in \eqref{eq:matched-scales}
is therefore essential here. Taking a separate supremum
over time on each annulus would lose this restriction.

Since $0<2/p<1$, the Hardy--Littlewood--Sobolev inequality from
$L^{p'}$ to $L^p$ gives the operator bound uniformly in the
truncation. Take $g_H=H^\ell P_H^\rho f$ and maximize over finite sets
of space-time points in the transverse and time variables as before.
Since $\sum_H\|g_H\|_2^2\lesssim\|f\|_{E^\ell_\alpha}^2$, this
proves the estimate for $f$ with compact Fourier support. For
general $f$, the frequency truncations converge in $E^\ell_\alpha$.
Their evolutions are Cauchy in the maximal norm by the estimate
just proved, and converge to $U_+(t)f$ in $C([0,1];L^2)$ by
unitarity. Both limits agree as distributions.
For $p=2$ the majorant would be $z^{-1}$, outside the range of this
argument.

To recover the planar result, take $\alpha=2$ and
$H=2^{2k}$ in the single-annulus calculation. The two possible
powers of $2^k$ on $[0,1]$ are $1-1/p$ and
\[
 1-1/p+3(1/p-5/12)=2/p-1/4 .
\]
The preceding summation gives the larger of these indices, including
the point where they agree. In particular, at $p=3$ it gives
$\|U(t)u_0\|_{L^3_xL^\infty_{y,1}}\lesssim\|u_0\|_{2/3}$.
\end{proof}

\begin{remark}[Maximal estimates on the whole time axis]
	\label{rem:global-minus}
	A closer look at the proof of Corollary~\ref{cor:full-maximal}
	shows that, for $12/5\le p<\infty$, the estimate for $U_+$ holds on
	the whole time axis. For $U_-$ the absence of a fold allows
	us to go further and reach every finite $p>2$.

	More precisely, let $1\le\alpha\le2$ and set
	\[
	\ell_0(p)=\frac{d_\alpha}{2}-\frac{1}{\alpha p}.
	\]
	Then, for $\wh f\in C_c^\infty(\R^2\setminus\{0\})$, we have
	\begin{align}
		\|U_+(t)f\|_{L^p_xL^\infty_{y,t}}
		&\lesssim_{\alpha,p}
		\|\varrho_\alpha(D)^{\ell_0(p)}f\|_2,
		&&12/5\le p<\infty,
		\label{eq:global-plus}\\
		\|U_-(t)f\|_{L^p_xL^\infty_{y,t}}
		&\lesssim_{\alpha,p}
		\|\varrho_\alpha(D)^{\ell_0(p)}f\|_2,
		&&2<p<\infty,
		\label{eq:global-minus}
	\end{align}
	where the supremum is taken over all $(y,t)\in\R^2$.

	When $\alpha=2$, the norm on the right-hand side reduces to
	$\||\nabla|^{1-1/p}f\|_2$. In particular, the estimate
	\eqref{eq:zk-answer} at $p=3$ holds for all time. We recall
	that Gr\"unrock \cite[(18)]{Grunrock2015} had already obtained
	a global maximal estimate for the planar ZK group at $p=4$,
	with the Fourier weight
	\[
	|3\xi^2-\eta^2|^{1/4}\langle\eta\rangle^{1/4+\eps}.
	\]
	This weight vanishes on the fold and grows at most like
	$\langle(\xi,\eta)\rangle^{3/4+\eps}$. In \eqref{eq:global-plus} the corresponding
	norm at $p=4$ is $\|f\|_{\dot H^{3/4}}$.

	We give the details of the argument. As the estimates are
	homogeneous, we take a smooth partition of unity in
	$\varrho_\alpha$ over all dyadic scales $H\in2^\Z$.
	We first restrict the sum to finitely many annuli and
	linearize the supremum as in the proof of
	Corollary~\ref{cor:full-maximal}. Write
	\[
	z=|x-x'|>0,\qquad h=|t(x)-t(x')|,\qquad
	u_H=H^{1/\alpha}z.
	\]
	With the choice $\ell=\ell_0(p)$, the factor multiplying
	the normalized kernel on each annulus in the $TT^*$ argument
	is
	\[
	H^{d_\alpha-2\ell_0(p)}
	=H^{2/(\alpha p)}
	=z^{-2/p}u_H^{2/p}.
	\]
	It suffices, as before, to bound the sum of the kernels
	by $Cz^{-2/p}$, uniformly in the choice of $y(x)$ and $t(x)$.

	\emph{The plus sign.}
	By \eqref{eq:whole-tail}, the contribution of the annuli
	outside \eqref{eq:matched-scales} is bounded by
	\[
	C z^{-2/p}\sum_{H\in2^\Z}
	u_H^{2/p}(1+u_H)^{-2}
	\lesssim_{\alpha,p} z^{-2/p}.
	\]
	If $h=0$, this accounts for the whole sum. Otherwise the
	remaining annuli satisfy $H\sim z/h$, and hence there are
	only a bounded number of them. On each of these annuli
	$L_Hh\sim u_H$, so that \eqref{eq:whole-decay} gives the bound
	\[
	C z^{-2/p}u_H^{2/p}(1+u_H)^{-5/6}
	\lesssim z^{-2/p},
	\qquad p\ge12/5.
	\]
	The argument nowhere requires an upper bound on $h$.
	At $p=12/5$ it is essential that the same time difference
	$h$ occurs in every summand, since the last estimate gives
	no decay in $u_H$ as $u_H\to\infty$.

	The restriction $p\ge12/5$ is necessary even for data
	supported in a fixed annulus. Indeed, for $2\le p<12/5$
	the construction in Proposition~\ref{prop:packet} gives
	an $L^2$-normalized packet whose maximal norm on $[0,T]$
	is bounded below by
	\[
	cT^{1/p-5/12}.
	\]
	One may replace the characteristic function of the packet
	box by a smooth nonnegative bump, since the estimate for
	the phase is uniform throughout the box. The homogeneous
	norm on the right-hand side of \eqref{eq:global-plus}
	remains bounded independently of $T$, whereas the last
	lower bound tends to infinity with $T$.

	\emph{The minus sign.}
	Here the geometry of the phase is simpler. Let $k_-$
	denote the normalized kernel associated with
	\[
	\Omega_-(X,Y)=X(Y^2-|X|^\alpha).
	\]
	For $X\ne0$ we have
	\[
	\det D^2\Omega_-(X,Y)
	=-2\alpha(\alpha+1)|X|^\alpha-4Y^2.
	\]
	Thus, away from the axis $X=0$, stationary phase gives
	decay of order $|s|^{-1}$ on the normalized annulus.
	Near the axis we have $|Y|\sim1$ and proceed as in the
	proof of Lemma~\ref{lem:whole-shell}. For $|s|\ge2$,
	the strip $|X|\le|s|^{-1}$ contributes $O(|s|^{-1})$.
	On each of the remaining dyadic strips $|X|\sim\delta$
	we set $X=\delta Z$. After division by $s\delta$,
	the nonlinear part of the phase becomes
	\[
	ZY^2-\delta^\alpha Z|Z|^\alpha.
	\]
	Its Hessian determinant is bounded away from zero uniformly
	in $\delta$, since $|Y|\sim1$. Stationary phase therefore
	gives a bound of order
	$\delta(|s|\delta)^{-1}=|s|^{-1}$ on each strip.
	Summing over the strips, we obtain
	\[
	\sup_{u,v}|k_-(u,v,s)|
	\lesssim\frac{\log(2+|s|)}{1+|s|}.
	\]

	If $|u|\ge C|s|$, with $C$ sufficiently large, two
	integrations by parts in $X$, as in the proof of
	\eqref{eq:whole-tail}, give
	\[
	|k_-(u,v,s)|\lesssim(1+|u|)^{-2}.
	\]
	In the complementary region $|s|\gtrsim|u|$, and the
	preceding stationary phase estimate applies. We conclude
	that
	\[
	\sup_{v,s}|k_-(u,v,s)|
	\lesssim\frac{\log(2+|u|)}{1+|u|}.
	\]
	Consequently, the sum of the absolute values of the
	kernels is bounded by
	\[
	C z^{-2/p}\sum_{H\in2^\Z}
	u_H^{2/p}\frac{\log(2+u_H)}{1+u_H}
	\lesssim_{\alpha,p} z^{-2/p}.
	\]
	The sum converges at both ends, since $u_H$ runs through
	a geometric progression and $0<2/p<1$. In particular,
	for the minus sign we may take the supremum in $y$ and
	$t$ on each annulus before summing over frequencies.

	To finish the proof of both estimates, we apply the
	one-dimensional Hardy--Littlewood--Sobolev inequality
	to the kernel $|x-x'|^{-2/p}$. This gives the desired
	bound from $L^{p'}_x$ to $L^p_x$ for $TT^*$, uniformly
	in the frequency truncation. The finite-maximum argument
	in the proof of Corollary~\ref{cor:full-maximal} applies
	without change, with a countable dense subset of
	$\R_y\times\R_t$ in place of one of $\R_y\times[0,1]$.

	Both estimates extend by density to the completion of
	the initial class of data in the corresponding homogeneous
	norm. Indeed, since $2\ell_0(p)<d_\alpha$, the function
	$\varrho_\alpha^{-2\ell_0(p)}$ is locally integrable at
	the origin. Cauchy--Schwarz on the Fourier side then
	identifies the limits with $U_\pm(t)f$ in the sense of
	distributions.

	Finally, the exponent $\ell_0(p)$ is forced by scaling.
	Suppose the estimate holds with $\ell$ in place of
	$\ell_0(p)$. Applying the dilation in \eqref{eq:packet-rescale}
	at $t=0$ to a fixed nonzero profile gives, for every $H>0$,
	\[
	H^{d_\alpha/2-1/(\alpha p)}\lesssim H^\ell.
	\]
	Letting $H$ tend to zero and to infinity yields
	$\ell=\ell_0(p)$ for either sign.
\end{remark}

\section{Frequency localization}
\label{sec:notation}

Two technical points arise when a frequency block meets $\xi=0$.
First we need smooth cutoffs, even though the phase itself is only
finitely differentiable there. Second we must retain boundedness on
mixed norms with an $L^\infty$ factor. A smooth radius takes care of
the cutoffs. For the factors coming from the phase we estimate the
$L^1$ norm of the convolution kernel directly.

\subsection{A smooth anisotropic gauge}
\label{subsec:gauge}

The projections use $\varrho_\alpha$ while the dispersion relation
keeps the original symbol $\rho_\alpha$. We record the derivatives
of the radius because the transverse derivative enters the cubic
correction in Section~\ref{sec:smoothing}.

\begin{lemma}
\label{lem:gauge}
For $1\le\alpha\le2$ let $\varrho_\alpha:\R^2\to[0,\infty)$ be defined
by $\varrho_\alpha(0)=0$ and, for $\zeta=(\xi,\eta)\ne0$, by the unique
$\varrho>0$ with
\begin{equation}
\label{eq:gauge-def}
 \frac{\xi^2}{\varrho^{2/\alpha}}+\frac{\eta^2}{\varrho}=1 .
\end{equation}
Then $\varrho_\alpha\in C^\infty(\R^2\setminus\{0\})$, it is even in
each variable, it is anisotropically homogeneous,
\begin{equation}
\label{eq:gauge-homog}
 \varrho_\alpha\bigl(\lambda^{1/\alpha}\xi,\lambda^{1/2}\eta\bigr)
 =\lambda\,\varrho_\alpha(\xi,\eta),\qquad\lambda>0,
\end{equation}
it satisfies $\varrho_\alpha(\xi,0)=|\xi|^\alpha$,
$\varrho_\alpha(0,\eta)=\eta^2$ and
\begin{equation}
\label{eq:gauge-equiv}
 \tfrac12\rho_\alpha\le\varrho_\alpha\le\rho_\alpha ,
\end{equation}
and there are smooth functions $g_1,g_2$ on $\R^2\setminus\{0\}$,
anisotropically homogeneous of degree $0$ and even in each variable,
with
\begin{equation}
\label{eq:gauge-grad}
 \partial_\xi\varrho_\alpha=\xi\,\varrho_\alpha^{1-2/\alpha}g_1,
 \qquad
 \partial_\eta\varrho_\alpha=\eta\,g_2,
 \qquad
 g_2(\xi,0)=\alpha,\quad g_2(0,\eta)=2 .
\end{equation}
In particular $|\partial_\xi\varrho_\alpha|\lesssim\varrho_\alpha^{1-1/\alpha}$
and $|\partial_\eta\varrho_\alpha|\lesssim\varrho_\alpha^{1/2}$ on
$\varrho_\alpha\sim H$, and after the rescaling
$(\xi,\eta)\mapsto(H^{1/\alpha}\xi,H^{1/2}\eta)$ all derivatives of
$\varrho_\alpha/H$ of every order are bounded uniformly in $H$ on the
unit annulus.
\end{lemma}

\begin{proof}
Set $\Phi(\varrho;\zeta)=\xi^2\varrho^{-2/\alpha}+\eta^2\varrho^{-1}-1$.
For $\zeta\ne0$ the map $\varrho\mapsto\Phi$ is smooth and strictly
decreasing on $(0,\infty)$, with limits $+\infty$ and $-1$; hence
\eqref{eq:gauge-def} has a unique root and
$\partial_\varrho\Phi
=-\tfrac2\alpha\xi^2\varrho^{-2/\alpha-1}-\eta^2\varrho^{-2}<0$, so the
implicit function theorem gives $\varrho_\alpha\in
C^\infty(\R^2\setminus\{0\})$.  Since $\Phi$ depends on $\zeta$ only
through $\xi^2,\eta^2$, the gauge is even in each variable.  Replacing
$(\xi,\eta)$ by $(\lambda^{1/\alpha}\xi,\lambda^{1/2}\eta)$ and
$\varrho$ by $\lambda\varrho$ leaves \eqref{eq:gauge-def} unchanged,
which is \eqref{eq:gauge-homog}.  Each summand in \eqref{eq:gauge-def}
is at most one, whence $|\xi|^\alpha\le\varrho_\alpha$ and
$\eta^2\le\varrho_\alpha$, so $\varrho_\alpha\ge\tfrac12\rho_\alpha$;
conversely at $\varrho=\rho_\alpha$ one has
$\xi^2\rho_\alpha^{-2/\alpha}+\eta^2\rho_\alpha^{-1}
\le(|\xi|^\alpha+\eta^2)\rho_\alpha^{-1}=1$, so
$\Phi(\rho_\alpha;\zeta)\le0$ and therefore
$\varrho_\alpha\le\rho_\alpha$ by monotonicity.  Implicit
differentiation of \eqref{eq:gauge-def} gives
\[
 \partial_\eta\varrho_\alpha
 =\frac{2\eta\varrho^{-1}}
 {\tfrac2\alpha\xi^2\varrho^{-2/\alpha-1}+\eta^2\varrho^{-2}},
 \qquad
 \partial_\xi\varrho_\alpha
 =\frac{2\xi\varrho^{-2/\alpha}}
 {\tfrac2\alpha\xi^2\varrho^{-2/\alpha-1}+\eta^2\varrho^{-2}},
\]
and the displayed denominators are positive and smooth away from the
origin; evaluating at $\eta=0$ and at $\xi=0$ gives the two stated
values of $g_2$.  Homogeneity of the derivatives follows from
\eqref{eq:gauge-homog}, and the final assertion is
\eqref{eq:gauge-homog} applied to $\lambda=H$.
\end{proof}

All anisotropic projections and shell cutoffs are henceforth built
from $\varrho_\alpha$, and we keep the projection notation $P_H^\rho$.
We retain $\rho_\alpha$ in the definition of $E^\ell_\alpha$
in \eqref{eq:Er}. Replacing it by $\varrho_\alpha$ gives an
equivalent norm.  Auxiliary differential multipliers are written
explicitly as $\langle\varrho_\alpha(D)\rangle^\gamma$; at the origin
they may be smoothly extended inside the fixed low block, which is
always estimated separately.  The phase and its velocity keep the exact
symbols $\omega_+=\xi\rho_\alpha$ and
$\partial_\xi\omega_+=(\alpha+1)|\xi|^\alpha+\eta^2$.  Their lack of
smoothness on the longitudinal axis is handled by the Wiener bounds
below.

\subsection{Multipliers near the longitudinal axis}

The Wiener algebra on $\R^d$ is the
space of Fourier transforms of integrable functions (\cite{Wiener1932,Rudin1962,Katznelson2004}),
\[
 A(\R^d):=\bigl\{m=\wh k:\ k\in L^1(\R^d)\bigr\},
 \qquad
 \|m\|_{A}:=\|\check m\|_{L^1}=\|k\|_{L^1}.
\]
With the normalization of \S\ref{subsec:equation}, the multiplier with
symbol $m\in A(\R^d)$ is the convolution $m(D)f=\check m*f$.  Hence
$m(D)$ is bounded on the mixed Lebesgue spaces used below, with norm
at most $\|m\|_A$ by Minkowski's inequality and translation invariance.
Since $\wh{k_1*k_2}=\wh{k_1}\,\wh{k_2}$,
Young's inequality shows that $A(\R^d)$ is a commutative Banach algebra
under pointwise multiplication:
\[
 \|m_1m_2\|_A\le\|m_1\|_A\|m_2\|_A .
\]
The norm is invariant under modulations $m\mapsto e^{ia\cdot\zeta}m$
and under invertible linear changes of variables $m\mapsto m\circ L$,
because these act on $\check m$ by a translation and by an
$L^1$-preserving dilation.  We may therefore compute the norm of a
symbol on a dyadic block after rescaling the block to unit size.

By the Riemann--Lebesgue lemma, $A(\R^d)\subset C_0(\R^d)$.  In
particular $A(\R^d)$ has no unit: the constant function $1=\wh{\delta_0}$
is the transform of a measure, not of an integrable function.  Since
$e^m$ tends to one at infinity, exponentials cannot be taken in $A$
itself.  We therefore use the unitization (\cite{Kaniuth2009})
\[
 A^+(\R^d):=\mathbb C1\oplus A(\R^d)
 =\bigl\{c+m:\ c\in\mathbb C,\ m\in A(\R^d)\bigr\},
 \qquad
 \|c+m\|_{A^+}:=|c|+\|m\|_A .
\]
Equivalently, $A^+(\R^d)$ consists of the Fourier transforms of the
finite measures $c\,\delta_0+k\,dx$ with $k\in L^1$, normed by total
variation, and $(c+m)(D)f=cf+\check m*f$.  It is a unital commutative
Banach algebra containing $A(\R^d)$ as a closed ideal of codimension
one; the constant $c$ is the limit of $c+m$ at infinity.  We write $A$
and $A^+$ when the dimension is clear from the context.  These roman
letters always denote the Wiener algebra and its unitization; they
should not be confused with the calligraphic spacetime quantities
$\mathcal A^\pm(T)$ of Section~\ref{sec:smoothing}.

The exponential series converges in $A^+$. For $m\in A$,
\[
 e^m=1+\sum_{j\ge1}\frac{m^j}{j!}\in A^+,\qquad
 e^m-1\in A,\qquad
 \|e^m-1\|_A\le e^{\|m\|_A}-1,
\]
and $\|\chi e^m\|_A\le\|\chi\|_A e^{\|m\|_A}$ for every $\chi\in A$.
More generally, we use the Wiener--L\'evy theorem in the following
form (\cite{Levy1935,Gelfand1941,Kaniuth2009}).  If $c+m\in A^+$ and $F$ is holomorphic in a neighborhood of the
closure of $\{c+m(\zeta):\zeta\in\R^d\}$, a set that contains $c$, then
$F(c+m)\in A^+$ (\cite{HelsonKahaneKatznelsonRudin1959}).  If moreover $c=0$ and $F(0)=0$, then $F(m)\in A$.

\begin{lemma}
\label{lem:wiener}
Let $\alpha>0$ and let $\chi\in C^\infty_c(\R)$.  Then
$|\cdot|^\alpha\chi\in A(\R)$ and $\xi|\xi|^\alpha\chi\in A(\R)$.
Consequently, for every $\chi_1,\chi_2\in C_c^\infty(\R)$,
\begin{equation}
\label{eq:wiener-average}
 \sup_{0\le s\le1}
 \Bigl\|\,\chi_1(\varsigma)\chi_2(\xi)\,|\xi+s\varsigma|^\alpha\Bigr\|
 _{A(\R^2)}<\infty,
 \qquad
 \Bigl\|\chi_1(\varsigma)\chi_2(\xi)
 \int_0^1|\xi+s\varsigma|^\alpha\dd s\Bigr\|_{A(\R^2)}<\infty .
\end{equation}
\end{lemma}

\begin{proof}
A dyadic decomposition near zero gives the requisite kernel bound
without an asymptotic expansion.  If $G_\beta(\xi)=|\xi|^\beta\chi(\xi)$,
$\beta>0$, its part away from zero has a Schwartz kernel.  The piece
$G_{\beta,j}$ supported where $|\xi|\sim2^{-j}$ satisfies, for every
$M$, by rescaling and integration by parts,
\[
 |\check G_{\beta,j}(x)|
 \le C_{\beta,M}2^{-j(\beta+1)}(1+2^{-j}|x|)^{-M},
 \qquad \|\check G_{\beta,j}\|_1\le C_\beta2^{-j\beta}.
\]
Summing with $M>\beta+1$, and splitting at $2^j\sim|x|$ when
$|x|\ge1$, proves
\[
 |\check G_\beta(x)|\le C_{\beta,\chi}\langle x\rangle^{-1-\beta}.
\]
The same decomposition for $\xi|\xi|^\alpha\chi$ gives exponent
$2+\alpha$ in the decay.  Both kernels are integrable.  For
\eqref{eq:wiener-average} write $G=|\cdot|^\alpha\wt\chi$ with
$\wt\chi=1$ on the compact set where $\xi+s\varsigma$ ranges, so that
$|\xi+s\varsigma|^\alpha=G(\xi+s\varsigma)$ there, and expand
$G(\xi+s\varsigma)=\int_\R\check G(w)e^{iw\xi}e^{isw\varsigma}\dd w$.
Each factor $e^{iw\xi}e^{isw\varsigma}$ is a character of $\R^2$ and
hence has $A$-norm one after multiplication by $\chi_1\otimes\chi_2$,
up to the fixed constant $\|\chi_1\otimes\chi_2\|_{A(\R^2)}$; therefore
the $A(\R^2)$ norm is at most
$\|\check G\|_{L^1}\|\chi_1\otimes\chi_2\|_{A(\R^2)}$, uniformly in
$s\in[0,1]$.  Integrating in $s$ gives the second bound.
\end{proof}

For a bilinear symbol $m$ we use the normalization
\[
 \mathcal B_m(f,g)(z)
 =\frac1{(2\pi)^4}\iint_{\mathbb R^2\times\mathbb R^2}
 e^{iz\cdot(\theta+\zeta)}m(\theta,\zeta)
          \widehat f(\theta)\widehat g(\zeta)\dd\theta\dd\zeta .
\]
The notation $\Pi_m$ denotes the same bilinear multiplier.
Lemma~\ref{lem:wiener} is used in two ways.  First, a bilinear
multiplier whose symbol, after rescaling the blocks to unit size, lies
in $A(\R^4)$ with a bounded norm satisfies
\begin{equation}
\label{eq:wiener-bilinear}
 \|\mathcal B_m(f,g)\|_{L^2}\le\|m\|_{A}\,\|f\|_{L^\infty}\|g\|_{L^2},
\end{equation}
because the inverse transform of $m$ is the kernel of $\mathcal B_m$
and Minkowski's inequality applies; this replaces every appeal to
smoothness of $|\xi|^\alpha$ across the axis in a Coifman--Meyer bound.
Second, the following estimate permits us to absorb the longitudinal
oscillation into the amplitude on the low longitudinal block.

\begin{lemma}
\label{lem:wiener-phase}
Let $\chi\in C_c^\infty(\R)$ be supported in $|\xi|\le C_0$.  Then
\begin{equation}
\label{eq:wiener-phase}
 \sup_{|t|\le1}\ \bigl\|\chi(\xi)e^{-it\xi|\xi|^\alpha}\bigr\|_{A(\R)}
 <\infty ,
 \qquad
 \int_{-1}^{1}
 \bigl\|\partial_t\bigl(\chi(\xi)e^{-it\xi|\xi|^\alpha}\bigr)
 \bigr\|_{A(\R)}\dd t<\infty .
\end{equation}
\end{lemma}

\begin{proof}
Choose $\widetilde\chi\in C_c^\infty$ equal to one on $\supp\chi$
and set $F(\xi)=\xi|\xi|^\alpha\widetilde\chi(\xi)\in A$.
The series in the unitized algebra gives
\[
 \chi e^{-itF}=\chi+\sum_{j\ge1}\frac{(-it)^j}{j!}\chi F^j,
 \qquad \|\chi e^{-itF}\|_A\le\|\chi\|_A e^{|t|\|F\|_A}.
\]
It is differentiable in $A$, with derivative $-i\chi F e^{-itF}$.
Consequently the two bounds in \eqref{eq:wiener-phase} follow, with
the second at most $2\|\chi\|_A\|F\|_Ae^{\|F\|_A}$.
Moreover, choosing the absolutely continuous $L^1$ representative
$k_t=\mathcal F^{-1}(\chi e^{-itF})$, the fundamental theorem of
calculus in $L^1$ gives
\[
 \int_\R\sup_{|t|\le1}|k_t(x)|\dd x
 \le \|k_0\|_1+\int_{-1}^1\|\partial_t k_t\|_1\dd t<\infty.
\]
We use this bound when a maximal estimate requires a supremum over
time.
\end{proof}

\subsection{Littlewood--Paley projections}
\label{subsec:LP}

Recall that $\D=\{2^k:k\in\N_0\}$.  For $N\in\D$, $P_N$ is a smooth isotropic
Littlewood--Paley projection to $|\zeta|=|(\xi,\eta)|\sim N$, with
$P_{\le1}$ the low-frequency projection; $P^x_\lambda P^y_\mu$ is a
product projection to $|\xi|\sim\lambda$ and $|\eta|\sim\mu$; and
$P^\rho_H$ is the anisotropic projection with symbol
$\psi_H:=\psi(\varrho_\alpha/H)$, $\psi\in C_c^\infty(0,\infty)$,
localizing to $\Ann_H=\{\varrho_\alpha\sim
H\}$, with the low block chosen so that
$\sum_{H\in\D}\psi_H=1$. We write
$P^\rho_{\sim H}$ for a projection to a fixed enlargement of $\Ann_H$,
normalized so that $P^\rho_{\sim H}P^\rho_H=P^\rho_H$, and
$P^\rho_{\ll H}$ for a projection to
$\{\rho_\alpha\le\varepsilon_{\rm lh}H\}$, where
$\varepsilon_{\rm lh}>0$ is a sufficiently small fixed constant.  We write
\begin{equation}
\label{eq:Lblock}
 L_{\lambda,\mu}:=\lambda^\alpha+\mu^2,
\end{equation}
so that $L_{\lambda,\mu}\sim 1+\rho_\alpha$ on the corresponding
product block. We will use \eqref{eq:measure} together with
\begin{equation}
\label{eq:lambdamu}
 \lambda\mu\le L_{\lambda,\mu}^{\frac1\alpha+\frac12}
 =L_{\lambda,\mu}^{d_\alpha},
\end{equation}
where equality of the powers follows from the definition of $d_\alpha$.
We write $A\lesssim B$ when $A\le CB$ with
$C$ depending only on $\alpha$, on fixed cutoffs and on displayed
regularity gaps, and $a+$ for $a+\eps$ with $\eps>0$ arbitrarily small
and fixed.  The letter $\tau$ always denotes the regularity index of a
smoothing norm, $\vartheta$ the short-time exponent, and $\Delta$ without
a subscript denotes the Laplacian. In particular $\Delta_k=P_{2^k}$
in the isotropic decomposition.

For a symbol $b(x,y,\xi,\eta)$ we use the Kohn--Nirenberg quantization (\cite{KohnNirenberg,HormanderIII,TaylorPDO})
\[
 \Op(b)f(x,y)=\frac1{(2\pi)^2}\int_{\R^4}
 e^{i((x-x')\xi+(y-y')\eta)}b(x,y,\xi,\eta)f(x',y')
 \dd x'\dd y'\dd\xi\dd\eta,
\]
and write $b(D)=\Op(b(\xi,\eta))$ when the symbol does not depend on
$(x,y)$.  We distinguish two cases.
\begin{enumerate}[label=\textup{(\alph*)},leftmargin=2.7em]
\item A symbol depending only on $(\xi,\eta)$ which, after rescaling of
 a finitely enlarged dyadic block, is supported in a fixed compact set
 and bounded in $C^4(\R^2)$ defines a \emph{convolution} operator whose
 kernel has a uniformly bounded $L^1$ norm: applying $(1-\Delta)^2$ in
 the frequency variables gives an integrable majorant for the rescaled
 kernel.  Finite sums and products of such multipliers retain uniform
 Wiener bounds.  On a block meeting the axis these bounds are
 supplemented by direct rescaled Wiener estimates, as in
 Lemma~\ref{lem:wiener}.  Only such multipliers are used on the
 mixed spaces $L^2_xL^\infty_{y,T}$, $L^2_yL^\infty_{x,T}$,
 $L^\infty_xL^2_{y,T}$ and $L^\infty_yL^2_{x,T}$.
\item A symbol depending also on $(x,y)$ defines a pseudodifferential
 operator, and no mixed-norm or kernel statement is inferred for it
 from the block bounds.  The only such operators below are
 multiplications by the slowly varying weights of
 \S\ref{subsec:weights} and the compositions of chart multipliers and
 weights in Section~\ref{sec:smoothing}; their bounds are proved
 explicitly there.
\end{enumerate}

\section{Product blocks and the maximal estimate for the minus sign}
\label{sec:kernels}

For $\omega_-$ there is no fold. The difficulty is that an isotropic
annulus contains points at which the two terms in the phase have
quite different sizes. We first localize to
$|\xi|\sim\lambda$, $|\eta|\sim\mu$, with the usual inhomogeneous
convention at index one. We call a symbol adapted to this product
block if it has fixed support bounds and uniformly bounded smooth
seminorms after dilation by $(\lambda,\mu)$.

\subsection{A pointwise estimate}

For comparison we record the regular part of the plus estimate
with the same localization. The argument for the two signs is
identical wherever the determinant stays away from zero.

\begin{proposition}\label{prop:ell-kernel}
On a product block in $\Ann_H$, $H\ge2$, assume
$|\det D^2\omega_+|\gtrsim H$. For an adapted amplitude and
$0<|t|\le1$ the kernel satisfies
\begin{equation}\label{eq:ell-kernel-regular}
 |K_H(x,y,t)|\lesssim\min\{\lambda\mu,\,|t|^{-1}H^{-1/2}\}.
\end{equation}
On the block $|\xi|\sim H^{1/\alpha}$, $|\eta|\sim H^{1/2}$
meeting the fold one has instead
\begin{equation}\label{eq:ell-kernel-fold}
 |K_H(x,y,t)|\lesssim
 \min\{H^{d_\alpha},|t|^{-5/6}H^{-(2\alpha-1)/(6\alpha)}\}.
\end{equation}
\end{proposition}

\begin{proposition}
\label{prop:hyp-kernel}
Let $a_{\lambda,\mu}$ be a standard product-block symbol and let
\[
 K_{\lambda,\mu}(x,y,t)=\int_{\R^2}
 e^{i(x\xi+y\eta+t\omega_-(\xi,\eta))}a_{\lambda,\mu}(\xi,\eta)
 \dd\xi\dd\eta .
\]
Then for $0<|t|\le1$ one has
$|K_{\lambda,\mu}(x,y,t)|\lesssim
\min\{\lambda\mu,\ |t|^{-1}L_{\lambda,\mu}^{-1/2}\}$, uniformly in
$\alpha\in[1,2]$ and in the block.
\end{proposition}

\begin{proof}[Proof of Propositions~\ref{prop:ell-kernel} and~\ref{prop:hyp-kernel}]
The fold estimate follows at once from \eqref{eq:whole-decay}
by dilation. On every other block under consideration,
$|\det D^2\omega_\sigma|\sim L_{\lambda,\mu}$ by hypothesis
for the plus sign and by \eqref{eq:grad-hyp} for the minus sign.
We always have the size bound $C\lambda\mu$.

First suppose $\lambda\ge2$. On either half-plane write
$(\xi,\eta)=(\lambda X,\mu Y)$, so $|X|\sim1$ and $|Y|\lesssim1$.
Write the rescaled phase as
\[
 \Phi(X,Y)=\lambda xX+\mu yY+
 t\lambda\mu^2XY^2+\sigma t\lambda^{\alpha+1}X|X|^\alpha .
\]
The two oscillation parameters and their combined scale are
\begin{equation}\label{eq:block-parameters}
 \Lambda_1=|t|\lambda\mu^2,\qquad
 \Lambda_2=|t|\lambda^{\alpha+1},\qquad
 \Lambda_*=|t|\lambda\mu L_{\lambda,\mu}^{1/2}.
\end{equation}
Thus
\begin{equation}\label{eq:block-parameter-relation}
 |\det D^2\Phi|\sim\Lambda_*^2=\Lambda_1(\Lambda_1+\Lambda_2),
 \qquad \lambda\mu/\Lambda_*=|t|^{-1}L_{\lambda,\mu}^{-1/2}.
\end{equation}
It remains to prove a bound $C/\Lambda_*$ before the Jacobian
when $\Lambda_*>1$.

If $\Lambda_2\le\Lambda_1$, all derivatives of order at least two
of $\Phi/\Lambda_1$ are bounded, and its Hessian determinant is
bounded away from zero. Two-dimensional stationary phase gives
$C/\Lambda_1\lesssim1/\Lambda_*$. If $\Lambda_2>\Lambda_1$ and
$\Lambda_1\le1$, apply van der Corput in $X$ for fixed $Y$.
Since $|\Phi_{XX}|\sim\Lambda_2$, the resulting
$C\Lambda_2^{-1/2}$ suffices.

Suppose, finally, that $\Lambda_2>\Lambda_1>1$. The quadratic
integration in $Y$ must now retain its dependence on $X$.

Write the rescaled amplitude $a(X,Y)$ through its Fourier transform
$\widehat a_Y(X,\theta)$ in the second variable.  Completing the square
gives
\[
 \int e^{i(t\lambda\mu^2XY^2+y\mu Y)}a(X,Y)\dd Y
 =c_{\sgn(tX)}\Lambda_1^{-1/2}|X|^{-1/2}
 e^{-iy^2/(4t\lambda X)} A(X),
\]
where, up to a fixed Fourier-normalization constant,
\[
 A(X)=\int\widehat a_Y(X,\theta)
 e^{i\theta Y_*}e^{-i\theta^2/(4t\lambda\mu^2X)}\dd\theta,
 \qquad Y_*=-\frac{y\mu}{2t\lambda\mu^2X}.
\]
We separate the stationary and nonstationary regions in $Y$ as
follows.  Use a finite subdivision into rescaled rectangles whose fixed
small enlargements remain regular, and a cutoff in $Y_*$ equal to one
near the transverse support and supported in its enlargement.  On the
part where this cutoff is supported, $Y_*$ and $\partial_XY_*=-Y_*/X$
are bounded, and the rapid decay of $\widehat a_Y$ together with
$\Lambda_1\ge1$ gives uniform bounds for $A$ and $\partial_XA$.  On the
complementary part $|\partial_Y\Phi|\gtrsim\Lambda_1$ on the support of
the amplitude, and we integrate by parts once in $Y$ before integrating
in $X$.  The new amplitude and its first $X$ derivative are
$O(\Lambda_1^{-1})$, since the cutoff varies only where $Y_*$ is
bounded and the mixed derivatives of the transverse phase cost
$O(\Lambda_1)$.  At fixed $Y$ one has $|\partial_X^2\Phi|\sim\Lambda_2$,
so van der Corput of order two gives
$O(\Lambda_1^{-1}\Lambda_2^{-1/2})$ before the Jacobian, which is
better than required because $\Lambda_1\ge1$.  On the stationary part,
the factor $\Lambda_1^{-1/2}$ multiplies an amplitude to which the
second oscillatory estimate applies; no absolute stationary-phase
remainder is discarded before that estimate.

On this part of the support put $\eta_*=\mu Y_*$. For
\[
 \Psi_\sigma(\xi)=x\xi+\sigma t\xi|\xi|^\alpha-y^2/(4t\xi)
\]
one has
\[
 |\lambda^2\Psi_\sigma''(\lambda X)|
 =\frac{|t|\lambda}{2|X|}
   |\det D^2\omega_\sigma(\lambda X,\eta_*)|
 \sim \Lambda_2 .
\]
The fixed enlargement of the rectangle preserves the determinant
bound. Applying van der Corput once more gives
$C(\Lambda_1\Lambda_2)^{-1/2}\lesssim1/\Lambda_*$, as required.

It remains to treat the block meeting $\xi=0$, where $\lambda=1$.
If $\mu\lesssim1$, the size bound suffices for $0<|t|\le1$.
Otherwise $|\eta|\sim\mu$ and $L_{1,\mu}\sim\mu^2$.
Set $\widetilde a_t=a_{1,\mu}e^{i\sigma t\xi|\xi|^\alpha}$.
Its rescaled Wiener norm is uniformly bounded by
Lemma~\ref{lem:wiener-phase}.  Choose a fixed smooth product cutoff
$\chi_0(\xi)\psi_0(\eta/\mu)$ equal to one on its support, with
$\psi_0$ supported away from zero.  Fourier inversion of
$\widetilde a_t$, followed by this exact cutoff insertion, gives
\begin{equation}
\label{eq:wiener-transfer}
 |K_{1,\mu}(x,y,t)|\le\|\widetilde a_t\|_A
 \sup_{X,Y}|K^0_{1,\mu}(X,Y,t)|.
\end{equation}
For the polynomial-phase kernel on the right, integrate in $\xi$
first.  With $\eta=\mu v$ this yields
\[
 |K^0_{1,\mu}(X,Y,t)|
 \le C_M\mu\int_{c\le|v|\le C}
       (1+|X+t\mu^2v^2|)^{-M}\dd v.
\]
On each of the two intervals $v>0$ and $v<0$, the change of variable
$r=X+t\mu^2v^2$ has Jacobian of modulus at least $c|t|\mu^2$.
For $M>1$ the last display is bounded by $C|t|^{-1}\mu^{-1}$,
uniformly in $X,Y$.  Together with the size bound this proves
$|K_{1,\mu}|\lesssim\min\{\mu,|t|^{-1}\mu^{-1}\}$.
The proof works with either sign of the bounded longitudinal factor.
\end{proof}

\subsection{Kernel majorants}

The maximal function estimates require the following integrated
majorants, which are the anisotropic analogs of the majorants of
Kenig and Ziesler \cite{KenigZiesler2005}.

\begin{proposition}
\label{prop:majorants}
For the plus sign take $H\ge2$, $T>0$ and a smooth annular
amplitude as in Lemma~\ref{lem:whole-shell}. For the minus sign
take $0<T\le1$ and the product blocks of
Proposition~\ref{prop:hyp-kernel}. Then
\begin{align}
\label{eq:xmajor-ell}
 \int_\R\sup_{y,|t|\le T}|K_H(x,y,t)|\dd x
 &\lesssim H^{1/2}(1+T L_H)^{1/6},\\
\label{eq:xmajor-hyp}
 \int_\R\sup_{y,|t|\le T}|K_{\lambda,\mu}(x,y,t)|\dd x
 &\lesssim L_{\lambda,\mu}^{1/2}
 \bigl(1+\log(2+\lambda\mu L_{\lambda,\mu}^{1/2})\bigr),\\
\label{eq:ymajor-hyp}
 \int_\R\sup_{x,|t|\le T}|K_{\lambda,\mu}(x,y,t)|\dd y
 &\lesssim\lambda+\lambda\mu L_{\lambda,\mu}^{-1/2}
 \bigl(1+\log(2+\lambda\mu L_{\lambda,\mu}^{1/2})\bigr).
\end{align}
\end{proposition}

\begin{proof}
We first work on smooth product blocks with $\lambda\ge2$;
the axis block is treated by convolution below.  Outside the uncertainty
regions $|x|\lesssim\lambda^{-1}$ and $|y|\lesssim\mu^{-1}$,
stationary points can occur only if
\begin{equation}
\label{eq:xt-relation}
 |x|\lesssim |t|\|\partial_\xi\omega\|_{L^\infty(B)},\qquad
 |y|\lesssim |t|\|\partial_\eta\omega\|_{L^\infty(B)}.
\end{equation}
Here $B$ is the product block.  In the complementary regions,
rescaled integration by parts gives the bounds
$C_M\lambda\mu(1+\lambda|x|)^{-M}$ and
$C_M\lambda\mu(1+\mu|y|)^{-M}$, respectively.
Their integrals are $O(\mu)$ and $O(\lambda)$, respectively.

For the block $\lambda=1$, choose a fixed cutoff $\chi$ equal to one
on its longitudinal support.  With
$k_t=\mathcal F_\xi^{-1}(\chi e^{\pm it\xi|\xi|^\alpha})$, the full
kernel is exactly $k_t*_xK^0_t$, where $K^0_t$ has the same smooth
amplitude and the polynomial phase $\xi\eta^2$.
Lemma~\ref{lem:wiener-phase} gives the common envelope
\[
 k_*(x)=|k_0(x)|+\int_{-1}^1|\partial_tk_t(x)|\dd t,
 \qquad \|k_*\|_1\le C.
\]
Therefore
\[
 \sup_{y,|t|\le T}|K(x,y,t)|
 \le k_* *_x\sup_{y,|t|\le T}|K^0(x,y,t)|,
\]
and the $y$-majorant is bounded by $\|k_*\|_1$ times the corresponding
polynomial-phase majorant after taking $\sup_x$.
We can therefore use the estimates below for the polynomial kernel
on the axis block, where differentiating the fractional phase
repeatedly would be problematic.

\emph{Proof of \eqref{eq:xmajor-hyp}.}  Since
$|\partial_\xi\omega_-|\lesssim\mu^2+(\alpha+1)\lambda^\alpha
\lesssim L_{\lambda,\mu}$, the first relation in \eqref{eq:xt-relation}
restricts the admissible times at a given $x$ to
$|t|\gtrsim|x|/L_{\lambda,\mu}$, whence, by
Proposition~\ref{prop:hyp-kernel},
\[
 \sup_{y,|t|\le T}|K_{\lambda,\mu}(x,y,t)|
 \lesssim\min\Bigl\{\lambda\mu,\
 \frac{L_{\lambda,\mu}^{1/2}}{|x|}\Bigr\}+C_M\lambda\mu(1+\lambda|x|)^{-M}.
\]
The two entries agree at
$|x|=x_0:=L_{\lambda,\mu}^{1/2}(\lambda\mu)^{-1}$, and by
\eqref{eq:xt-relation} with $|t|\le T\le1$ the stationary part is absent
for $|x|\ge X:=CL_{\lambda,\mu}$, with a sufficiently large fixed
$C$.  The integrated nonstationary contribution is $O(\mu)$ and
$\mu\le L_{\lambda,\mu}^{1/2}$.  Therefore
\[
 \int_\R\sup_{y,|t|\le T}|K_{\lambda,\mu}|\dd x
 \lesssim\lambda\mu\,x_0
 +L_{\lambda,\mu}^{1/2}\int_{x_0}^{X}\frac{\dd x}{x}+O(\mu)
 \lesssim L_{\lambda,\mu}^{1/2}
 \Bigl(1+\log(2+X/x_0)\Bigr),
\]
and $X/x_0\sim\lambda\mu L_{\lambda,\mu}^{1/2}$, which is
\eqref{eq:xmajor-hyp}.

\emph{Proof of \eqref{eq:ymajor-hyp}.}
The uncertainty region $|y|\le C\mu^{-1}$ contributes $O(\lambda)$
by the size bound $|K_{\lambda,\mu}|\lesssim\lambda\mu$.
Outside this region, split the times according to whether
$|y|\ge C|t|\lambda\mu$.  In this nonstationary region the full
$\eta$ derivative of the phase is $y+2t\xi\eta$, and integration by
parts in $\eta$ gives, for any fixed sufficiently large $M$,
$C_M\lambda\mu(1+\mu|y|)^{-M}$.  Its integral is $O(\lambda)$.  The same statement for the axis block follows from the polynomial
kernel and the common convolution envelope established above.
In the complementary region $|t|\gtrsim |y|/(\lambda\mu)$, and
Proposition~\ref{prop:hyp-kernel} gives
\[
 |K_{\lambda,\mu}(x,y,t)|
 \lesssim\frac{\lambda\mu L_{\lambda,\mu}^{-1/2}}{|y|}.
\]
Since $|t|\le1$, this region has $|y|\lesssim\lambda\mu$.
Integrating from $C\mu^{-1}$ to $C'\lambda\mu$, whenever this interval
is nonempty, gives at most
\[
 C\lambda\mu L_{\lambda,\mu}^{-1/2}
 \bigl(1+\log(2+\lambda\mu^2)\bigr).
\]
Now $\mu\le L_{\lambda,\mu}^{1/2}$, so this is bounded by the
second term in \eqref{eq:ymajor-hyp}.  The additional $\lambda$ term
is necessary already at $t=0$.  In particular the resulting majorant
is still at most $C\lambda$ times a logarithmic factor.

\emph{Proof of \eqref{eq:xmajor-ell}.}
Use \eqref{eq:whole-max} with $u=H^{1/\alpha}x$. The change of
variables costs $H^{-1/\alpha}$, and hence the left-hand side is
bounded by
\[
 C H^{d_\alpha-1/\alpha}
 \left(1+\int_0^{C_0(1+S)}(1+u)^{-5/6}\dd u\right)
 \lesssim H^{1/2}(1+S)^{1/6}.
\]
\end{proof}

\subsection{The focusing maximal estimate}

\begin{proposition}
\label{prop:hyp-max}
Write $\mathcal M(w;T)=\|w\|_{L^2_xL^\infty_{y,T}}
+\|w\|_{L^2_yL^\infty_{x,T}}$. For $\eps>0$, $N\ge2$ and $0<T\le1$,
\[
 \mathcal M\bigl(U_-(t)P_Nf;T\bigr)
 \lesssim_{\alpha,\eps}N^{1/2+\eps}\|P_Nf\|_2 .
\]
Already at $t=0$ the power must be at least $1/2$.
If $\partial_tw-i\omega_-(D)w=F$, then
\[
 \mathcal M(w;T)\lesssim_{\alpha,\eps}\|J^{1/2+\eps}w(0)\|_2
 +\|J^{1/2+\eps}F\|_{L^1_TL^2}.
\]
\end{proposition}

\begin{proof}
Linearize each supremum as in Proposition~\ref{prop:ell-max},
using $y$ as the outer variable for the second norm. On each
product block apply Young's inequality to the kernel of
$\mathcal T\mathcal T^*$ with a smooth enlarged cutoff. Taking
square roots in \eqref{eq:xmajor-hyp} and \eqref{eq:ymajor-hyp}
gives bounds by $L_{\lambda,\mu}^{1/4}$ and
$\lambda^{1/2}$, respectively, up to logarithms.  On an isotropic annulus
$L_{\lambda,\mu}\lesssim N^2$ and $\lambda\lesssim N$, so both are at
most $N^{1/2}$; direct summation over the $O(\log N)$ product blocks
contributes a logarithm absorbed into $N^\eps$.
For the lower bound choose a fixed nonzero Schwartz function $\phi$
with Fourier support inside a region on which the normalized
projection has modulus bounded below. Realize
$g_N=N\phi(Nx,Ny)$ as $P_Nf_N$. Then $\|g_N\|_2\sim1$ and both
static mixed norms are comparable to $N^{1/2}$.
For the retarded bound use the homogeneous estimate with
$\eps/2$ on each interval $[s,T]$ and apply Minkowski in $s$.
The remaining factor $N^{-\eps/2}$ is square summable over dyadic
$N$. The bounded-frequency term follows by Bernstein and time
integration as in Proposition~\ref{prop:ell-max}.
\end{proof}

\section{Strichartz estimates on a frequency block}
\label{sec:blocks}

We turn from the maximal function to integration in time.
For $L^r_TL^\infty_{x,y}$ the two frequency powers are
\begin{equation}
\label{eq:E-both}
 E^+_\alpha(r)=\frac{\alpha+2}{4\alpha}
               -\frac{\alpha+1}{\alpha r},
 \qquad
 E^-_\alpha(r)=\frac{\alpha+2}{4}-\frac{\alpha+1}{r}.
\end{equation}
They vanish at
\begin{equation}
\label{eq:pstar}
 r^*_\alpha=\frac{4(\alpha+1)}{\alpha+2},
 \qquad r^*_1=\frac83,\quad r^*_2=3,
\end{equation}
the spatial-\(L^\infty\) endpoint of
\begin{equation}
\label{eq:admissible-family}
 \frac1q+\frac{2\alpha+2}{\alpha+2}\frac1r=\frac12.
\end{equation}
We use $r>2$ off the defocusing fold, $r\ge12/5$ on the fold,
and $2<r<4$ on the focusing annuli.

\subsection{From decay to time integrability}

\begin{lemma}
\label{lem:abstract}
Let $B\subset\R^2$ be measurable with $|B|=m$, let $U(t)$ be a
unitary Fourier multiplier group, and let $\mathcal A_B$ be a class of
amplitudes supported in $B$ which contains both
the cutoff $\varsigma_B$ used to define $P_B=\varsigma_B(D)$ and
$|\varsigma_B|^2$.  Suppose
that for every $a\in\mathcal A_B$ the kernel
$K_a(x,y,t)=\int e^{i(x\xi+y\eta+t\omega)}a$ satisfies, for
$0<|t|\le1$,
\[
 |K_a(x,y,t)|\le\min\{Cm,\ \Lambda|t|^{-\gamma}\},
 \qquad \gamma\in(0,1],
\]
with $C$ and $\Lambda$ uniform over $\mathcal A_B$.  If $I$ is an
interval with $|I|\le1$, then for
every $r>2/\gamma$ one has
\begin{equation}
\label{eq:abstract}
 \|U(t)P_Bf\|_{L^r_IL^\infty_{x,y}}
 \le C_r\,m^{\frac12-\frac1{\gamma r}}\Lambda^{\frac1{\gamma r}}
 \|f\|_{L^2},
 \qquad
 C_r\lesssim_{\gamma,C}
 \left(1+\frac1{\gamma r/2-1}\right)^{1/r},
\end{equation}
and the estimate is uniform under translation of $I$.
\end{lemma}

\begin{proof}
The $TT^*$ argument uses the kernel bound for $|\varsigma_B|^2$,
which is included explicitly in the amplitude class.  In every
application below $\mathcal A_B$ is the class of amplitudes with
uniformly bounded rescaled seminorms. On the axis block one can also use the
Wiener norm after insertion of an enlarged cutoff, as in
\eqref{eq:wiener-transfer}. The bounds of
Propositions~\ref{prop:ell-kernel} and~\ref{prop:hyp-kernel} were
proved for these amplitudes.  Let $Tf=U(t)P_Bf$.  Then $TT^*F(t)=\int_IU(t)U(s)^*P_BP_B^*F(s)\dd s$ has
kernel bounded, as an operator $L^1_{x,y}\to L^\infty_{x,y}$, by
$\Theta(t-s):=\min\{Cm,\Lambda|t-s|^{-\gamma}\}$.  By Minkowski and
Young's inequality in time, $L^{r'}_t*L^{r/2}_t\subset L^r_t$ since
$1+\tfrac1r=\tfrac1{r'}+\tfrac2r$, so
$\|TT^*\|_{L^{r'}_IL^1\to L^r_IL^\infty}\le
\|\Theta\|_{L^{r/2}(|t|\le1)}$.  Writing
$\tau_0=(\Lambda/(Cm))^{1/\gamma}$ for the crossover time,
\[
 \|\Theta\|_{L^{r/2}}^{r/2}
 \lesssim m^{r/2}\tau_0
 +\Lambda^{r/2}\int_{\tau_0}^{\infty}\varsigma^{-\gamma r/2}\dd\varsigma
 \lesssim m^{r/2}\tau_0
 \left(1+\frac1{\gamma r/2-1}\right),
\]
the integral converging because $r>2/\gamma$.  Hence
\begin{equation*}
 \|\Theta\|_{L^{r/2}}\lesssim
 \left(1+\frac1{\gamma r/2-1}\right)^{2/r}
 m^{1-\frac2{\gamma r}}\Lambda^{\frac2{\gamma r}},
\end{equation*}
and $\|T\|=\|TT^*\|^{1/2}$ gives \eqref{eq:abstract}.
\end{proof}

When $0<\gamma<1$, the limiting estimate at $r=2/\gamma$ follows
directly from the one-dimensional Hardy--Littlewood--Sobolev
inequality \cite{Lieb1983}. Indeed, convolution with $|t|^{-\gamma}$ maps $L^{r'}$
to $L^r$. Applied to $\|F(t)\|_{L^1}$, this gives the bound
$C_\gamma\Lambda^{1/2}$ for $T$. For $\gamma=1$ we only use $r>2$.
The duality argument here and below may first be made against
simple functions in the indicated $L^1$ spaces, which norm the
corresponding $L^\infty$ spaces.

\subsection{The two dispersive groups}

For an input $P_B f$ we insert a smooth cutoff equal to one on
its support before applying the preceding lemma. The squared
modulus of this enlarged cutoff is the amplitude in $TT^*$.
In particular the resulting bound has $\|P_Bf\|_2$ on the right.
On a regular block we choose the enlargement inside the regular
region.

\begin{proposition}\label{prop:ell-blocks}
Let $P_{H,1}^\rho$ localize to a fixed rescaled neighborhood of
the fold, and let $P_{H,0}^\rho=P_H^\rho-P_{H,1}^\rho$ have support
separated from the fold in rescaled variables. For $H\ge2$ and
any interval $I$, we have
\begin{align}
 \|U_+(t)P_{H,0}^\rho f\|_{L^r_I L^\infty}
 &\lesssim_r H^{E^+_\alpha(r)}\|P_{H,0}^\rho f\|_2
 && (r>2),\label{eq:def-block-reg}\\
 \|U_+(t)P_H^\rho f\|_{L^r_I L^\infty}
 &\lesssim_r H^{E^+_\alpha(r)}\|P_H^\rho f\|_2
 && (r\ge12/5).\label{eq:def-block-fold}
\end{align}
The second estimate also holds with $P_{H,1}^\rho$ on both sides.
\end{proposition}

\begin{proof}
On the normalized annulus away from the fold,
$\log(2+|s|)/(1+|s|)$ belongs to $L^{r/2}(\R)$ for $r>2$.
Young's inequality in the proof of Lemma~\ref{lem:abstract} applies
on the whole line. On the full annulus use \eqref{eq:whole-decay}
and fractional integration at $r=12/5$, then interpolate with the
$L^\infty_{s,x,y}$ bound from Cauchy--Schwarz. Rescaling the input
with its $L^2$ norm fixed gives
$H^{d_\alpha/2}L_H^{-1/r}=H^{E^+_\alpha(r)}$ in both cases.

At $r=12/5$ the frequency factor is precisely
\begin{equation}\label{eq:magic}
 H^{d_\alpha/2}L_H^{-5/12}=H^{-(2\alpha-1)/(12\alpha)} .
\end{equation}
\end{proof}

For $S\le1$ the spatial Bernstein bound gives
$\mathfrak S_r(H,T)\lesssim H^{d_\alpha/2}T^{1/r}$.
For $S\ge1$ use \eqref{eq:def-block-fold} if $r\ge12/5$.
For $r<12/5$, H\"older's inequality in time gives
$T^{1/r-5/12}H^{d_\alpha/2}L_H^{-5/12}$.
These are the upper estimates in \eqref{eq:sharp-strichartz}.
\begin{proposition}
\label{prop:hyp-blocks}
Let $E^-_\alpha$ be as in \eqref{eq:E-both}; then for every
$r\in(2,4)$, every $N\ge2$, every interval $I$ with $|I|\le1$
and every $\eps>0$ one has
\begin{equation}
\label{eq:hyp-block-estimate}
 \|U_-(t)P_Nf\|_{L^r_IL^\infty}
 \lesssim_{r,\eps}N^{E^-_\alpha(r)+\eps}\|P_Nf\|_2.
\end{equation}
The largest bound occurs for $|\xi|\sim N$, $|\eta|\sim N^{\alpha/2}$.
\end{proposition}

\begin{proof}
Fix a product block $|\xi|\sim\lambda$, $|\eta|\sim\mu$ inside
$|\zeta|\sim N$.  By Proposition~\ref{prop:hyp-kernel},
Lemma~\ref{lem:abstract} applies with $\gamma=1$, $m=\lambda\mu$ and
$\Lambda=L_{\lambda,\mu}^{-1/2}$, so the block exponent is
$(\lambda\mu)^{\frac12-\frac1r}L_{\lambda,\mu}^{-\frac1{2r}}$.  Write
first $\lambda\sim N$ and $\mu=N^\beta$ with $0\le\beta\le1$,
up to fixed factors. The exponent of $N$ is
\[
 f(\beta)=(1+\beta)\Bigl(\frac12-\frac1r\Bigr)
 -\frac{\max\{\alpha,2\beta\}}{2r} .
\]
For $\beta<\alpha/2$ one has $f'(\beta)=\tfrac12-\tfrac1r>0$, and for
$\beta>\alpha/2$ one has $f'(\beta)=\tfrac12-\tfrac2r<0$ when $r<4$;
hence the maximum over $\beta$ is at $\beta=\alpha/2$ and equals
\[
 \Bigl(1+\frac\alpha2\Bigr)\Bigl(\frac12-\frac1r\Bigr)-\frac\alpha{2r}
 =\frac{\alpha+2}4-\frac{\alpha+2}{2r}-\frac{\alpha}{2r}
 =\frac{\alpha+2}4-\frac{\alpha+1}r
 =E^-_\alpha(r).
\]
On the other part of the annulus, $\mu\sim N$ and $\lambda\lesssim N$.
The bound is $\lesssim\lambda^{1/2-1/r}N^{1/2-2/r}$, at most
$N^{1-3/r}$. The difference $E^-_\alpha(r)-(1-3/r)$ is
$(2-\alpha)(4-r)/(4r)\ge0$. Summing the $O(\log(2N))$ product blocks
gives \eqref{eq:hyp-block-estimate}.
\end{proof}

At $r=r^*_\alpha$ the principal frequency power in each estimate is
zero. We retain the factor $N^\eps$ in \eqref{eq:hyp-block-estimate}.

\begin{proof}[Proof of Theorem~\ref{thm:intro-maximal}]
Proposition~\ref{prop:ell-max} and the estimates following
Proposition~\ref{prop:ell-blocks} give the two upper bounds for
$U_+$. Proposition~\ref{prop:packet} gives the reverse inequalities.
Proposition~\ref{prop:hyp-max} proves \eqref{eq:intro-maximal-foc}.
Time translation preserves the estimates by the group property
and $L^2$ unitarity.
\end{proof}

\section{Short time intervals and the regularity thresholds}
\label{sec:refined}

The nonlinear estimates involve two competing costs. Shortening
the time interval reduces the contribution of the forcing, but
requires more initial values of the solution. We keep the interval
length free until we know how many derivatives the product estimate
must supply.

We use refined Strichartz estimates based on a frequency-dependent
partition of the time interval.  The method goes back to Koch and
Tzvetkov \cite{KochTzvetkov2003}; we follow the form used by Kenig
\cite{KenigKPI} and by Linares, Pilod and Saut
\cite{LinaresPilodSaut2018}.

\subsection{The cost of a time partition}

For time intervals of length \(H^{-\vartheta}\), respectively
\(N^{-\vartheta}\), the homogeneous and forcing exponents are
\begin{equation}
\label{eq:ab}
\begin{aligned}
 a^+_\vartheta(r)&=\frac1\alpha+E^+_\alpha(r)+\frac{\vartheta}{r},
 &b^+_\vartheta(r)&=a^+_\vartheta(r)-\vartheta,\\
 a^-_\vartheta(r)&=1+E^-_\alpha(r)+\frac{\vartheta}{r},
 &b^-_\vartheta(r)&=a^-_\vartheta(r)-\vartheta .
\end{aligned}
\end{equation}

\begin{proposition}
\label{prop:refined}
Let $0\le\vartheta\le1$ and $0<T\le1$.  For a solution of
$\partial_tw-i\omega_+(D)w=F$, the projection away from the fold
satisfies, for
every $r>2$,
\begin{equation}
\label{eq:refined-ell-reg}
 \|\la\varrho_\alpha(D)\ra^{1/\alpha}P_{H,0}^\rho w\|_{L^2_TL^\infty}
 \lesssim H^{a^+_\vartheta(r)+\eps}\|P_{H,0}^\rho w\|_{L^\infty_TL^2}
 +H^{b^+_\vartheta(r)+\eps}\|P_{H,0}^\rho F\|_{L^2_TL^2},
\end{equation}
and the fold projection satisfies the same estimate for every
$r\ge12/5$.  For a solution of $\partial_tw-i\omega_-(D)w=F$ and every
$r\in(2,4)$ one has
\begin{equation}
\label{eq:refined-hyp}
 \|\nabla P_Nw\|_{L^2_TL^\infty}
 \lesssim N^{a^-_\vartheta(r)+\eps}\|P_Nw\|_{L^\infty_TL^2}
 +N^{b^-_\vartheta(r)+\eps}\|P_NF\|_{L^2_TL^2},
\end{equation}
with the exponents defined in \eqref{eq:ab}.
\end{proposition}

\begin{proof}
We argue for one defocusing branch; the focusing case is identical with $N$
in place of $H$, with $\nabla$ in place of
$\la\varrho_\alpha(D)\ra^{1/\alpha}$ and with
Proposition~\ref{prop:hyp-blocks} in place of
Proposition~\ref{prop:ell-blocks}.  Fix the branch $\beta\in\{0,1\}$
and put $w_B=P^\rho_{H,\beta}w$, $F_B=P^\rho_{H,\beta}F$, so that
$\partial_tw_B-i\omega_+(D)w_B=F_B$.  Partition $[0,T]$ into
$\lesssim H^{\vartheta}$ intervals $I_j$ of length at most
$H^{-\vartheta}$ with left endpoints $t_j$, and write on each
$w_B=U_+(t-t_j)w_B(t_j)+\int_{t_j}^tU_+(t-s)F_B(s)\dd s$.  The
multiplier $\la\varrho_\alpha\ra^{1/\alpha}$ costs $H^{1/\alpha}$ on
$\Ann_H$.  By H\"older in time with the factor
$|I_j|^{\frac12-\frac1r}$, by Proposition~\ref{prop:ell-blocks}, and by
Minkowski's inequality for the Duhamel term, together with
$\int_{I_j}\|F_B\|_2\le|I_j|^{1/2}\|F_B\|_{L^2(I_j)L^2}$,
\[
 \bigl\|\la\varrho_\alpha(D)\ra^{1/\alpha}w_B\bigr\|_{L^2(I_j)L^\infty}
 \lesssim H^{-\vartheta(\frac12-\frac1r)}
 H^{\frac1\alpha+E^+_\alpha(r)+\eps}
 \bigl(\|w_B(t_j)\|_2+H^{-\vartheta/2}\|F_B\|_{L^2(I_j)L^2}\bigr),
\]
where $r$ is in the range for that branch. The factor $H^\eps$
may be omitted here. Squaring and summing in
$j$, and using
$\bigl(\sum_j\|w_B(t_j)\|_2^2\bigr)^{1/2}\le
C H^{\vartheta/2}\|w_B\|_{L^\infty_TL^2}$ together with
$\bigl(\sum_j\|F_B\|^2_{L^2(I_j)L^2}\bigr)^{1/2}=\|F_B\|_{L^2_TL^2}$,
gives, apart from $\eps$, the homogeneous exponent
$\tfrac1\alpha+E^+_\alpha(r)-\vartheta(\tfrac12-\tfrac1r)
+\tfrac\vartheta2=a^+_\vartheta(r)$ and the forcing exponent
$a^+_\vartheta(r)-\vartheta=b^+_\vartheta(r)$.
This applies to $H,N\ge2$. For $H=1$ or $N=1$ Bernstein's inequality
bounds the left-hand side by $CT^{1/2}$ times the
$L^\infty_TL^2$ norm of the block.
\end{proof}

\subsection{Choosing the interval length}
\label{subsec:where}

On a defocusing annulus of size $H$ the derivative in $u u_x$
costs $H^{1/\alpha}$, while local smoothing supplies $H^{1/2}$.
On a focusing annulus of size $N$ the corresponding factors are
$N$ and $N^{\alpha/2}$. The two deficits are
\begin{equation}
\label{eq:deficits}
 \dal:=\frac1\alpha-\frac12=\frac{2-\alpha}{2\alpha},
 \qquad
 \nal:=1-\frac\alpha2=\alpha\dal .
\end{equation}

Balancing the forcing deficit with the homogeneous term gives
\begin{equation}
\label{eq:theta-star}
 \vartheta^*=\dal\quad\hbox{for the defocusing sign},
 \qquad
 \vartheta^*=\nal\quad\hbox{for the focusing sign}.
\end{equation}
For the defocusing problem with $1\le\alpha<4/3$, taking $r\downarrow2$ off the fold and
\(r=12/5\) on it yields
\begin{equation}
\label{eq:three-ell}
 \mathsf R_{\alpha,0}=\frac{3-\alpha}{2\alpha},
 \qquad
 \mathsf R_{\alpha,1}=\frac{3(4-\alpha)}{8\alpha},
 \qquad
 \mathsf K_\alpha=\frac{13-2\alpha}{12\alpha},
\end{equation}
where
\begin{equation}
\label{eq:binding-ell}
 \mathsf R_{\alpha,1}-\mathsf R_{\alpha,0}=\frac18,
 \qquad
 \mathsf R_{\alpha,1}-\mathsf K_\alpha
 =\frac{5(2-\alpha)}{24\alpha}>0.
\end{equation}
Here the index $0$ denotes the region away from the fold and the index
$1$ denotes the fold block.  The fold therefore determines the larger index.  For the
focusing phase, \(r\downarrow2\) gives
\begin{equation}
\label{eq:three-hyp}
 \mathsf S_{\alpha,0}=\frac{3-\alpha}{2},
 \qquad
 \mathsf S_{\alpha,1}=\frac12,
 \qquad
 \mathsf M_\alpha=\frac{3-\alpha}{2}.
\end{equation}

For the forcing in the plus equation we will need
$\mathsf K_\alpha=\kappa_\alpha+\dal$ derivatives after the
maximal estimate and the product estimate are combined.
In the minus equation the analogous cost is
$\mathsf M_\alpha=1/2+\nal$. The following proposition gives
the corresponding estimates for the gradient. Here $\ell_\alpha^+$
always denotes the fixed index in \eqref{eq:rdef}.

\begin{proposition}
\label{prop:refined-opt}
For every $\eps>0$ and every $0<T\le1$ one has, for solutions of the
defocusing linear equation with forcing,
\begin{equation}
\label{eq:refined-ell-opt}
 \sum_{H\in\D}
 \bigl\|\la\varrho_\alpha(D)\ra^{1/\alpha}P_H^\rho w
 \bigr\|_{L^2_TL^\infty}
 \lesssim_\eps
 \|w\|_{L^\infty_TE^{\ell_\alpha^++2\eps}_\alpha}
 +\|F\|_{L^2_TE^{\ell_\alpha^+-\dal+2\eps}_\alpha},
\end{equation}
and, for solutions of the focusing linear equation with forcing,
\begin{equation}
\label{eq:refined-hyp-opt}
 \|\nabla w\|_{L^2_TL^\infty}
 \lesssim_\eps
 \|J^{\frac{3-\alpha}{2}+\eps}w\|_{L^\infty_TL^2}
 +\|J^{\frac12+\eps}F\|_{L^2_TL^2}.
\end{equation}
\end{proposition}

\begin{proof}
Take $\vartheta=\vartheta^*$ as in \eqref{eq:theta-star}, so that
$a^+_{\vartheta^*}=b^+_{\vartheta^*}+\dal$, respectively
$a^-_{\vartheta^*}=b^-_{\vartheta^*}+\nal$.  In each case
$\partial_ra^+_\vartheta(r)
=r^{-2}\bigl(\tfrac{\alpha+1}\alpha-\vartheta\bigr)>0$, respectively
$\partial_ra^-_\vartheta(r)=r^{-2}(\alpha+1-\vartheta)>0$, so
$a_\vartheta$ is increasing in $r$.  On the defocusing regular branch
we let $r\downarrow2$, obtaining
$a^+_{\dal}(2)=(3-\alpha)/(2\alpha)$.  On the fold branch we take
$r=12/5$ and obtain
$a^+_{\dal}(12/5)=3(4-\alpha)/(8\alpha)$; this is larger by $1/8$ and
therefore gives \eqref{eq:refined-ell-opt}.  On the focusing product
blocks we let $r\downarrow2$ and obtain
\[
 a^-_{\nal}(2)=1-\frac\alpha4+\frac{\nal}{2}
 =\frac{3-\alpha}{2},
 \qquad
 b^-_{\nal}(2)=\frac12.
\]
In the minus case choose $r>2$ close enough to $2$ that the two
exponents increase by less than $\eps/3$. Use \eqref{eq:refined-hyp}
with loss $\eps/3$ and sum with the remaining $\eps/3$, bounding
the homogeneous blocks by the full norm and using Cauchy--Schwarz
for the forcing. In the plus case we may take $r=12/5$ on the
whole annulus. Allowing a spare factor $H^\eps$, we use
\[
 H^{\ell_\alpha^++\eps}\|P^\rho_Hw\|_{L^\infty_TL^2}
 \le H^{-\eps}\|w\|_{L^\infty_TE^{\ell_\alpha^++2\eps}_\alpha}
\]
and sum the geometric series $\sum_HH^{-\eps}<\infty$. For the forcing
term we apply Cauchy--Schwarz in $H$ with
$\sum_HH^{-2\eps}<\infty$, since the $L^2_T$ norm
commutes with the dyadic $\ell^2$ sum.  Together these prove
\eqref{eq:refined-ell-opt}.  In particular its left-hand side controls
$\|\la\varrho_\alpha(D)\ra^{1/\alpha}w\|_{L^2_TL^\infty}$ by the triangle
inequality.
\end{proof}

\subsection{The restriction on the smoothing index}

The restriction on \(s\) comes from combining these indices with the
transition estimate \eqref{eq:foc-gap}.
The conditions on the smoothing index \(\tau\) are
\begin{equation}
\label{eq:tau-constraints}
 \tau>\tfrac12+\nal+\eps=\tfrac{3-\alpha}2+\eps,
 \qquad
 \tau\le s-\tfrac12+\tfrac\alpha4 .
\end{equation}
The first inequality permits the choice $\gamma=1/2+\eps$
in Proposition~\ref{prop:hyp-product}. The second pays for the
transverse commutator. Taking $\tau$ at its upper bound gives
\[
 \tau-\frac{3-\alpha}{2}=s-s^-_\alpha,\qquad
 s-\tau=\frac{2-\alpha}{4}.
\]
Both gaps are positive for $1\le\alpha<2$ and $s>s^-_\alpha$.
The first leaves room for the loss in \eqref{eq:refined-hyp-opt}.
The second permits the sum of the block energies after taking a
supremum in time. Neither step requires $\tau>1$. When the derivative
falls on the weight, the low-frequency bound \eqref{eq:foc-low-sup}
suffices even for $s\le1$.

\section{Weighted estimates for the energy method}
\label{sec:weights}

We work with a weight whose derivative is concentrated near a
line $x=x_0$ or $y=y_0$. The center is fixed when we differentiate
the energy. Only after integrating in time do we take a supremum
over centers. The estimates in this section ensure that shifts of
the weight, introduced by Fourier multipliers, respect this order
of operations.

\subsection{Band-limited weights and the weighted block calculus}
\label{subsec:weights}

All localized positive commutators below use one fixed profile, so
that the same device serves both signs.  Let $w$ be a real, even,
band-limited Schwartz function, that is, with $\wh w$ compactly
supported, which is strictly positive on $[-2,2]$.  Such a $w$ is
obtained by taking $w=\wh\phi$ with $\phi\in C^\infty_c$ real, even and
with $\int\phi>0$, and rescaling.  Put
\begin{equation}
\label{eq:profile}
 q:=w^2,
 \qquad
 a_0(\varsigma):=\int_{-\infty}^{\varsigma}w(\varsigma')^2\dd\varsigma' .
\end{equation}
Then $a_0$ is smooth, increasing and bounded, $a_0'=w^2\ge0$ with
$w^2>0$ on $[-2,2]$, and $\wh{a_0'}=\wh{w^2}=(2\pi)^{-1}\wh w*\wh w$ has compact
support.  For a scale $\lambda\ge1$, a parameter $R\ge1$ and a center
$x_0$ we write
\begin{equation}
\label{eq:weight}
 b_{\lambda,x_0}(x)=a_0\Bigl(\frac{\lambda(x-x_0)}R\Bigr),
 \qquad
 w_{\lambda,x_0}(x)=w\Bigl(\frac{\lambda(x-x_0)}R\Bigr),
 \qquad
 \varpi_{\lambda,x_0}=b_{\lambda,x_0}'
 =\frac\lambda R\,w_{\lambda,x_0}^2 .
\end{equation}
We use the following three properties.
\begin{enumerate}[label=\textup{(W\arabic*)},leftmargin=3.1em]
\item\label{it:W1}
 \emph{Band limitation.}  $\wh{\varpi_{\lambda,x_0}}$ is supported in
 $|\varsigma|\le C_w\lambda/R$.  Hence multiplication by
 $w_{\lambda,x_0}$ shifts frequencies by at most $C_w\lambda/R$, and a
 fixed anisotropic enlargement of a block cutoff may be inserted next
 to it without any error.
\item\label{it:W2}
 \emph{Derivatives.}  $b^{(k+1)}_{\lambda,x_0}
 =(\lambda/R)^{k}\,\tfrac\lambda R\,\phi_k(\lambda(x-x_0)/R)$ with
 $\phi_k=(w^2)^{(k)}$ Schwartz and band limited; each further
 derivative of the weight therefore gains a factor $\lambda/R$.
\item\label{it:W3}
 \emph{Translated-strip covering.}  For every Schwartz $\phi$ and every
 $M$,
 \begin{equation}
 \label{eq:covering}
  |\phi(\varsigma)|^2
  \le C_{M,\phi}\sum_{d\in\mathbb Z}\la d\ra^{-M}w(\varsigma-d)^2 ,
 \end{equation}
 because $w$ is strictly positive on $[-2,2]$ and $\phi$ is rapidly
 decreasing.
\end{enumerate}
Property \ref{it:W3} replaces a pointwise comparison of two weights: a
quantity localized to one strip is dominated by a summable
superposition of the same quantity on translated strips.  All weighted
estimates below are stated at a fixed center, with summable tails.
Since the smoothing norms have the form
$\sup_{x_0}\int_0^T F(x_0,t)\dd t$, such tails are harmless:
\begin{equation}
\label{eq:sup-int}
 \int_0^T\sum_{d}c_d\,F(x_0+dR/\lambda,t)\dd t
 \le\Bigl(\sum_dc_d\Bigr)\ \sup_{x_1}\int_0^TF(x_1,t)\dd t .
\end{equation}
The supremum over centers is always taken after the time
integration.

\begin{lemma}
\label{lem:weighted-calculus}
Let $\lambda=H^{1/\alpha}$, $\nu=H^{1/2}$, $R\ge1$, and
$w_*=w_{\lambda,x_0}$.  Suppose that $m$ is supported in a fixed
enlargement of a high annulus and
$\|m(\lambda\cdot,\nu\cdot)\|_{A(\R^2)}\le\Lambda$.
There are nonnegative coefficients $c_d$, independent of $f,x_0$,
with $\sum_dc_d\le C_w$, such that
\begin{equation}
\label{eq:weighted-linear}
 \|w_*m(D)f\|_2^2
 \le C\Lambda^2\sum_dc_d
 \|w_{\lambda,x_0+dR/\lambda}f\|_2^2.
\end{equation}
For a bilinear symbol with rescaled Wiener norm at most $\Lambda$
and high input supported in $\{\varrho_\alpha(\zeta)\sim H\}$,
the corresponding estimate is
\begin{equation}
\label{eq:weighted-bilinear}
 \|w_*\mathcal B_m(f,g)\|_2^2
 \le C\Lambda^2\|f\|_\infty^2\sum_dc_d
 \|w_{\lambda,x_0+dR/\lambda}P^\rho_{\sim H}g\|_2^2,
\end{equation}
where the enlarged cutoff equals one on the high-input support.
The coefficients may depend on the symbol, $H$ and $R$; only their
total mass is controlled.
\end{lemma}

\begin{proof}
For every real $r$, choose $j\in\mathbb Z$ with $|r-j|\le1/2$.
Property~\ref{it:W3}, applied uniformly to the compact family
$w(\cdot-\theta)$, $|\theta|\le1/2$, gives
\[
 |w(s-r)|^2\le C\sum_{d\in\mathbb Z}
 \langle d-j\rangle^{-2}|w(s-d)|^2.
\]
Let $K=\check m$.  Cauchy--Schwarz in its finite total variation
measure, followed by translation of $(x,y)$, yields
\[
 \|w_*m(D)f\|_2^2
 \le\|K\|_1\int|K(x',y')|
 \|w_{\lambda,x_0-x'}f\|_2^2\dd x'\dd y'.
\]
Apply the preceding covering to the normalized shift
$-\lambda x'/R$, and integrate its coefficients against
$|K|/\|K\|_1$.  Their total mass is uniformly bounded; this proves
\eqref{eq:weighted-linear}.  If $K=0$ the assertion is immediate.
For the bilinear kernel, place the translated first input in
$L^\infty$ and repeat the same argument with the shift of the second
input.  All kernels and coefficients are time independent, so the
estimates also hold after integrating in time before taking the
supremum over centers.
\end{proof}

\begin{lemma}
\label{lem:weighted-ellipticity}
Let $H\ge2$, $\lambda=H^{1/\alpha}$, $w_*=w_{\lambda,x_0}$, and let
$g$ have Fourier support in a fixed high annulus $\Ann_H$.
Take $R\ge R_0$ so the frequency shifts in \ref{it:W1} remain in a
fixed enlargement separated from the origin.  Then,
with $c_d$ as in Lemma~\ref{lem:weighted-calculus},
\begin{equation}
\label{eq:weighted-ell}
 \bigl\|w_*\,g\bigr\|_2^2
 \le\frac CH\sum_dc_d
 \bigl\|w_{\lambda,x_0+dR/\lambda}\,
 |\partial_\xi\omega_+(D)|^{1/2}g\bigr\|_2^2 ,
\end{equation}
and conversely
\begin{gather*}
 \bigl\||\partial_\xi\omega_+(D)|^{1/2}\,w_*g\bigr\|_2^2
 \le CH\|w_*g\|_2^2,
 \\
 \|w_*\,|\partial_\xi\omega_+(D)|^{1/2}g\|_2^2
 \le CH\sum_dc_d\|w_{\lambda,x_0+dR/\lambda}g\|_2^2 .
\end{gather*}
\end{lemma}

\begin{proof}
Write $V(\xi,\eta)=((\alpha+1)|\xi|^\alpha+\eta^2)^{1/2}$.
After anisotropic rescaling, $H^{-1}V^2$ is a fixed positive function
on the enlarged high annulus.  To use Wiener--L\'evy correctly,
choose a compact cutoff $\chi_0$ equal to one on a neighborhood of
that annulus, supported away from the origin, and extend it by
\[
 v_0=1+\chi_0\bigl((\alpha+1)|\xi|^\alpha+\eta^2-1\bigr).
\]
This is positive and bounded away from zero, and $v_0-1\in A$ by
Lemma~\ref{lem:wiener}.  Functional calculus in $A^+$ gives
$v_0^{\pm1/2}\in A^+$.  Multiplying by the annular cutoff proves
uniform rescaled Wiener bounds for $H^{\mp1/2}V^{\pm1}$ there.
Apply Lemma~\ref{lem:weighted-calculus} to the identity
$g=(H^{1/2}V^{-1}\widetilde\psi_H)(D)(H^{-1/2}V(D)g)$.
The reverse routed bound uses $H^{-1/2}V\widetilde\psi_H$.
Finally $w_*g$ has Fourier support in the enlarged high annulus by
\ref{it:W1}, so Plancherel gives the bound with $V(D)$ outside $w_*$.
All constants may depend on $\alpha$ and on the fixed cutoff profiles.
\end{proof}

\begin{lemma}
\label{lem:positive-comm}
Let $1\le\alpha<2$ and $\mathcal L_+=-D_x^\alpha\partial_x+\partial_x\partial_y^2$, so
that \eqref{eq:main} with $\sigma=+1$ reads
$\partial_tu+\mathcal L_+u+\tfrac12\partial_x(u^2)=0$, and let
$b=b_{\lambda,x_0}$, $\varpi=b'$, $\lambda=H^{1/\alpha}$.  For every
real Schwartz $g$ with Fourier support in a high annulus $\Ann_H$,
$H\ge2$, and $R\ge R_0$,
\begin{equation}
\label{eq:positive-comm}
 -\bigl\la[\mathcal L_+,b]g,g\bigr\ra
 \ \ge\ \int\varpi\Bigl[(\alpha+1)\bigl||D_x|^{\alpha/2}g\bigr|^2
 +|\partial_yg|^2\Bigr]
 \ -\ \frac{C_\ast}{R^{\alpha/2}}\,H\sum_{d\in\mathbb Z}c_d
 \frac\lambda R\bigl\|w_{\lambda,x_0+dR/\lambda}\,g\bigr\|_2^2 ,
\end{equation}
with $\sum_dc_d\le C$.  Define
\[
 P_{x_0}(g)=\int\varpi_{\lambda,x_0}
 \bigl((\alpha+1)||D_x|^{\alpha/2}g|^2+|\partial_yg|^2\bigr),
 \qquad E_{x_0}(g)=\tfrac\lambda R\|w_{\lambda,x_0}g\|_2^2.
\]
Moreover, there are $e_d\ge0$ with $\sum_de_d\le C$ such that
\begin{equation}
\label{eq:positive-tail}
 H E_{x_0}(g)\le C\sum_de_d P_{x_0+dR/\lambda}(g).
\end{equation}
\end{lemma}

\begin{proof}
Since $b$ depends only on $x$, we have
$[\partial_x\partial_y^2,b]=b'\partial_y^2$. Thus
$-\la[\partial_x\partial_y^2,b]g,g\ra=-\int\varpi\,g\,\partial_y^2g
=\int\varpi|\partial_yg|^2$, because $\varpi$ does not depend on $y$.

For the longitudinal part, let $\mathfrak l(\xi)=i\xi|\xi|^\alpha$ be the
symbol of $D_x^\alpha\partial_x$, so that
$\mathcal L_+^{\rm long}=-\Op(\mathfrak l)$.  Directly from the definition of
the commutator, and suppressing the spectator variable $y$,
\[
 \bigl\la[\Op(\mathfrak l),b]g,g\bigr\ra
 =\frac1{(2\pi)^2}\iint
 \wh b(\xi-\xi')\bigl[\mathfrak l(\xi)-\mathfrak l(\xi')\bigr]
 \wh g(\xi')\overline{\wh g(\xi)}\dd\xi'\dd\xi .
\]
Here $\wh b$ is understood in the sense of distributions.  To justify
the manipulations below, one may first replace $\xi|\xi|^\alpha$ by
smooth mollifications converging in $C^1$ on the relevant compact set;
for these the difference factors smoothly and
$i(\xi-\xi')\wh b(\xi-\xi')=\wh{b'}(\xi-\xi')$.  The commutator forms
converge by Plancherel's theorem and the boundedness of $b$, and the
difference quotients converge uniformly by the mean value formula.  The
same remark applies, for fixed frequency cutoffs, to the longitudinal
trilinear calculation of Section~\ref{sec:smoothing}.
The exact difference formula
\begin{equation}
\label{eq:K-exact}
 \xi|\xi|^\alpha-\xi'|\xi'|^\alpha
 =(\xi-\xi')\,\mathcal K(\xi,\xi'),
 \qquad
 \mathcal K(\xi,\xi'):=(\alpha+1)\int_0^1
 \bigl|(1-s)\xi'+s\xi\bigr|^\alpha\dd s ,
\end{equation}
requires no smoothness of $|\cdot|^\alpha$, and together with
$\wh{b'}(\varsigma)=i\varsigma\wh b(\varsigma)$ it gives the exact
representation
\begin{equation}
\label{eq:comm-exact-rep}
 -\bigl\la[\mathcal L^{\rm long}_+,b]g,g\bigr\ra
 =\frac1{(2\pi)^2}\iint
 \wh{b'}(\xi-\xi')\,\mathcal K(\xi,\xi')\,
 \wh g(\xi')\overline{\wh g(\xi)}\dd\xi'\dd\xi .
\end{equation}
Replacing $\mathcal K(\xi,\xi')$ by
$(\alpha+1)|\xi|^{\alpha/2}|\xi'|^{\alpha/2}$ in
\eqref{eq:comm-exact-rep} produces exactly
$(\alpha+1)\int\varpi\,\bigl||D_x|^{\alpha/2}g\bigr|^2$, the first term
in \eqref{eq:positive-comm}.  It remains to estimate the error, that is
\eqref{eq:comm-exact-rep} with $\mathcal K$ replaced by
\[
 \mathcal D(\xi,\xi'):=\mathcal K(\xi,\xi')
 -(\alpha+1)|\xi|^{\alpha/2}|\xi'|^{\alpha/2} .
\]
By \ref{it:W1}, only $|\xi-\xi'|\le C_w\lambda/R$ contributes.
Choose fixed compact smooth cutoffs $\chi,\Xi$ equal to one on the
relevant rescaled supports, and put $\epsilon=R^{-1}$ and
\[
 d_\epsilon(x,h)=(\alpha+1)\chi(x)\Xi(h)
 \left(\int_0^1|x-s\epsilon h|^\alpha\dd s
       -|x|^{\alpha/2}|x-\epsilon h|^{\alpha/2}\right).
\]
Thus the localized error is
$\mathcal D_{\lambda,R}(\xi,\xi')=
\lambda^\alpha d_\epsilon(\xi/\lambda,R(\xi-\xi')/\lambda)$.
The cutoffs are part of this definition; the unlocalized function
$\mathcal D$ is not claimed to belong to $A$.

For $G_\beta=|\cdot|^\beta\widetilde\chi$, with
$\widetilde\chi=1$ on all arguments in the cutoffs, Fourier inversion
and the modulation invariance of the Wiener norm give
\begin{align*}
 &\|\chi(x)\Xi(h)(G_\beta(x-s\epsilon h)-G_\beta(x))\|_{A(\R^2)}\\
 &\quad\le C\int_\R|\check G_\beta(u)|
       \min\{1,\epsilon|u|\}\dd u
 \le C_\beta\begin{cases}
 \epsilon^\beta,&0<\beta<1,\\
 \epsilon\log(2/\epsilon),&\beta=1,\\
 \epsilon,&\beta>1.
 \end{cases}
\end{align*}
Indeed, $\|\Xi(e^{-iu s\epsilon h}-1)\|_A$ is bounded both by
$2\|\Xi\|_A$ and by $C\epsilon|u|$; the latter follows by integrating
the derivative of the translated Schwartz kernel $\check\Xi$.
The final inequality follows from the kernel bound proved in
Lemma~\ref{lem:wiener}, splitting the integral at $|u|=1/\epsilon$.
Write the bracket in $d_\epsilon$ as
\[
 \int_0^1(|x-s\epsilon h|^\alpha-|x|^\alpha)\dd s
 +|x|^{\alpha/2}(|x|^{\alpha/2}-|x-\epsilon h|^{\alpha/2}).
\]
The preceding estimates with $\beta=\alpha$ and $\beta=\alpha/2$,
and the algebra inequality with suitable auxiliary cutoffs, prove
\begin{equation}
\label{eq:D-wiener}
 \|\mathcal D_{\lambda,R}\|_{A(\R^2)}
 =\lambda^\alpha\|d_{1/R}\|_{A(\R^2)}
 \le C_\alpha\lambda^\alpha R^{-\alpha/2},\qquad 1\le\alpha<2.
\end{equation}
Here the equality uses invariance of the Wiener norm under invertible
linear changes of variables.  Constants may depend on $\alpha$;
no uniform endpoint assertion as $\alpha\uparrow2$ is needed.

Expand $\mathcal D_{\lambda,R}$ by its integrable Fourier kernel.
Each character in $(\xi,\xi')$ gives a pairing of two translates
of $g$ against the nonnegative function $b'$.  Cauchy--Schwarz bounds
its modulus by one half of the sum of their weighted squared norms.
The continuous-shift covering in the proof of
Lemma~\ref{lem:weighted-calculus}, integrated against the normalized
absolute Fourier kernel, replaces these shifts by discrete centers
with uniformly summable coefficients.  This proves the error bound
in \eqref{eq:positive-comm}.

For \eqref{eq:positive-tail}, put
$A_1(D)=\sqrt{\alpha+1}|D_x|^{\alpha/2}$,
$A_2(D)=\partial_y$ and $V^2=(\alpha+1)|\xi|^\alpha+\eta^2$.
On the high annulus the exact parametrix identity is
\[
 g=T_1(D)A_1(D)g+T_2(D)A_2(D)g,
 \qquad
 T_1=\frac{\sqrt{\alpha+1}|\xi|^{\alpha/2}}{V^2}\widetilde\psi_H,
 \quad T_2=\frac{-i\eta}{V^2}\widetilde\psi_H.
\]
The rescaled Wiener norms of $H^{1/2}T_j$ are bounded by the positive
extension argument in Lemma~\ref{lem:weighted-ellipticity} and
Lemma~\ref{lem:wiener} with exponent $\alpha/2$.
Apply \eqref{eq:weighted-linear} to each summand and use
$|z_1+z_2|^2\le2|z_1|^2+2|z_2|^2$.
This proves \eqref{eq:positive-tail}.  The same argument for
$V(D)g$ uses the multipliers $VT_j$, and conversely
$A_j(D)g=(A_j/V)(D)V(D)g$ with an annular cutoff.  Therefore the
time-integrated strip suprema of $P_{x_0}(g)$ and of
$\int\varpi_{\lambda,x_0}|V(D)g|^2$ are comparable.
\end{proof}

In applications of Lemma~\ref{lem:positive-comm}, the error in
\eqref{eq:positive-comm} is bounded, through \eqref{eq:positive-tail},
by $CR^{-\alpha/2}$ times a summable family of translates of $P$; by
\eqref{eq:sup-int} its integrated supremum is at most
$CR^{-\alpha/2}\sup_{x_0}\int_0^TP_{x_0}(t)\dd t$ and is absorbed for
$R$ large.  The block containing the origin is estimated directly by
its bounded-frequency size bounds.

For either sign the linear part of \eqref{eq:main} is skew-adjoint.
For $s>0$ the Kato--Ponce estimate \cite{KatoPonce,GrafakosOh} gives
\[
 \|[J^s,u]u_x\|_2
 \lesssim_s \|\nabla u\|_\infty\|J^{s-1}u_x\|_2
              +\|J^su\|_2\|u_x\|_\infty
 \lesssim_s\|\nabla u\|_\infty\|u\|_{H^s}.
\]
This also holds when $s<1$, since
$|\xi|\la\zeta\ra^{s-1}\le\la\zeta\ra^s$. Integrating by parts in
the transport term $u\,\partial_xJ^su$ gives, for smooth solutions,
\begin{equation}
\label{eq:energy-basic}
 \frac{\dd}{\dd t}\|u(t)\|_{H^s}^2
 \lesssim\|\nabla u(t)\|_{L^\infty}\|u(t)\|_{H^s}^2,
\end{equation}
whence
\begin{equation}
\label{eq:energy-exp}
 \|u\|_{L^\infty_TH^s}
 \le\|u_0\|_{H^s}\exp\bigl(CT^{1/2}\|\nabla u\|_{L^2_TL^\infty}\bigr).
\end{equation}
The anisotropic analog, with $\la\varrho_\alpha\ra^\ell$ in place of
$J^s$, is Proposition~\ref{prop:ell-energy}; there the role of
$\|\nabla u\|_{L^2_TL^\infty}$ is played by the dyadic sum
$\mathcal A^+$ of \eqref{eq:ell-norms} rather than by a single
spacetime norm, a distinction explained in
Remark~\ref{rem:def-class}.  In both cases the nonlinear problem
reduces to the control of a quantity of $L^2_TL^\infty$ type together
with a smoothing norm.

\section{Local smoothing for the two signs}
\label{sec:smoothing}

For the plus sign the main difficulty is a term with a transverse
derivative on each of two different frequency factors. We cancel
it with a cubic correction. For the minus sign a different issue
arises. The direction in which we measure smoothing changes across
the annulus, so we must also estimate the commutator of the
transport term with a cutoff in frequency.

\subsection{The defocusing sign and the cubic correction}
\label{subsec:def-smoothing}

Because $\partial_\xi\omega_+\sim\rho_\alpha$ is elliptic and of
constant sign, a single $x$-directed chart suffices.  We construct a
modified-energy correction for the transverse low--high interaction.
Set
\begin{align}
\label{eq:ell-norms}
 \mathcal E^+(T)&=\|u\|_{L^\infty_TE^\ell_\alpha},
 &\mathcal A^+(T)&=\sum_{H\in\D}
 \bigl\|\la\varrho_\alpha(D)\ra^{1/\alpha}P_H^\rho u
 \bigr\|_{L^2_TL^\infty},
 \nonumber\\
 \mathcal M^+(T)&=\|u\|_{L^2_xL^\infty_{y,T}},
 &S^+_\tau(T)^2&=\sum_{H}
 \bigl\|\la\varrho_\alpha(D)\ra^\tau
 |\partial_\xi\omega_+(D)|^{1/2}P^\rho_Hu
 \bigr\|_{L^\infty_xL^2_{y,T}}^2 .
\end{align}
Thus $\mathcal A^+$ is the dyadic spacetime quantity in
Theorem~\ref{thm:main}; it also dominates the corresponding single
$L^2_TL^\infty$ norm by the triangle inequality.

\begin{proposition}
\label{prop:ell-smoothing}
Let $1\le\alpha<4/3$, let
$\ell>\ell_\alpha^+$, and choose
\begin{equation}
\label{eq:tau-sm}
 \ell_\alpha^+<\tau<\ell.
\end{equation}
There is $\varepsilon_\ast>0$ such that every smooth solution of
\eqref{eq:main} with $\sigma=+1$ on $[0,T]$, $T\le1$, and
$\mathcal E^+(T)\le\varepsilon_\ast$ satisfies
\begin{equation}
\label{eq:SM-proved}
 S^+_\tau(T)^2\lesssim_{\alpha,\ell,\tau}
 \mathcal E^+(T)^2\bigl(1+T+T^{1/2}\mathcal A^+(T)\bigr)
 +T\mathcal E^+(T)^3+T\mathcal E^+(T)^4 .
\end{equation}
 The constants are independent of higher Sobolev norms of the solution.
\end{proposition}

\subsubsection{From local averages to the projected equation}

The commutator gives a weighted average over a short interval in
$x$. To recover the supremum in \eqref{eq:ell-norms} we first
compare this average with a point value. We then expand the
projected product to isolate the term that costs a derivative.

\begin{lemma}
\label{lem:local-mean}
Let $\mathcal H$ be a Hilbert space and suppose that the $x$--Fourier
support of $g$ is contained in $\{|\xi|\le C\lambda\}$.  If
$q$ is continuous, nonnegative and bounded away from zero on $[-1,1]$, for
instance the profile $q=w^2$ of \eqref{eq:profile}, then
\begin{equation}
\label{eq:local-mean}
 \|g\|_{L^\infty_x\mathcal H}^2
 \lesssim_q\sup_{x_0\in\R}
 \int_\R\lambda q\bigl(\lambda(x-x_0)\bigr)
 \|g(x)\|_{\mathcal H}^2\,\dd x .
\end{equation}
One may replace $\lambda$ on the right by $\lambda/R$ for fixed
$R\ge1$, with a constant depending on $R$.
\end{lemma}

\begin{proof}
Choose $K\in\mathcal S(\R)$ with $\widehat K=1$ on the rescaled
$x$--frequency support.  The reproducing formula and Cauchy--Schwarz
give, for any $M>2$,
\[
 \|g(x)\|_{\mathcal H}^2
 \lesssim_M\lambda\int_\R
 (1+\lambda|x-z|)^{-M}\|g(z)\|_{\mathcal H}^2\,\dd z.
\]
Split the integral into intervals of length $\lambda^{-1}$.  On the
$k$th interval the kernel contributes $O(\la k\ra^{-M})$, while that
interval is contained in the region where
$q(\lambda(z-x_k))$ is bounded below for a suitable center $x_k$.
Each interval is therefore bounded by the supremum on the right of
\eqref{eq:local-mean}; summing $\la k\ra^{-M}$ proves the claim.  The
argument uses only the norm and inner product of $\mathcal H$, so it
applies to $\mathcal H=L^2(\R_y\times[0,T])$.  Rescaling the intervals
proves the assertion with $\lambda/R$.
\end{proof}

Let $\psi_H=\psi(\varrho_\alpha/H)$ be the symbol of $P_H^\rho$, with
$\varrho_\alpha$ the smooth gauge of Lemma~\ref{lem:gauge}.

\begin{lemma}
\label{lem:LP-taylor}
Write $\theta=(a,b)$, $\zeta=(\xi,\eta)$.  For
$\varrho_\alpha(\theta)\le\eps_{\rm lh}H$ and
$\varrho_\alpha(\zeta)\sim H$ one has the exact identity
\begin{align}
\label{eq:LP-Taylor}
 \psi_H(\zeta+\theta)-\psi_H(\zeta)
 &=H^{-1/\alpha}a\,e_{1,H}(\theta,\zeta)
   +H^{-1}b^2e_{2,H}(\theta,\zeta)\nonumber\\
 &\quad+H^{-1}b\eta\,e_{3,H}(\theta,\zeta),
\end{align}
with
\begin{equation}
\label{eq:e3}
\begin{aligned}
 e_{1,H}(\theta,\zeta)
 &=H^{\frac1\alpha-1}\int_0^1\psi'\Bigl(\frac{\varrho_\alpha(\zeta+s\theta)}H\Bigr)
   \,\partial_\xi\varrho_\alpha(\zeta+s\theta)\dd s,\\
 e_{2,H}(\theta,\zeta)
 &=\int_0^1 s\,\psi'\Bigl(\frac{\varrho_\alpha(\zeta+s\theta)}H\Bigr)
   \,g_2(\zeta+s\theta)\dd s,\\
 e_{3,H}(\theta,\zeta)
 &=\phantom{-}\int_0^1\psi'
   \Bigl(\frac{\varrho_\alpha(\zeta+s\theta)}H\Bigr)
   \,g_2(\zeta+s\theta)\dd s ,
\end{aligned}
\end{equation}
where $g_2$ is the smooth degree-zero function of
\eqref{eq:gauge-grad}, and where the three expressions are multiplied
by smooth cutoffs in the rescaled input variables, equal to one on the
stated low--high supports and supported where the whole segment
$\{\zeta+s\theta:0\le s\le1\}$ stays away from the origin in rescaled
coordinates; this does not change the identity on those supports.
All three symbols are supported in a fixed
enlargement of the product block
$\{\varrho_\alpha(\theta)\le\eps_{\rm lh}H\}\times\Ann_H$ and obey
uniform anisotropic Coifman--Meyer bounds there, that is, after the
rescaling $(\xi,a)\mapsto H^{1/\alpha}(\xi,a)$,
$(\eta,b)\mapsto H^{1/2}(\eta,b)$ all their derivatives of every fixed
order are bounded uniformly in $H$ and in $\alpha\in[1,2]$.
\end{lemma}

\begin{proof}
Apply the fundamental theorem of calculus to
$s\mapsto\psi(\varrho_\alpha(\zeta+s\theta)/H)$ and use
\eqref{eq:gauge-grad}:
\[
 \psi_H(\zeta+\theta)-\psi_H(\zeta)
 =\frac1H\int_0^1\psi'\Bigl(\frac{\varrho_\alpha(\zeta+s\theta)}H\Bigr)
 \Bigl[a\,\partial_\xi\varrho_\alpha(\zeta+s\theta)
 +b\,(\eta+sb)\,g_2(\zeta+s\theta)\Bigr]\dd s ,
\]
and split $b(\eta+sb)=b\eta+sb^2$.  This is \eqref{eq:LP-Taylor} with
the three symbols \eqref{eq:e3}.  On the support one has
$\varrho_\alpha(\zeta+s\theta)\sim H$ for all $s\in[0,1]$, so
$|\partial_\xi\varrho_\alpha|\lesssim H^{1-1/\alpha}$ by
\eqref{eq:gauge-grad}, whence $e_{1,H}$ is bounded; $g_2$ is bounded,
so $e_{2,H}$ and $e_{3,H}$ are bounded.  Because $\varrho_\alpha$ is
\emph{smooth} away from the origin and anisotropically homogeneous of
degree one, the rescaled functions
$\varrho_\alpha(\zeta+s\theta)/H$, $H^{1/\alpha-1}\partial_\xi
\varrho_\alpha(\zeta+s\theta)$ and $g_2(\zeta+s\theta)$ have all
derivatives bounded uniformly on the rescaled support, uniformly in
$s\in[0,1]$; the same is then true after integration in $s$.
\end{proof}

To check the sign in \eqref{eq:e3}, observe that at $a=b=0$ the
coefficient of $b$ in \eqref{eq:LP-Taylor} is
$H^{-1}\eta\, g_2(\zeta)\psi'(\varrho_\alpha(\zeta)/H)$, with $g_2>0$.

Throughout what follows, $\Pi_H:=\Pi_{e_{3,H}}$ denotes the bilinear
Fourier multiplier with symbol $e_{3,H}$, and we use
\begin{equation}
\label{eq:Pi-bounds}
 \|\Pi_H(f,g)\|_{L^2(\R^2)}\le C\|f\|_{L^\infty(\R^2)}\|g\|_{L^2(\R^2)},
 \qquad \|b_{H,x_0}\|_{L^\infty(\R)}\le C,
\end{equation}
and the following weighted estimate at each fixed center
\begin{equation}
\label{eq:Pi-weighted}
 \bigl\|w_{H,x_0}\,\Pi_H(f,g)\bigr\|_2^2
 \le C\|f\|_\infty^2\sum_{d\in\mathbb Z}c_d
 \bigl\|w_{H,x_0+dRH^{-1/\alpha}}\,P^\rho_{\sim H}g\bigr\|_2^2 ,
 \qquad \sum_dc_d\le C,
\end{equation}
valid for every $x_0$ with $C$ independent of $H$, $x_0$ and $R\ge1$.
Here the enlargement on the right is chosen equal to one on the
entire high input support of $e_{3,H}$. We may use a second, larger
cutoff for this estimate, since both enlargements meet only a fixed
number of adjacent annuli.
Here, in the notation of \eqref{eq:weight},
$b_{H,x_0}:=b_{H^{1/\alpha},x_0}$, $w_{H,x_0}:=w_{H^{1/\alpha},x_0}$
and $b'_{H,x_0}=\varpi_{H^{1/\alpha},x_0}
=\tfrac{H^{1/\alpha}}{R}w_{H,x_0}^2$.  Both bounds follow from
Lemma~\ref{lem:LP-taylor}.  The rescaled symbol $e_{3,H}$ has bounded
derivatives of every order on a compact set, so its rescaled Wiener
norm is bounded.  Hence \eqref{eq:Pi-bounds} is
\eqref{eq:wiener-bilinear}, and \eqref{eq:Pi-weighted} is
\eqref{eq:weighted-bilinear} of Lemma~\ref{lem:weighted-calculus} with
$\lambda=H^{1/\alpha}$.  Since \eqref{eq:Pi-weighted} holds at a fixed
center, with a summable family of translated strips on the right, it
may be used inside time integrals before the supremum over centers is
taken.

We shall also use repeatedly the anisotropic Bernstein inequalities
\begin{equation}
\label{eq:aniso-bernstein}
 \|\partial_xP^\rho_{\le H}f\|_{L^\infty}\le CH^{1/\alpha}\|f\|_{L^\infty},
 \qquad
 \|\partial_xP^\rho_{\sim H}g\|_{L^2}\le CH^{1/\alpha}\|P^\rho_{\sim H}g\|_{L^2},
\end{equation}
both following from the rescaled kernel bounds and from
$|\xi|\le\varrho_\alpha(\xi,\eta)^{1/\alpha}$ on the support of the
corresponding projection (Lemma~\ref{lem:gauge}).  We also use the
embedding $E^\tau_\alpha(\R^2)\hookrightarrow L^\infty(\R^2)$ and the
algebra property of $E^\tau_\alpha(\R^2)$, both valid for
$\tau>d_\alpha/2$.  Under \eqref{eq:tau-sm} this holds because
$\ell_\alpha^+-d_\alpha/2=(8-5\alpha)/(8\alpha)>0$ in the stated range.

\subsubsection{The cancellation in the cubic energy}

The transverse term in the expansion contains a derivative of the
low frequency factor in $y$. To see which correction to add, we
first commute $\partial_x\partial_y^2$ through a trilinear form.
Here we use only translation invariance of $\Pi_H$ and the fact
that the weight depends on $x$ alone. For $w\in L^\infty(\R)$ put
\begin{equation}
\label{eq:trilinear-form}
 T_w[f,g,h]:=\int_{\R^2}w(x)\,\Pi_H(f,g)\,h\,\dd x\dd y ,
 \qquad
 T:=T_b,\quad T':=T_{b'} ,
\end{equation}
where $b=b_{H,x_0}$.  Since $\Pi_H$ obeys the Leibniz rule in each
Cartesian direction and $b$ does not depend on $y$,
\begin{equation}
\label{eq:delta-identities}
\begin{aligned}
 T[f_y,g,h]+T[f,g_y,h]+T[f,g,h_y]&=0,\\
 T[f_x,g,h]+T[f,g_x,h]+T[f,g,h_x]&=-T'[f,g,h].
\end{aligned}
\end{equation}

\begin{lemma}
\label{lem:trilinear}
Let $f,g,h$ be Schwartz and let $\mathcal D=\partial_x\partial_y^2$.
Then, with $T$, $T'$ as in \eqref{eq:trilinear-form},
\begin{align}
\label{eq:trilinear-master}
 &2\,T[f_y,g_{xy},h]
 +\Bigl(T[\mathcal Df,g,h]+T[f,\mathcal Dg,h]+T[f,g,\mathcal Dh]\Bigr)
 \nonumber\\
 &\qquad=-2T[f_{yy},g_x,h]-T[f_{yy},g,h_x]
 +T[f_x,g_y,h_y]+T[f_{xy},g,h_y]
 \nonumber\\
 &\qquad\quad-T'[f_{yy},g,h]+T'[f_y,g,h_y]+T'[f,g_y,h_y] .
\end{align}
\end{lemma}

\begin{proof}
Denote the $x,y$ derivatives on the three slots by $(A,B)$,
$(C,D)$ and $(E,G)$, respectively. Write $W$ for a derivative
on the weight, so that $WT=T'$. For instance, $BCD$ represents
$T[f_y,g_{xy},h]$. These operations commute. By
\eqref{eq:delta-identities}, we may substitute
\[
 E=-A-C-W,\qquad G=-B-D.
\]
Indeed, the same integration by parts applies to differentiated
inputs and to any derivative of the weight. In this notation the
two sides of \eqref{eq:trilinear-master} are represented by
\begin{align*}
 &2BCD+AB^2+CD^2+EG^2,\\
 &-2B^2C-B^2E+ADG+ABG+W(-B^2+BG+DG).
\end{align*}
After the substitutions both polynomials reduce to
\[
 -B^2C-2ABD-AD^2-W(B+D)^2 .
\]
This gives the identity, including all three terms in which the
derivative falls on the weight.
\end{proof}

Take $f$ at low frequency and $g,h$ on $\Ann_H$. The term
$T[f_y,g_{xy},h]$ on the left of \eqref{eq:trilinear-master} is
the one we cannot bound directly. Differentiating the correction
below supplies the other three terms on that side. Each term on
the right has either an $x$ derivative or two $y$ derivatives on
$f$, or a derivative on the weight. We estimate these three
possibilities in \eqref{eq:residual-count}.

\begin{lemma}
\label{lem:localized-cancellation}
Let $1\le\alpha<2$ and $d_\alpha/2<\tau<\ell$.  Let $u$ be a real
classical solution of \eqref{eq:main} with $\sigma=+1$ on $[0,T]$,
$T\le1$, with sufficient Sobolev regularity for the calculations below.
For $H\ge2$ set
\[
 v_H=P^\rho_{\ll H}u,\qquad z_H=H^\tau P_H^\rho u,\qquad
 Z_H=H^\tau P^\rho_{\sim H}u,
 \qquad b_{H,x_0}=a_0\bigl(H^{1/\alpha}(x-x_0)/R\bigr).
\]
With $\Pi_H$ defined by \eqref{eq:e3}, put
\begin{equation}
\label{eq:localized-functional}
 L_{H,x_0}(t)=\int_{\R^2}b_{H,x_0}|z_H|^2\dd x\dd y
 -\frac1H\int_{\R^2}b_{H,x_0}\Pi_H(v_H,Z_H)z_H\dd x\dd y.
\end{equation}
For $R\ge R_0$ this functional satisfies
\begin{equation}
\label{eq:localized-identity}
 \frac{\dd}{\dd t}L_{H,x_0}+P_{H,x_0}
 \le \frac{C_*H}{R^{\alpha/2}}\sum_dc_d
 E_{H,x_0+dR/\lambda}+|R_{H,x_0}|,
 \qquad \lambda=H^{1/\alpha},
\end{equation}
where
\begin{equation}
\label{eq:PE-def}
 P_{H,x_0}(t)=P_{x_0}(z_H(t)),\qquad
 E_{H,x_0}(t)=E_{x_0}(z_H(t)),\qquad \sum_dc_d\le C,
\end{equation}
with the quadratic forms of Lemma~\ref{lem:positive-comm}.
The remainder $R_{H,x_0}$ is defined explicitly in
\eqref{eq:localized-remainder-definition} below.  Write
\begin{equation}
\label{eq:strip-sup}
 \mathbb P_H(T)=\sup_{x_0}\int_0^TP_{H,x_0}(t)\dd t,
 \qquad \mathbb P_H^*(T)=\sum_{K\sim H}\mathbb P_K(T),
\end{equation}
where the finite range $K\sim H$ contains the enlarged annulus.
For these neighboring sums set
$\mathbb P_1(T)=T\mathcal E^+(T)^2$, to account for the bounded-frequency
part of the enlargement.  If $\mathcal E^+(T)\le\varepsilon_*$, then
\begin{equation}
\label{eq:localized-remainder}
 \sum_{H\ge2}\sup_{x_0}\int_0^T|R_{H,x_0}(t)|\dd t
 \lesssim T^{1/2}\mathcal A^+(T)\mathcal E^+(T)^2
 +T\mathcal E^+(T)^3+T\mathcal E^+(T)^4
 +\frac14\sum_{H\ge2}\mathbb P_H(T).
\end{equation}
At each endpoint the sum of the absolute cubic corrections is bounded
by $C\mathcal E^+(T)^3$.  In particular, for $R$ sufficiently large
and then $\varepsilon_*$ sufficiently small,
\begin{equation}
\label{eq:P-closed}
 \sum_{H\ge2}\mathbb P_H(T)
 \lesssim \mathcal E^+(T)^2
 +T^{1/2}\mathcal A^+(T)\mathcal E^+(T)^2
 +T\mathcal E^+(T)^3+T\mathcal E^+(T)^4.
\end{equation}
\end{lemma}

\begin{proof}
Fix $H\ge2$ and $x_0$, and abbreviate
$v=v_H$, $Z=Z_H$, $z=z_H$, $b=b_{H,x_0}$ and $T_w$ as in
\eqref{eq:trilinear-form}.  All spatial integrals are over $\R^2$.
Put $\mathcal D=\partial_x\partial_y^2$, $\mathcal L_\alpha=D_x^\alpha\partial_x$
and $B(u)=\tfrac12\partial_x(u^2)$; the equation is
$u_t=\mathcal L_\alpha u-\mathcal D u-B(u)$.
For any linear operator $J$ commuting with the projections define
\[
 \Sigma_J=T_b[Jv,Z,z]+T_b[v,JZ,z]+T_b[v,Z,Jz].
\]
Thus the derivative of the cubic correction
$C_{H,x_0}=-H^{-1}T_b[v,Z,z]$ is exactly
\begin{equation}
\label{eq:correction-full-derivative}
 C'_{H,x_0}=H^{-1}\Sigma_{\mathcal D}
             -H^{-1}\Sigma_{\mathcal L_\alpha}
             +Q^{(1)}_{H,x_0}+Q^{(2)}_{H,x_0}+Q^{(3)}_{H,x_0},
\end{equation}
where
\begin{align}
\label{eq:quartic-list}
 Q^{(1)}_{H,x_0}&=\frac1{2H}T_b[P^\rho_{\ll H}\partial_x(u^2),Z,z],\nonumber\\
 Q^{(2)}_{H,x_0}&=\frac1{2H}T_b[v,H^\tau P^\rho_{\sim H}\partial_x(u^2),z],\\
 Q^{(3)}_{H,x_0}&=\frac1{2H}T_b[v,Z,H^\tau P^\rho_H\partial_x(u^2)].\nonumber
\end{align}

\emph{Projected equation and positive commutator.}
Skew-adjointness gives
\[
 \frac{\dd}{\dd t}\int b z^2
 =\langle[\mathcal L_+,b]z,z\rangle
   -2H^\tau\int b z P_H^\rho B(u).
\]
Combining this identity with \eqref{eq:correction-full-derivative}
and Lemma~\ref{lem:positive-comm} proves
\eqref{eq:localized-identity} with the exact definition
\begin{equation}
\label{eq:localized-remainder-definition}
 R_{H,x_0}=-2H^\tau\int b z P_H^\rho B(u)
       +H^{-1}\Sigma_{\mathcal D}-H^{-1}\Sigma_{\mathcal L_\alpha}
       +\sum_{j=1}^3Q^{(j)}_{H,x_0}.
\end{equation}
We combine the cubic terms before estimating them.

Choose the fixed enlarged cutoff to equal one on every high input
that can interact with $P^\rho_{\ll H}$ and reach the output annulus.
The low cutoff is small enough that $P_H^\rho(v^2)=0$ and
$P^\rho_{\sim H}v=0$.  The identity
$u^2=v^2+2v(u-v)+(u-v)^2$ then gives
\[
 H^\tau P_H^\rho B(u)
 =P_H^\rho\partial_x(vZ)
   +\frac{H^\tau}{2}P_H^\rho\partial_x((u-v)^2).
\]
The second term contains only comparable-input interactions at scales
$M\gtrsim H$, with constants allowed to depend on the fixed low cutoff.
For the first term we use the identity
\begin{equation}
\label{eq:comm-exact}
 \psi_H(\zeta+\theta)\widetilde\psi_H(\zeta)-\psi_H(\zeta)
 =[\psi_H(\zeta+\theta)-\psi_H(\zeta)]\widetilde\psi_H(\zeta).
\end{equation}
Consequently
\[
 P_H^\rho\partial_x(vZ)-v\partial_xz
 =\mathcal B_{\psi_H(\zeta+\theta)-\psi_H(\zeta)}(v,\partial_xZ)
  +P_H^\rho(v_xZ).
\]
The transport term contributes $\int(b'v+bv_x)z^2$.
The first two terms of \eqref{eq:LP-Taylor} place, respectively,
one $x$-derivative or two $y$-derivatives on $v$.
The remaining contribution to the quadratic energy derivative is
\begin{equation}
\label{eq:bad-sm}
 \mathcal N_{H,x_0}:=\frac2H T_b[v_y,Z_{xy},z].
\end{equation}
Its sign follows from the two factors $i$ associated with the
transverse derivatives and the factor $-2$ in the energy identity.

\emph{Exact cubic cancellation.}
Applying Lemma~\ref{lem:trilinear} to $(v,Z,z)$ yields
\begin{align}
\label{eq:cancellation-computation}
 \mathcal N_{H,x_0}+H^{-1}\Sigma_{\mathcal D}
 &=\frac1H\bigl(-2T_b[v_{yy},Z_x,z]-T_b[v_{yy},Z,z_x]\bigr)\nonumber\\
 &\quad+\frac1H\bigl(T_b[v_x,Z_y,z_y]+T_b[v_{xy},Z,z_y]\bigr)\nonumber\\
 &\quad+\frac1H\bigl(-T_{b'}[v_{yy},Z,z]
            +T_{b'}[v_y,Z,z_y]+T_{b'}[v,Z_y,z_y]\bigr).
\end{align}
Identity \eqref{eq:cancellation-computation} fixes the negative sign of
the cubic correction in \eqref{eq:localized-functional}.
Every term on the right has a low $x$-derivative, two low
$y$-derivatives, or a derivative of the weight.

\emph{Longitudinal contribution.}
Write $F(\xi)=\xi|\xi|^\alpha$.  In the Fourier representation of
$-H^{-1}\Sigma_{\mathcal L_\alpha}$ let
$k=\xi_1+\xi_2+\xi_3$ and $h=k-\xi_1$.
The high-frequency sum obeys the exact formula
\begin{equation}
\label{eq:long-exact}
 F(\xi_2)+F(-\xi_2+h)
 =h\int_0^1(\alpha+1)|\xi_2-sh|^\alpha\dd s.
\end{equation}
The integral divided by $H$ has uniformly bounded localized Wiener
norm by \eqref{eq:wiener-average}.  The additional term
$H^{-1}F(\xi_1)$ is $\xi_1$ times another such multiplier.
The factor $\xi_1$ places $\partial_x$ on $v$, while the factor $k$
is transferred to $b'$.  For the latter, Fourier inversion of the
localized multiplier produces translates of all three inputs paired
against $b'$; Cauchy--Schwarz and the translated-strip covering apply
also to these trilinear kernels.  Thus the two types of contribution
are bounded by
\[
 C\|v_x\|_\infty\|Z\|_2\|z\|_2,
 \qquad
 C\|v\|_\infty H^{-1}
 \sum_dc_d(\widetilde Q_{H,x_0+dR/\lambda}+Q_{H,x_0+dR/\lambda}),
\]
respectively.  This argument uses localized Wiener bounds, without
assuming smoothness of the fractional phase across $\xi=0$.
Here the quadratic forms are
\begin{equation}
\label{eq:bprime-positive}
 \begin{gathered}
 Q_{H,x_0}=\int b'|V(D)z|^2,\quad
 \widetilde Q_{H,x_0}=\int b'|V(D)Z|^2,\quad
 V=|\partial_\xi\omega_+|^{1/2},\\
 \int b'|z|^2\le\frac CH\sum_dc_dQ_{H,x_0+dR/\lambda}.
 \end{gathered}
\end{equation}
Lemma~\ref{lem:weighted-ellipticity} and \eqref{eq:positive-tail} give
\begin{equation}
\label{eq:Q-vs-P}
 \sup_{x_0}\int_0^TQ_{H,x_0}\dd t\le C\mathbb P_H(T),\qquad
 \sup_{x_0}\int_0^T\widetilde Q_{H,x_0}\dd t\le C\mathbb P_H^*(T).
\end{equation}
For the second bound expand the enlarged cutoff into finitely many
neighboring blocks.  Cauchy--Schwarz handles their cross terms, and
\eqref{eq:covering} compares the weights at comparable scales.
The bounded-frequency part is at most $CT\mathcal E^+(T)^2$ by
Bernstein.  Finite overlap consequently gives
$\sum_{H\ge2}\mathbb P_H^*\lesssim
\sum_{H\ge2}\mathbb P_H+T\mathcal E^+(T)^2$.

\emph{Cubic estimates without a derivative of the weight.}
For every dyadic $J$ put
\[
 A_J(t)=\|\langle\varrho_\alpha(D)\rangle^{1/\alpha}P_J^\rho u(t)\|_\infty .
\]
Then $\sum_J\|A_J\|_{L^2_T}=\mathcal A^+(T)$.
Write $\beta_1=(j_x,j_y)$ for the derivatives on the low
frequency factor. In the four terms of
\eqref{eq:cancellation-computation} without $b'$ we have
$\beta_1+\beta_2+\beta_3=(1,2)$. Bernstein's inequality and
\eqref{eq:Pi-bounds} give, with $v_J=P_J^\rho u$,
\begin{equation}
\label{eq:residual-count}
 \bigl|H^{-1}T_b[\partial^{\beta_1}v_J,\partial^{\beta_2}Z,\partial^{\beta_3}z]\bigr|
 \le C(J/H)^{(j_x-1)/\alpha+j_y/2}
 A_J(t)\|Z\|_2\|z\|_2.
\end{equation}
The possible pairs $(j_x,j_y)$ are $(0,2)$, $(1,0)$ and $(1,1)$.
Each gives a nonnegative exponent for
$\alpha\ge1$.  The transport term containing $v_x$, the other Taylor
terms, and the low-derivative longitudinal terms have the same bound.
Sum first in $J$ and use finite overlap of the high annuli.  At each
time $\sum_H\|Z_H\|_2\|z_H\|_2\lesssim\mathcal E^+(T)^2$.
Consequently, for every one of these cubic terms,
\begin{equation}
\label{eq:T3-total}
 \sum_{H\ge2}\sup_{x_0}\int_0^T
 \bigl|H^{-1}T_b[\partial^{\beta_1}v,\partial^{\beta_2}Z,\partial^{\beta_3}z]\bigr|\dd t
 \lesssim T^{1/2}\mathcal A^+(T)\mathcal E^+(T)^2.
\end{equation}
At $\alpha=1$ the $(0,2)$ exponent is zero; the dyadic $\ell^1$
definition of $\mathcal A^+$ is what permits the low-frequency sum.

For the comparable-input terms put
$Y_M(t)=M^\tau\|P_M^\rho u(t)\|_2$ and
$Y_M^*(t)=\sum_{K\sim M}Y_K(t)$.
The output derivative costs $H^{1/\alpha}$, so their contribution at
output $H$ is bounded by
\[
 C Y_H\sum_{M\gtrsim H}(H/M)^{\tau+1/\alpha}A_M Y_M^*.
\]
The kernel $(H/M)^{\tau+1/\alpha}\mathbf1_{M\gtrsim H}$ is summable
in both dyadic indices.  Its $\ell^2$ bound, followed by
$\sum_M A_M$ and Cauchy--Schwarz in time, gives the right side of
\eqref{eq:T3-total}.  Bounded-frequency terms are also bounded by
$CT\mathcal E^+(T)^3$.

\emph{Cubic estimates with a derivative of the weight.}
The three terms to estimate are, explicitly,
\[
 B_{2,H,x_0}=T_{b'}[v_{yy},Z,z],\qquad
 B_{1,H,x_0}=T_{b'}[v_y,Z,z_y],\qquad
 B_{0,H,x_0}=T_{b'}[v,Z_y,z_y].
\]
They contain two input derivatives, both transverse; the longitudinal
derivative has fallen on the weight.  For the contribution $B_{q,H,x_0}^{J}$
with $v$ replaced by $v_J$, the weighted estimate, transverse Bernstein,
and \eqref{eq:bprime-positive} give
\[
 \begin{aligned}
 H^{-1}|B_{q,H,x_0}^{J}(t)|
 &\le \frac CH(J/H)^{q/2}\|v_J(t)\|_\infty\\
 &\qquad\times
 \left(\sum_dc_d\widetilde Q_{H,x_0+dR/\lambda}(t)\right)^{1/2}
 \left(\sum_dc_d Q_{H,x_0+dR/\lambda}(t)\right)^{1/2}.
 \end{aligned}
\]
The constants and the total mass of the coefficients of the translated weights are
uniform in $J$ and $H$.  Moreover
\begin{equation}
\label{eq:algebra-margin-sm}
 \sum_J\|P_J^\rho u\|_{L^\infty_{T,x,y}}
 \lesssim\mathcal E^+(T)\sum_JJ^{d_\alpha/2-\ell}
 \lesssim\mathcal E^+(T),\qquad \ell>d_\alpha/2.
\end{equation}
Integrate at a fixed center, apply Cauchy--Schwarz in time, and then
use \eqref{eq:Q-vs-P} and take the center supremum.  Summation gives
\[
 \begin{aligned}
 &\sum_{H\ge2}\sup_{x_0}\int_0^T\frac1H
 \bigl(|T_{b'}[v_{yy},Z,z]|+|T_{b'}[v_y,Z,z_y]|
                         +|T_{b'}[v,Z_y,z_y]|\bigr)\dd t\\
 &\qquad\le C\mathcal E^+(T)
 \left(\sum_{H\ge2}\mathbb P_H(T)+T\mathcal E^+(T)^2\right).
 \end{aligned}
\]
The transport term $\int b'v z^2$ and the weight-derivative
longitudinal term obey the same bound.  Their combined contribution
is at most one quarter of the positive sum plus
$CT\mathcal E^+(T)^3$ once $\varepsilon_*$ is chosen small enough.  No smallness of $\mathcal A^+$ is used here.
For the application to Proposition~\ref{prop:ell-smoothing}, the
embedding condition follows from
$\ell_\alpha^+-d_\alpha/2=(8-5\alpha)/(8\alpha)>0$ on $1\le\alpha<4/3$.

\emph{Quartic terms and endpoints.}
At a fixed time let
$a_H=H^\tau\|P_H^\rho u\|_2$ and
$d_H=H^\tau\|P_H^\rho(u^2)\|_2$, with stars denoting neighboring sums.
The algebra property at $\tau>d_\alpha/2$ gives
$\|a\|_{\ell^2}\lesssim\mathcal E^+$ and
$\|d\|_{\ell^2}\lesssim(\mathcal E^+)^2$.
The three terms in \eqref{eq:quartic-list} satisfy respectively
\begin{gather*}
 |Q^{(1)}_{H,x_0}|\lesssim H^{1/\alpha-1}(\mathcal E^+)^2a_H^*a_H,
 \\
 |Q^{(2)}_{H,x_0}|\lesssim H^{1/\alpha-1}\mathcal E^+d_H^*a_H,
 \qquad
 |Q^{(3)}_{H,x_0}|\lesssim H^{1/\alpha-1}\mathcal E^+a_H^*d_H.
\end{gather*}
Since $H^{1/\alpha-1}\le1$, Cauchy--Schwarz in the dyadic index and
then time integration give
\begin{equation}
\label{eq:quartic-total}
 \sum_{H\ge2}\sup_{x_0}\int_0^T\sum_{j=1}^3|Q^{(j)}_{H,x_0}(t)|\dd t
 \lesssim T\mathcal E^+(T)^4.
\end{equation}
This also works at $\alpha=1$.  The cubic endpoint bound is
\[
 \sum_{H\ge2}\sup_{x_0}|C_{H,x_0}(t)|
 \lesssim\|u(t)\|_\infty\sum_{H\ge2}H^{-1}a_H^*a_H
 \lesssim\mathcal E^+(T)^3.
\]
It controls the endpoints by the global energy; individual localized
functionals need not be coercive.  The preceding cubic and quartic
bounds prove \eqref{eq:localized-remainder}.

Finally integrate \eqref{eq:localized-identity} at a fixed center,
then take its supremum and sum.  The endpoint terms are at most
$C((\mathcal E^+)^2+(\mathcal E^+)^3)$.
By \eqref{eq:positive-tail} and \eqref{eq:sup-int} the linear error is
at most $C R^{-\alpha/2}\sum_H\mathbb P_H$, which is at most one eighth
of that sum for large $R$.  Thus
\[
 \frac58\sum_{H\ge2}\mathbb P_H
 \lesssim (\mathcal E^+)^2+(\mathcal E^+)^3
 +T^{1/2}\mathcal A^+(\mathcal E^+)^2
 +T(\mathcal E^+)^3+T(\mathcal E^+)^4.
\]
For classical solutions the sum is finite by Bernstein and sufficiently
high Sobolev regularity.  Smallness absorbs the cubic endpoint bound
into the global quadratic bound, proving \eqref{eq:P-closed}.
All constants are independent of higher Sobolev norms of $u$.
\end{proof}

\begin{proof}[Proof of Proposition~\ref{prop:ell-smoothing}]
Lemma~\ref{lem:localized-cancellation} gives \eqref{eq:P-closed}.  It
remains to dominate $S^+_\tau(T)^2$ by $\sum_H\mathbb P_H(T)$.
Lemma~\ref{lem:local-mean}, applied with $\mathcal H=L^2_{y,T}$, with
the profile $q=w^2$ of \eqref{eq:profile} and with scale
$H^{1/\alpha}/R$, gives
\[
 \bigl\|\la\varrho_\alpha(D)\ra^{\tau}|\partial_\xi\omega_+(D)|^{1/2}
 P^\rho_Hu\bigr\|^2_{L^\infty_xL^2_{y,T}}
 \lesssim\sup_{x_0}\int_0^TQ_{H,x_0}(t)\dd t
 \lesssim\mathbb P_H(T),
\]
the last step being \eqref{eq:Q-vs-P}.  The fixed low block is bounded by $CT\mathcal E^+(T)^2$ using
Bernstein.  Summing over $H\ge2$, adding this low-block bound, and
using \eqref{eq:P-closed} bounds $S^+_\tau(T)^2$ by the right-hand side of
\eqref{eq:SM-proved}.  The use of $H^\tau$ rather than the continuously varying multiplier
$\la\varrho_\alpha\ra^\tau$ is harmless: their quotient on an enlarged
annulus is a uniformly bounded anisotropic block multiplier on
$L^\infty_xL^2_{y,T}$.
This proves \eqref{eq:SM-proved}.
\end{proof}

The restriction $\alpha<4/3$ in Proposition~\ref{prop:ell-smoothing} is
not used by the commutator calculus; it is the range in which
\eqref{eq:rdef} improves \eqref{eq:RV}, and it lies inside the algebra
range $\ell_\alpha^+>d_\alpha/2$.

\subsection{The transition commutator for the focusing sign}
\label{subsec:foc-direct}

We first determine where to use each coordinate direction.
At every frequency at least one component of the group velocity
has the size required for smoothing.

\begin{lemma}
\label{lem:velocity}
For $\alpha\in[1,2]$ and $N\ge2$ we have
$|\nabla\omega_-(\zeta)|\gtrsim_\alpha N^\alpha$ on $|\zeta|\sim N$.
The order $N^\alpha$ is attained at $|\xi|\sim N$, $\eta=0$.
There is a finite partition of unity on the annulus subordinate to signed
charts on each of which one fixed component $v_\nu$ of
$\nabla\omega_-$ has constant sign and satisfies
$|v_\nu|\gtrsim N^\alpha$.
\end{lemma}

\begin{proof}
Put $A=(\alpha+1)|\xi|^\alpha$ and $B=\eta^2$, so that the first
component of $\nabla\omega_-$ is $B-A$.  On $N/2\le|\zeta|\le2N$ one has
$A+B\gtrsim N^\alpha$, since $N\ge2$ and $\alpha\le2$.  If
$|B-A|\ge(A+B)/3$, the first component alone gives the bound.
Otherwise $A/2<B<2A$; then $A>(A+B)/3\gtrsim N^\alpha$ and $B\sim A$,
so that $|\xi|\sim N$, $|\eta|\sim N^{\alpha/2}$ and
$|2\xi\eta|\sim N^{1+\alpha/2}\ge N^\alpha$ because $\alpha\le2$.
Taking $\eta=0$ and $|\xi|\sim N$ shows that the order $N^\alpha$ is
attained.  Allowing $|B-A|>(A+B)/4$ for the first region and
$|B-A|<(A+B)/3$ for the second gives an open cover with overlap.
Separating the two signs of the chosen component in each region
gives the desired charts. The construction in
Lemma~\ref{lem:foc-positive} gives the uniform cutoff bounds.
\end{proof}

Here $\partial_\xi\omega_-$ vanishes on $\Gamma^-_\alpha$, so a single
chart is not possible.  Let $\chi_{\nu,N}$ be the signed charts furnished
by Lemma~\ref{lem:velocity}, with $z_\nu=x$ on a chart where $v_x$ is
elliptic and $z_\nu=y$ on a chart covering a band around
$\Gamma^-_\alpha$, and set
\begin{align}
\label{eq:hyp-norms}
 \mathcal E^-(T)&=\|u\|_{L^\infty_TH^s},
 &\mathcal A^-(T)&=\|\nabla u\|_{L^2_TL^\infty},
 \nonumber\\
 \mathcal M^-(T)&=\mathcal M(u;T),
&S^-_\tau(T)^2&=\sum_{N\ge2,\nu}
 \bigl\|J^\tau|v_\nu(D)|^{1/2}\chi_{\nu,N}(D)P_Nu
 \bigr\|^2_{L^\infty_{z_\nu}L^2_{z_\nu^\perp,T}} .
\end{align}

\subsubsection{The cost of changing direction}

The chart decomposition produces a transverse commutator with
symbol
\begin{equation}
\label{eq:foc-comm-symbol}
 m_N(\theta,\zeta)
 =i\xi b\int_0^1\partial_\eta a_N(\zeta+t\theta)\dd t,
 \qquad \theta=(a,b),\quad\zeta=(\xi,\eta),
\end{equation}
where $a_N$ is a smooth chart profile at scales $(N,\mu)$ and
$\mu=N^{\alpha/2}$.  After the factor $ib$ is placed on the low
input, the remaining multiplier has size $N/\mu$.
The following estimate treats the full transverse increment.

\begin{proposition}
\label{prop:foc-direct-commutator}
Let $1\le\alpha<2$, $\mu=N^{\alpha/2}$, and let $a_N$ be a chart cutoff
whose derivative profile $\partial_\eta a_N$ has Fourier
algebra norm at most $C\mu^{-1}$, uniformly in $N$.
We verify this bound for the cutoffs in the proof of
Lemma~\ref{lem:foc-positive}. Let $\chi_N$ be the product of smooth
low and high cutoffs at scale $N$ with fixed rescaled profiles, let $M_N=m_N\chi_N$ with $m_N$ as in
\eqref{eq:foc-comm-symbol}, and let $A_{N,z_0}$ be operators uniformly
bounded on $L^2$.  Put $z_N=J^\tau P_Nu$ and let $h_N$ satisfy
$\|h_N(t)\|_2\le CN^\tau\|\wt P_Nu(t)\|_2$ for a fixed enlargement
$\wt P_N$.  Then, for
\begin{equation}
\label{eq:foc-Rdef}
 \mathcal R_N(t;z_0)
 :=\operatorname{Re}\bigl\la\mathcal B_{M_N}(u,z_N),A_{N,z_0}h_N\bigr\ra ,
\end{equation}
one has the pointwise bound, uniform in the center $z_0$ and in the
finite chart family,
\begin{equation}
\label{eq:foc-direct-fixed}
 \bigl|\mathcal R_N(t;z_0)\bigr|
 \le C\,N^{1-\alpha/2}\,\|\partial_yu(t)\|_{L^\infty}\,
 N^{2\tau}\bigl\|\wt P_Nu(t)\bigr\|_{L^2}^2 .
\end{equation}
Consequently, if $2\tau+1-\tfrac\alpha2\le2s$, that is if
$\tau\le s-\tfrac12+\tfrac\alpha4$, then
\begin{equation}
\label{eq:foc-direct-summed}
 \sum_{N\ge2}\ \sup_{z_0}\int_0^T
 \bigl|\mathcal R_N(t;z_0)\bigr|\dd t
 \ \le\ C\,T^{1/2}\,\mathcal A^-(T)\,\mathcal E^-(T)^2 .
\end{equation}
The estimate uses no relation between input and output charts and
covers all transverse increments, including $|b|\gg\mu$.
\end{proposition}

\begin{proof}
Since multiplication by $ib$ on the low variable is $\partial_y$ acting
on the low input, write $M_N=ib\,n_N$ with
\begin{equation}
\label{eq:foc-nN}
 n_N(\theta,\zeta)
 =\xi\,\chi_N\int_0^1\partial_\eta a_N(\zeta+t\theta)\dd t ,
 \qquad
 \mathcal B_{M_N}(u,z_N)=\mathcal B_{n_N}(\partial_yu,z_N).
\end{equation}
We claim that $n_N$ is the Fourier transform of a finite measure on
$\R^4$ of total variation at most $CN/\mu$.  Let
$q_N=\partial_\eta a_N$ and write $q_N(\zeta)=\int e^{i\zeta\cdot X}
\dd\nu_N(X)$ with $\|\nu_N\|\le C\mu^{-1}$, which is the hypothesis.
Then
\[
 q_N(\zeta+t\theta)
 =\int e^{i\zeta\cdot X}e^{it\theta\cdot X}\dd\nu_N(X)
\]
is, as a function of $(\theta,\zeta)\in\R^4$, the Fourier transform of
the pushforward of $\nu_N$ under $X\mapsto(tX,X)$, whose total
variation is $\|\nu_N\|$ for every $t\in[0,1]$; integrating in $t$
preserves that bound.  Multiplication by the smooth cutoffs $\chi_N$
corresponds to convolution with measures of uniformly bounded total
variation, and multiplication by $\xi$ times the high cutoff has
Fourier algebra norm at most $CN$.  Hence
the representing measure has total variation at most $CN/\mu$, which proves the claim.
Integration against that measure and Minkowski's inequality give
\[
 \bigl\|\mathcal B_{n_N}(f,g)\bigr\|_{L^2}
 \le C\frac N\mu\,\|f\|_{L^\infty}\|g\|_{L^2},
\]
so that, by \eqref{eq:foc-nN}, Cauchy--Schwarz and
$\|A_{N,z_0}\|_{L^2\to L^2}\le C$,
\[
 |\mathcal R_N(t;z_0)|
 \le C\frac N\mu\|\partial_yu(t)\|_\infty\|z_N(t)\|_2\|h_N(t)\|_2 ,
\]
which is \eqref{eq:foc-direct-fixed}.

For \eqref{eq:foc-direct-summed}, note first that the right-hand side of
\eqref{eq:foc-direct-fixed} does not depend on $z_0$, so the supremum
over centers may be taken there at no cost.  Integrate that pointwise
bound in $t$, and only then sum the nonnegative terms: at each fixed
time, by the finite overlap of the enlarged annuli,
\[
 \sum_{N\ge2}N^{2\tau+1-\frac\alpha2}\|\wt P_Nu(t)\|_2^2
 \le C\sup_{N}N^{2\tau+1-\frac\alpha2-2s}\cdot
 \sum_{N}N^{2s}\|\wt P_Nu(t)\|_2^2
 \le C\|u(t)\|_{H^s}^2
\]
whenever $2\tau+1-\tfrac\alpha2\le2s$.  Finally
$\int_0^T\|\partial_yu(t)\|_\infty\dd t\le T^{1/2}\mathcal A^-(T)$.
\end{proof}

\subsubsection{The positive commutator in each direction}

\begin{lemma}
\label{lem:foc-positive}
Let $1\le\alpha\le2$. The partition in Lemma~\ref{lem:velocity}
may be chosen so that
$\sum_\nu\chi_{\nu,N}^2=1$ on the annulus and the following properties
hold.  On an $x$-chart,
\[
 |v_x|\ge c_\alpha\bigl(|\xi|^\alpha+\eta^2\bigr),
\]
whereas each $y$-chart is supported where
$|\xi|\sim N$, $|\eta|\sim\mu=N^{\alpha/2}$ and
$|v_y|\sim N\mu$.  Let $\epsilon_\nu$ be the sign of $v_\nu$,
$\lambda_x=N$, $\lambda_y=\mu$, and put
\[
 b_{\nu,z_0}=a_0\!\left(\frac{\lambda_\nu(z_\nu-z_0)}R\right),
 \qquad
 A_{\nu,N,z_0}
 =\epsilon_\nu\chi_{\nu,N}(D)b_{\nu,z_0}\chi_{\nu,N}(D),
\]
with the profile $a_0$ of \eqref{eq:profile}.  These are self-adjoint
operators uniformly bounded on $L^2$.  If
$V_{\nu,N}=|v_\nu(D)|^{1/2}\chi_{\nu,N}(D)$ and
\[
 p_{\nu,N}(f;z_0)=\frac{\lambda_\nu}R
 \left\|w\!\left(\frac{\lambda_\nu(z_\nu-z_0)}R\right)
                  V_{\nu,N}f\right\|_2^2,
\]
then, for $R$ sufficiently large,
\begin{equation}
\label{eq:foc-positive-linear}
 \left\langle[i\omega_-(D),A_{\nu,N,z_0}]f,f\right\rangle
 \ge c\,p_{\nu,N}(f;z_0)
 -CR^{-\alpha/2}\sum_{d\in\mathbb Z}c_d
              p_{\nu,N}(f;z_0+dR/\lambda_\nu),
\end{equation}
where $c_d\ge0$ and $\sum_dc_d\le C$.
The constants are independent of $N$, $z_0$ and $R$.
\end{lemma}

\begin{proof}
We first fix the charts, which are used only for $N\ge2$.  Put
$X=\xi/N$ and $Y=\eta/\mu$, with $\mu=N^{\alpha/2}$.  On a slightly
enlarged isotropic annulus one has $|X|\le C$, $X^2+Y^2\ge c>0$ and
\[
 v_x/N^\alpha=Y^2-(\alpha+1)|X|^\alpha ,
\]
so that for $|Y|$ sufficiently large only the positive $x$-chart is
needed.  On the remaining compact set we use the two signed regions
where $|v_x|>c_\alpha(|\xi|^\alpha+\eta^2)$, and signed $y$-regions,
separated according to the sign of $\xi\eta$, around the transition
curve, where $|X|\sim|Y|\sim1$.  We choose a smooth partition
subordinate to these open sets, normalized by the square root of the
sum of its squares, extend the positive $x$-profile by one and the
other profiles by zero for large $|Y|$, and multiply by a smooth outer
isotropic cutoff equal to one on the annulus.  Thus, on the support of
the outer cutoff, each chart symbol is the product of this cutoff with
either a compactly supported smooth profile of $(X,Y)$ or one plus
such a profile; the compact extensions may be taken with fixed margins
in $X$ and near $(0,0)$.  The product bound in the Wiener algebra and
dilation invariance give
\[
 \|\chi_{\nu,N}\|_A+
 N\|\partial_\xi\chi_{\nu,N}\|_A+
 \mu\|\partial_\eta\chi_{\nu,N}\|_A\lesssim 1,
\]
and the same construction applies to the enlarged chart cutoffs.

Since the chart multipliers commute with $\omega_-(D)$, it suffices
to evaluate the commutator on $g=\chi_{\nu,N}(D)f$.
On a $y$-chart the longitudinal dispersion commutes with the
weight.  Writing $(a_0^{(j)})_{\nu,z_0}$ for the unscaled derivative evaluated
at $\lambda_\nu(z_\nu-z_0)/R$,
the transverse polynomial gives
\begin{equation}
\label{eq:foc-exact-y-comm}
 [i\omega_-(D),b_{\nu,z_0}]
 =-\frac{2\mu}{R}(a_0')_{\nu,z_0}\partial_x\partial_y
  -\frac{\mu^2}{R^2}(a_0'')_{\nu,z_0}\partial_x .
\end{equation}
Indeed, the transverse part of $i\omega_-(D)$ is
$-\partial_x\partial_y^2$, and
$[\partial_x\partial_y^2,b_{\nu,z_0}]
=\partial_x(2\partial_yb_{\nu,z_0}\,\partial_y+\partial_y^2b_{\nu,z_0})$.
To treat both terms at once, we take the Fourier transform in $x$ and
write the commutator as a divided difference in $\eta$ against
$\widehat{b'}(\eta-\eta')$, where $b'$ denotes the $y$-derivative of
$b_{\nu,z_0}$.  With $V(\xi,\eta)=|2\xi\eta|^{1/2}=|v_y|^{1/2}$ one has
the exact identity
\[
 \epsilon_\nu\xi(\eta+\eta')
 = V(\xi,\eta)V(\xi,\eta')
   +\tfrac12\bigl(V(\xi,\eta)-V(\xi,\eta')\bigr)^2
\]
whenever $(\xi,\eta)$ and $(\xi,\eta')$ both lie on the signed chart.
Since $a_0'=w^2$, the first term gives $p_{\nu,N}(f;z_0)$.  For the
second we put $X=\xi/N$, $Y=\eta/\mu$ and $h=R(\eta-\eta')/\mu$; by the
band limitation of the profile, $|h|\le C_w$.  On slightly enlarged
supports $|X|,|Y|,|Y-h/R|\sim1$, and for $R$ large the transverse
arguments have the same sign.  Factoring $h/R$ out of each square-root
difference shows that, after division by $V(\xi,\eta)V(\xi,\eta')$, the
second term is $R^{-2}$ times a smooth function of $(X,Y,h)$ with
uniformly bounded derivatives on fixed compact sets.  Inserting smooth
cutoffs, its Wiener norm in $(\xi,\eta,\eta')$ is $O(R^{-2})$ by linear
invariance.  Fourier inversion then translates the two copies of
$V(D)g$ in $y$ and adds a unimodular phase on each $\xi$ slice, so that
Cauchy--Schwarz against $b'$ and the covering of
Lemma~\ref{lem:weighted-calculus} bound the error by
\[
 C R^{-2}\sum_d c_d\,p_{\nu,N}(f;z_0+dR/\mu),
 \qquad \sum_dc_d\le C .
\]
The coefficients are independent of the slice, because the joint
Wiener kernel was used.  Since $R^{-2}\le R^{-\alpha/2}$, this proves
\eqref{eq:foc-positive-linear} on a $y$-chart.

On an $x$-chart the ratio $|v_x|/N^\alpha$ is not bounded above
uniformly in $N$: it is of size $N^{2-\alpha}$ where $|\eta|\sim N$.
We therefore do not rescale the transverse variable, and argue on
each transverse frequency separately.  The weight $b_{\nu,z_0}$
depends only on $x$, and $\omega_-(D)$, $\chi_{\nu,N}(D)$ are Fourier
multipliers.  Hence the partial Fourier transform in $y$ writes both
$\langle[i\omega_-(D),b_{\nu,z_0}]g,g\rangle$ and $p_{\nu,N}(f;z_0)$
as integrals over $\eta$ of one-dimensional forms in $x$.  Fix $\eta$,
write $G(\xi)=\wh g(\xi,\eta)$, $F(\xi)=\xi|\xi|^\alpha$ and
$b'=\partial_xb_{\nu,z_0}$.  In the normalization of
\eqref{eq:comm-exact-rep}, the $\eta$-slice of
$\epsilon_\nu\langle[i\omega_-(D),b_{\nu,z_0}]g,g\rangle$ is
\[
 \frac1{(2\pi)^2}\iint\wh{b'}(\xi-\xi')\,
 \epsilon_\nu Q(\xi,\xi')\,G(\xi')\overline{G(\xi)}\dd\xi'\dd\xi,
\]
where $Q$ is the divided difference
\begin{equation}
\label{eq:foc-x-comm-expansion}
 Q(\xi,\xi'):=\frac{\omega_-(\xi,\eta)-\omega_-(\xi',\eta)}{\xi-\xi'}
 =\eta^2-\frac{F(\xi)-F(\xi')}{\xi-\xi'},
\end{equation}
extended continuously to the diagonal.

\emph{Size of the velocity.}  Put $\Lambda=(N^\alpha+\eta^2)^{1/2}$ and
$V(\xi)=|v_x(\xi,\eta)|^{1/2}$.  On the annulus either
$|\xi|\ge N/4$ or $|\eta|\ge N/4$, and in both cases
$|\xi|^\alpha+\eta^2\ge\Lambda^2/32$.  By the lower bound on
$x$-charts there is $c_1>0$, depending only on $\alpha$ and the
chart construction, such that
\begin{equation}
\label{eq:foc-x-size}
 \epsilon_\nu v_x(\xi,\eta)=V(\xi)^2\ge2c_1\Lambda^2
 \qquad\text{on the $x$-chart.}
\end{equation}

\emph{An exact splitting.}  By \eqref{eq:K-exact},
$(F(\xi)-F(\xi'))/(\xi-\xi')=\mathcal K(\xi,\xi')$.  Since
$\epsilon_\nu v_x(\xi,\eta)=\epsilon_\nu\eta^2
-\epsilon_\nu(\alpha+1)|\xi|^\alpha$, the elementary identity
$\tfrac12(a+b)=\sqrt{ab}+\tfrac12(\sqrt a-\sqrt b)^2$ gives, on the
chart,
\begin{equation}
\label{eq:foc-x-split}
 \epsilon_\nu Q(\xi,\xi')
 =V(\xi)V(\xi')+\tfrac12\bigl(V(\xi)-V(\xi')\bigr)^2
 +\epsilon_\nu\mathcal D_1(\xi,\xi'),
\end{equation}
where
\[
 \mathcal D_1(\xi,\xi')
 :=(\alpha+1)\Bigl(\frac{|\xi|^\alpha+|\xi'|^\alpha}2
 -\int_0^1\bigl|(1-s)\xi'+s\xi\bigr|^\alpha\dd s\Bigr).
\]
The transverse frequency has cancelled from $\mathcal D_1$.  Moreover
$V(\xi)^2-V(\xi')^2=-\epsilon_\nu(\alpha+1)(|\xi|^\alpha-|\xi'|^\alpha)$,
so that
\begin{equation}
\label{eq:foc-x-sqdiff}
 \bigl(V(\xi)-V(\xi')\bigr)^2
 =(\alpha+1)^2\bigl(|\xi|^\alpha-|\xi'|^\alpha\bigr)^2
 \int_0^\infty t\,e^{-tV(\xi)}e^{-tV(\xi')}\dd t .
\end{equation}
The first term of \eqref{eq:foc-x-split} contributes exactly
$\int b'|V(D)g|^2$; after integration in $\eta$ this is
$p_{\nu,N}(f;z_0)$.  It remains to bound the other two terms with
constants independent of $N$ and $\eta$.

\emph{Uniform one-dimensional kernels.}  We use the following
elementary bound.  Let $C_0\ge1$ and let $m(X)=\Phi(X,|X|^\alpha)$, where
$\Phi\in C^2(\R\times[0,\infty))$ vanishes for $|X|\ge C_0$.  For
$X\ne0$,
\[
 m''=\Phi_{11}+2\alpha|X|^{\alpha-1}\sgn X\,\Phi_{12}
 +\alpha^2|X|^{2\alpha-2}\Phi_{22}
 +\alpha(\alpha-1)|X|^{\alpha-2}\Phi_2 ,
\]
evaluated at $(X,|X|^\alpha)$.  The first three terms are bounded,
and $\alpha(\alpha-1)\int_{|X|\le C_0}|X|^{\alpha-2}\dd X
=2\alpha C_0^{\alpha-1}$ for $\alpha>1$.  The derivative $m'$ is
bounded, and its only jump is $2\Phi_2(0,0)$ at $X=0$ when $\alpha=1$.
Hence $m''$ is a finite measure of total variation at most
$C\|\Phi\|_{C^2}$, and two integrations by parts give
\begin{equation}
\label{eq:foc-x-kernel}
 |\check m(y)|\le C_{\alpha,C_0}\|\Phi\|_{C^2}\langle y\rangle^{-2},
\end{equation}
where the $C^2$ norm is taken over
$[-C_0,C_0]\times[0,C_0^\alpha]$.

Put $X=\xi/N$ and $\delta_\eta=\eta^2/\Lambda^2$. Then
$1-\delta_\eta=N^\alpha/\Lambda^2$ and
\[
 \rho(X)=\Lambda^{-2}\epsilon_\nu v_x(NX,\eta)
 =\epsilon_\nu\bigl(\delta_\eta-(1-\delta_\eta)(\alpha+1)|X|^\alpha\bigr),
 \qquad 0\le\delta_\eta\le1 .
\]
Choose $\Theta,\psi\in C^\infty(\R)$ with $\Theta=1$ on $[1,\infty)$,
$\Theta=0$ on $(-\infty,\tfrac12]$, $\psi=1$ on $[-2,2]$ and
$\supp\psi\subset[-4,4]$, and put
$\theta(X)=\Theta(\rho(X)/c_1)\psi(X/2)$.  By \eqref{eq:foc-x-size},
$\theta=1$ on the chart slice.  For $\sigma\ge0$ the functions
\begin{equation}\label{msig}
 m_\sigma(X)=\theta(X)\,e^{-\sigma\rho(X)^{1/2}}\rho(X)^{-1/2}
\end{equation}
have the form $\Phi(X,|X|^\alpha)$ with $\rho\ge c_1/2$ on the support
and $\|\Phi\|_{C^2}\le C(1+\sigma)^2e^{-c_2\sigma}$, uniformly in $\delta_\eta$ and $\epsilon_\nu$. The expression \eqref{msig} is evaluated where
$\rho>c_1/2$ and extended by zero elsewhere; this extension
is smooth as a function of $\rho$ across the cutoff boundary.  By \eqref{eq:foc-x-kernel}, the convolution
kernel of $m_\sigma(D_x/N)$ is bounded by
$C(1+\sigma)^2e^{-c_2\sigma}\,\bar K(x)$, where
$\bar K(x)=N\langle Nx\rangle^{-2}$ has bounded mass.  On the chart
slice $V(\xi)^{-1}e^{-tV(\xi)}=\Lambda^{-1}m_{t\Lambda}(\xi/N)$.
Cauchy--Schwarz against the fixed majorant $\bar K$, followed by the
continuous-shift covering in the proof of
Lemma~\ref{lem:weighted-calculus}, therefore gives, for every $h$
with Fourier support in the chart slice and every $t\ge0$,
\begin{equation}
\label{eq:foc-x-uniform}
 \bigl\|w_{N,z_0}\,e^{-tV(D_x)}h\bigr\|_{L^2_x}^2
 \le C\Lambda^{-2}(1+t\Lambda)^4e^{-2c_2t\Lambda}
 \sum_{d\in\mathbb Z}\bar c_d
 \bigl\|w_{N,z_0+dR/N}\,V(D_x)h\bigr\|_{L^2_x}^2 ,
\end{equation}
where $w_{N,z}=w(N(x-z)/R)$.  The coefficients $\bar c_d$ are obtained
by integrating the covering coefficients against $\bar K$.  They are
independent of $N$, $\eta$ and $t$, and $\sum_d\bar c_d\le C$ with $C$
independent of $R$.
This independence is what allows the $\eta$-integration to be
performed before the supremum over centers.

\emph{The two error terms.}  In the variables $x=\xi/N$,
$h=R(\xi-\xi')/N$, the function $\mathcal D_1$ is $N^\alpha$ times an
average of differences $G_\alpha(x-s h/R)-G_\alpha(x)$, $s\in[0,1]$.
The estimate for such differences in the proof of
Lemma~\ref{lem:positive-comm}, with $\beta=\alpha\ge1$, shows that
the localization of $\mathcal D_1$ to $|\xi|\le2N$,
$|\xi-\xi'|\le C_wN/R$ has Wiener norm at most
$CN^\alpha R^{-1}\log(2R)$.  By the algebra property, the
corresponding localization of $(|\xi|^\alpha-|\xi'|^\alpha)^2$ has
Wiener norm at most $CN^{2\alpha}R^{-2}\log^2(2R)$.  Both functions are
independent of $\eta$.  Expanding them by their integrable Fourier
kernels, as in the proof of Lemma~\ref{lem:positive-comm}, bounds the
corresponding forms by these norms times
$(N/R)\sum_dc_d\|w_{N,z_0+dR/N}\,\cdot\,\|_2^2$.  The coefficients
$c_d$ come from $\eta$-independent kernels, so they are the same on
every slice.

For the $\mathcal D_1$ term we apply \eqref{eq:foc-x-uniform} with
$t=0$ and use $N^\alpha\le\Lambda^2$.  For the second term of
\eqref{eq:foc-x-split} we use \eqref{eq:foc-x-sqdiff}, apply the
preceding bound to $e^{-tV}g$, and then apply
\eqref{eq:foc-x-uniform}.  Since
\[
 \int_0^\infty t\,\Lambda^{-2}(1+t\Lambda)^4e^{-2c_2t\Lambda}\dd t
 =C\Lambda^{-4}\le CN^{-2\alpha},
\]
integration in $\eta$ gives
\[
 \epsilon_\nu\bigl\langle[i\omega_-(D),b_{\nu,z_0}]g,g\bigr\rangle
 \ge p_{\nu,N}(f;z_0)
 -CR^{-1}\log(2R)\sum_{d\in\mathbb Z}c'_d\,
 p_{\nu,N}\bigl(f;z_0+dR/N\bigr),
\]
with $\sum_dc'_d\le C$ and $C$ independent of $N$, $\eta$, $z_0$ and
$R$.  No functional calculus for the square root and no smooth symbol
expansion across $\xi=0$ is used.

The passage to translated strips uses
\[
 |q(r)|^2\le C_M\sum_{d\in\mathbb Z}
                 \langle d\rangle^{-M}|w(r-d)|^2
\]
for each Schwartz weight-derivative profile $q$.
It follows from the positivity of $w$ on $[-2,2]$ and the
Schwartz decay of $q$.  Convolution with the block kernels
preserves a summable family of translates.  Consequently all
error bounds hold at each fixed center before time integration.
For $1\le\alpha<2$ we have
$R^{-1}\log(2R)\le C_\alpha R^{-\alpha/2}$, with $C_\alpha$
locally bounded on $[1,2)$. This proves \eqref{eq:foc-positive-linear}
in the range used below.

At $\alpha=2$ we can dispense with the logarithm. In fact,
\[
 \mathcal D_1(\xi,\xi')=\tfrac12(\xi-\xi')^2,\qquad
 \bigl(|\xi|^2-|\xi'|^2\bigr)^2=(\xi-\xi')^2(\xi+\xi')^2 .
\]
In the variables $x=\xi/N$ and $h=R(\xi-\xi')/N$, the two
expressions are $N^2h^2/(2R^2)$ and
$N^4h^2(2x-h/R)^2/R^2$. After the same smooth localization
their Wiener norms are $O(N^2R^{-2})$ and $O(N^4R^{-2})$.
Using \eqref{eq:foc-x-uniform} as above and $\Lambda^2\ge N^2$
gives an error of order $R^{-2}$ on the $x$-charts as well.
This suffices for \eqref{eq:foc-positive-linear} at $\alpha=2$.
\end{proof}

\subsubsection{The smoothing estimate for the minus sign}

For $z_N=J^\tau P_Nu$ and $\tau<s$, geometric summation gives
\begin{equation}
\label{eq:foc-sup-square-sum}
 \sum_{N\ge2}\|z_N\|_{L^\infty_TL^2}^2
 \le C_{s-\tau}\mathcal E^-(T)^2,
\end{equation}
since each summand is bounded by
$CN^{-2(s-\tau)}\mathcal E^-(T)^2$.

\begin{proposition}
\label{prop:hyp-smoothing}
Let $1\le\alpha<2$, let $s>s^-_\alpha$ and
$0<\tau\le s-\tfrac12+\tfrac\alpha4$, and let $u$ be a smooth
solution of \eqref{eq:main} with $\sigma=-1$ on $[0,T]$, $T\le1$,
with $\mathcal E^-(T)$ sufficiently small.  Then
\begin{equation}
\label{eq:NF-proved}
 S^-_\tau(T)^2\lesssim_{\alpha,s,\tau}
 (\mathcal E^-)^2\bigl(1+T+T^{1/2}\mathcal A^-\bigr)
 +T(\mathcal E^-)^4 .
\end{equation}
The constants are independent of higher Sobolev norms and locally
uniform for $\alpha$ in compact subsets of $[1,2)$.
\end{proposition}

\begin{proof}
Write $E=\mathcal E^-(T)$ and $A_T=\mathcal A^-(T)$.  All identities are
first applied to classical solutions with sufficiently high Sobolev
regularity, for which the sums below are finite.

\emph{Step 1. The localized energy identity.}
Let $\chi_{\nu,N}$ be the finite signed chart family of
Lemma~\ref{lem:velocity}: on an $x$-chart $|v_x|\gtrsim N^\alpha$ with a
fixed sign, on a $y$-chart $|v_y|\gtrsim N^{1+\alpha/2}$ with a fixed
sign, and the charts cover $|\zeta|\sim N$.  The cutoffs and operators are those of Lemma~\ref{lem:foc-positive}.  Set $z_N=J^\tau P_Nu$,
$V_{\nu,N}=\Op(|v_\nu|^{1/2}\chi_{\nu,N})$,
$\lambda_x=N$, $\lambda_y=\mu$, and
\begin{equation}
\label{eq:foc-positive-level}
 \mathcal P_{\nu,N}(T)
 =\sup_{z_0\in\R}\frac{\lambda_\nu}R\int_0^T\!\!\int_{\R^2}
 w\Bigl(\frac{\lambda_\nu(z_\nu-z_0)}R\Bigr)^2
 |V_{\nu,N}z_N|^2\dd x\dd y\dd t ,
\end{equation}
with the band-limited profile $w$ of \eqref{eq:profile}.  Pairing the equation for $z_N$ with $A_{\nu,N,z_0}z_N$ and applying
Lemma~\ref{lem:foc-positive} gives the pointwise-in-time inequality
\begin{equation}
\label{eq:foc-diff-final}
 \begin{aligned}
 c\,P_{\nu,N}(t;z_0)
 &\le-\frac{\dd}{\dd t}\bigl\la A_{\nu,N,z_0}z_N,z_N\bigr\ra
 +CR^{-\alpha/2}\sum_{d\in\mathbb Z}c_d\,
 P_{\nu,N}\bigl(t;z_0+dR/\lambda_\nu\bigr)\\
 &\quad+\bigl|\mathcal R_{\nu,N}(t;z_0)\bigr|
 +\bigl|\mathcal B_{\nu,N}(t;z_0)\bigr| ,
 \end{aligned}
\end{equation}
where $P_{\nu,N}(t;z_0)=p_{\nu,N}(z_N(t);z_0)$ with
$p_{\nu,N}$ defined in Lemma~\ref{lem:foc-positive},
$\mathcal R_{\nu,N}$ is the transverse commutator in
\eqref{eq:foc-Rdef} with the factor from differentiating the
quadratic form included, $\mathcal B_{\nu,N}$ collects the transport,
balanced, tangential and high--high contributions, and $\sum_dc_d\le C$.

\emph{Step 2. The transport term.}
Suppress the chart index and put
\[
 B_N=J^\tau P_N,\quad Q_N=\chi_{\nu,N}(D)B_N,\quad
 g=Q_Nu,\quad v=P_{\ll N}u,\quad h=u-v .
\]
Take the low cutoff small enough that $Q_N(v^2)=0$. The nonlinear
term paired with the weighted block is given exactly by
\begin{equation}\label{eq:focus-paraproduct}
 Q_N(uu_x)=v\partial_xg+[Q_N,v]\partial_xh
             +Q_N(v_xh)+\tfrac12 Q_N\partial_x(h^2).
\end{equation}
In the second and third terms the input $h$ may be restricted to a
fixed enlargement of the $N$-annulus by support considerations.

Integration by parts in $\langle b_{\nu,z_0}v\partial_xg,g\rangle$
gives terms with $v_x$ and, on an $x$-chart, with
$v\partial_xb_{\nu,z_0}$.
The former is bounded by
$C\|\nabla u(t)\|_\infty\|z_N(t)\|_2^2$.
For the latter we only need $s\ge1/2$. Bernstein's inequality
and Cauchy--Schwarz in the dyadic variable give
\begin{equation}
\label{eq:foc-low-sup}
\begin{aligned}
 \|v(t)\|_\infty
 &\lesssim \sum_{M\ll N} M\|P_Mu(t)\|_2\\
 &\le \Big(\sum_{M\ll N}M\Big)^{1/2}
       \Big(\sum_{M\ll N}M\|P_Mu(t)\|_2^2\Big)^{1/2}
 \lesssim N^{1/2}E .
\end{aligned}
\end{equation}
On each $\eta$-slice use \eqref{eq:foc-x-uniform} at semigroup
parameter zero. Since $\Lambda^{-2}\le N^{-\alpha}$ and the
covering coefficients are independent of $\eta$, integration in
$\eta$ gives
\[
 \left|\int_{\R^2}v\,\partial_xb_{\nu,z_0}|g|^2\right|
 \lesssim EN^{1/2-\alpha}\sum_dc_d\,
          P_{\nu,N}(t;z_0+dR/N).
\]
Here $N^{1/2-\alpha}\le1$ for the entire range $1\le\alpha<2$. On a $y$-chart the derivative of the
weight in $x$ vanishes. We retain the displayed term until Step~4.

\emph{Step 3. The commutator and the remaining products.}
Write $\chi=\chi_{\nu,N}(D)$. We split
\[
 [Q_N,v]\partial_xh
 =\chi[B_N,v]\partial_xh+[\chi,v]\partial_xz_N .
\]
The kernel of $B_N$ has first absolute moment $O(N^{\tau-1})$
by rescaling. Thus the first term and $Q_N(v_xh)$ together cost
at most $C\|\nabla u\|_\infty N^\tau\|\wt P_Nu\|_2$ in $L^2$.
For the second term expand the symbol difference along the
segment from $\zeta$ to $\zeta+\theta$. Its longitudinal part
has the same bound, since $N\|\partial_\xi\chi_{\nu,N}\|_A\lesssim1$.
The transverse part is \eqref{eq:foc-comm-symbol}. Apply
Proposition~\ref{prop:foc-direct-commutator} with $h_N=z_N$ and
test operator given by multiplication by the bounded weight after
the chart cutoff, up to a constant factor. We obtain
\[
 \sum_{N,\nu}\sup_{z_0}\int_0^T|\mathcal R_{\nu,N}(t;z_0)|\dd t
 \lesssim \sqrt T\,A_TE^2 .
\]
At $\tau=s-\tfrac12+\tfrac\alpha4$ the exponent
$2\tau+1-\alpha/2$ is exactly $2s$. The sum is bounded at each
time by the $H^s$ energy, as in \eqref{eq:foc-direct-summed}.

In the last term of \eqref{eq:focus-paraproduct} both input
frequencies are at least a fixed multiple of $N$. For output
frequency $N$ they are comparable, say $M\sim M'\gtrsim N$.
For $M,M'\ge2$ place one input in $L^\infty$ at cost
$CM^{-1}\|\nabla u(t)\|_\infty$. With
$Z_M=M^\tau\|\wt P_Mu(t)\|_2$, the resulting bound in $L^2$ is
\[
 C\|\nabla u(t)\|_\infty
 \sum_{M\gtrsim N}(N/M)^{\tau+1} Z_M .
\]
Since $\tau+1>0$, the geometric kernel is summable. Pairing with
the weighted block and using $\|Z\|_{\ell^2}\lesssim E$ gives
$C\|\nabla u(t)\|_\infty E^2$ after summation. The finitely many
interactions involving the unit block cost $CE^3$ by Bernstein.
Together with Step~2 this yields
\[
 \sum_{N,\nu}\sup_{z_0}\int_0^T|\mathcal B_{\nu,N}(t;z_0)|\dd t
 \lesssim\sqrt T\,A_TE^2+TE^3
       +E\sum_{N,\nu}\mathcal P_{\nu,N}(T).
\]

\emph{Step 4. Absorption after time integration.}  Integrate
\eqref{eq:foc-diff-final} over $[0,T]$, take the supremum over $z_0$ on
both sides, and only then absorb.  The boundary term contributes
$C(1+T)\|z_N\|^2_{L^\infty_TL^2}$; the translated term becomes
$CR^{-\alpha/2}\mathcal P_{\nu,N}(T)$ by taking
the supremum after integration, as in \S\ref{subsec:weights}.
It is absorbed once $R$ is large,
the forms being finite for smooth approximations.  The additional
$CE\sum_{N,\nu}\mathcal P_{\nu,N}$ from Step~3 is absorbed by
the smallness assumption on $E$.  Summing over $N$ and the finitely
many charts and using \eqref{eq:foc-sup-square-sum} gives
\[
 \sum_{N,\nu}\mathcal P_{\nu,N}(T)
 \lesssim E^2(1+T)+T^{1/2}A_TE^2+TE^3 .
\]
Finally Lemma~\ref{lem:local-mean}, with scale $N/R$ on $x$-charts and
$\mu/R$ on $y$-charts and with the profile $q=w^2$, controls the
sum defining $S^-_\tau(T)^2$, which runs over $N\ge2$; the low block is
treated directly in the product and linear estimates.  Bounding
$TE^3\le\tfrac12(TE^2+TE^4)$ gives
\eqref{eq:NF-proved}.

All constants depend on fixed cutoff bounds and the displayed
regularity gaps, and are independent of higher Sobolev norms.  This proves the proposition for $1\le\alpha<2$.
\end{proof}

\section{Products and the a priori estimates}
\label{sec:closure}

\subsection{The differentiated product}

We now return to the product that occurs in Duhamel's formula.
When the two frequencies are far apart, the high frequency
determines the output annulus and the direction of smoothing.
When they are comparable, the output may be much smaller. We keep
the derivative on the output in that case, since the ratio of
the output frequency to the input frequency is summable.

\begin{proposition}
\label{prop:ell-product}
Let $\sigma=+1$, with the quantities of \eqref{eq:ell-norms}, and let
$0<\tau\le \ell$ and $\gamma\ge0$ satisfy $\gamma+\dal<\tau$; then for
every smooth $u$ on $[0,T]$ with $T\le1$,
\begin{equation}
\label{eq:ell-product}
 \bigl\|\la\varrho_\alpha(D)\ra^\gamma\partial_x(u^2)\bigr\|_{L^2_TL^2}
 \lesssim\mathcal M^+(T)\,S^+_\tau(T)
 +\mathcal E^+(T)\,\mathcal A^+(T).
\end{equation}
\end{proposition}

\begin{proof}
Decompose $\partial_x(u^2)$ into low--high and balanced interactions.
For the low--high part write $u_H=P_H^\rho u$ and
$v_H=P_{\ll H}^\rho u$.  The low cutoff has a uniformly integrable
kernel, so $\|v_H\|_{L^2_xL^\infty_{y,T}}\lesssim\mathcal M^+$.  Let
$s_H$ denote the $H$th norm in the sum defining $S^+_\tau$ in
\eqref{eq:ell-norms}.  By the rescaled inverse of
Lemma~\ref{lem:weighted-ellipticity} and the smooth annular factor,
\[
 \|u_H\|_{L^\infty_xL^2_{y,T}}\lesssim H^{-\tau-1/2}s_H
 \qquad(H\ge2).
\]
The Fourier support of $v_Hu_H$ stays in an enlarged annulus, so by
Plancherel the derivative and the weight may be placed on the output,
at cost $H^{\gamma+1/\alpha}$.  Mixed H\"older in
$L^2_xL^\infty_{y,T}\cdot L^\infty_xL^2_{y,T}$ then bounds the result in
$L^2_TL^2$ by $CH^{\gamma+\dal-\tau}\mathcal M^+s_H$, and square
summation in $H$ follows by finite overlap.

For the balanced part, consider comparable input scales $M\sim M'$ and
an output scale $K\lesssim M$, and put $y_M=M^\ell\|P^\rho_Mu(t)\|_2$ and
$A(t)=\sum_{M'}(M')^{1/\alpha}\|P^\rho_{M'}u(t)\|_\infty$.  The output
costs $K^{\gamma+1/\alpha}$, while the two inputs contribute
$M^{-\ell}y_M$ and $O(M^{-1/\alpha}A(t))$; hence the $K$th output, after
differentiation and weighting, has $L^2$ norm at most
\[
 C A(t)\sum_{M\gtrsim K}
       (K/M)^{\gamma+1/\alpha}M^{\gamma-\ell}y_M .
\]
The same bound covers bounded frequencies.  Since $\gamma\le \ell$, the
dyadic Young inequality gives the bound $CA(t)\mathcal E^+$ in
$\ell^2_K$, and $\|A\|_{L^2_T}\lesssim\mathcal A^+$ by the annular
multiplier bounds and Minkowski's inequality.  This proves
\eqref{eq:ell-product}.
\end{proof}

\begin{proposition}
\label{prop:hyp-product}
Let $1\le\alpha<2$, and let $0<\tau\le s$ and $\gamma\ge0$
satisfy $\gamma+\nal<\tau$; then for every smooth $u$ on $[0,T]$ with
$T\le1$,
\begin{equation}
\label{eq:hyp-product}
 \|J^\gamma(uu_x)\|_{L^2_TL^2}
 \lesssim\mathcal M^-(T)\,S^-_\tau(T)
 +\mathcal E^-(T)\,\mathcal A^-(T).
\end{equation}
\end{proposition}

\begin{proof}
Let $s_{N,\nu}$ denote the norm of the $(N,\nu)$ summand in
\eqref{eq:hyp-norms}, so that $S^-_\tau(T)^2=\sum_{N\ge2,\nu}s_{N,\nu}^2$.
We first show that, for $N\ge2$,
\[
 \|\chi_{\nu,N}^2(D)P_Nu\|_{L^\infty_{z_\nu}L^2_{z_\nu^\perp,T}}
 \lesssim N^{-\tau-\alpha/2}s_{N,\nu}.
\]
On a $y$-chart the inverse factor $|v_y|^{-1/2}$, multiplied by a
cutoff, has Wiener norm $O((N\mu)^{-1/2})=O(N^{-\alpha/2})$ by
rescaling, since $\alpha\le2$.  On an $x$-chart we use the symbol $m_0$
of \eqref{msig}: on the support in question
$V^{-1}=\Lambda^{-1}m_0(\xi/N)$ with $V=|v_x|^{1/2}$, so that by
\eqref{eq:foc-x-kernel} the inverse kernel in $x$ is bounded in
absolute value, at every $\eta$, by
\[
 C N^{-\alpha/2} N\langle Nx\rangle^{-2}.
\]
Plancherel in $y$ and Minkowski's inequality in $L^2_{\eta,t}$
therefore bound the inverse on $L^\infty_xL^2_{y,T}$ by
$CN^{-\alpha/2}$.  In either case the remaining factor
$\chi_{\nu,N}(\zeta)\la\zeta\ra^{-\tau}$, with an enlarged isotropic
cutoff, has Wiener norm $O(N^{-\tau})$ by the construction in the proof
of Lemma~\ref{lem:foc-positive}.

Write $uu_x=\tfrac12\partial_x(u^2)$.  In a low--high product we insert
$\sum_\nu\chi_{\nu,N}^2=1$ on the high input.  Mixed H\"older is
applied in $L^2_xL^\infty_{y,T}\cdot L^\infty_xL^2_{y,T}$ on an
$x$-chart and with $x$ and $y$ interchanged on a $y$-chart, which is
why $\mathcal M^-$ contains both mixed components.  By the bound just
proved, the contribution in $L^2_TL^2$, after $J^\gamma\partial_x$ is
placed on the output, is at most
$CN^{\gamma+\nal-\tau}\mathcal M^-s_{N,\nu}$; since
$\gamma+\nal<\tau$, these contributions are summed using the finite
overlap of the enlarged annuli and the finiteness of the chart family.

For comparable high inputs $M\sim M'\ge2$ and an output scale
$K\lesssim M$ we use $\|P_{M'}u\|_\infty\lesssim M^{-1}\|\nabla u\|_\infty$.
With $y_M=M^s\|P_Mu(t)\|_2$, the weighted output has $L^2$ norm at most
\[
 C\|\nabla u(t)\|_\infty\sum_{M\gtrsim K}
 (K/M)^{\gamma+1} M^{\gamma-s}y_M ,
\]
and since $\gamma\le s$ we may sum in $\ell^2_K$ and then in $L^2_T$.
For the finitely many pairs of bounded input frequencies we use
$uu_x$ directly, placing the differentiated low block in $L^\infty$, at
cost $C\|\nabla u\|_\infty$, and the other factor in $L^2$.  This gives
the bound $C\mathcal E^-\mathcal A^-$ and completes the proof.
\end{proof}

\subsection{The anisotropic energy}

We now need the energy at the full index $\ell$. The correction
from Section~\ref{sec:smoothing} still cancels the transverse
term when the weight is constant. We keep the individual
frequency factors until the last summation.

\begin{proposition}
\label{prop:ell-energy}
Let $1\le\alpha<4/3$ and $\ell>d_\alpha/2$.  Then for every smooth solution
of \eqref{eq:main} with $\sigma=+1$ on $[0,T]$ with $T\le1$ and
$\mathcal E^+(T)$ sufficiently small,
\[
 \|u\|_{L^\infty_TE^\ell_\alpha}^2
 \lesssim\|u_0\|_{E^\ell_\alpha}^2
 +T^{1/2}\mathcal A^+(T)\,\mathcal E^+(T)^2
 +T\,\mathcal E^+(T)^4 .
\]
\end{proposition}

\begin{proof}
For $H\ge2$ set
\[
 F_H(u)=H^{2\ell}\|P_H^\rho u\|_2^2
 -H^{2\ell-1}\int
 \Pi_H(P_{\ll H}^\rho u,P_{\sim H}^\rho u)P_H^\rho u.
\]
For the low block take $F_1=\|P_1^\rho u\|_2^2$.
Since $\ell>d_\alpha/2$, anisotropic Bernstein and Cauchy--Schwarz show
that the sum of the cubic corrections is $O(\|u\|_{E^\ell_\alpha}^3)$;
hence $\sum_HF_H$ is coercive for small data.  This is the
unweighted case $b\equiv1$ of the calculation carried out in
Lemma~\ref{lem:localized-cancellation}: the exact projection identity
\eqref{eq:comm-exact}, the expansion \eqref{eq:LP-Taylor} with the sign
of $e_{3,H}$ fixed by \eqref{eq:e3}, and the trilinear identity
\eqref{eq:trilinear-master} with $T'\equiv0$ together show that
differentiating $F_H$ cancels the derivative-losing low--high
term \eqref{eq:bad-sm} exactly, leaving only the four $b$-weighted
residuals of \eqref{eq:cancellation-computation}, all admissible by
\eqref{eq:residual-count}, the terms containing $\partial_xP^\rho_{\ll H}u$,
and the balanced and high--high terms.  For every $\alpha\ge1$ the
dyadic $\ell^1$ definition of $\mathcal A^+$ allows \eqref{eq:T3-total}
to be used with $\tau=\ell$ and with the weight replaced by $1$, giving
$CT^{1/2}\mathcal A^+(\mathcal E^+)^2$ at $\alpha=1$ as well as for
$\alpha>1$, without a logarithmic loss.

The square-summation proof of \eqref{eq:quartic-total} applies also
with $\tau=\ell$ and $b=1$, including $\alpha=1$.  Put
\[
 a_H=H^\ell\|P^\rho_Hu\|_2,
 \qquad
 d_H=H^\ell\|P^\rho_H(u^2)\|_2 ,
\]
so that $\|a\|_{\ell^2}\le\mathcal E^+$ and, by the algebra property of
$E^\ell_\alpha$, $\|d\|_{\ell^2}\lesssim(\mathcal E^+)^2$.  The two
quartic configurations in which the nonlinearity falls on a high input
are bounded, by \eqref{eq:Pi-bounds} and the second inequality in
\eqref{eq:aniso-bernstein}, by
\[
 \mathcal E^+\sum_HH^{\frac1\alpha-1}d_Ha_H
 \le\mathcal E^+\|d\|_{\ell^2}\|a\|_{\ell^2}
 \lesssim(\mathcal E^+)^4 ,
\]
using $H^{1/\alpha-1}\le1$ for $\alpha\ge1$ and Cauchy--Schwarz in $H$;
the configuration in which the nonlinearity falls on the low input is
bounded by $(\mathcal E^+)^2\sum_Ha_{\sim H}a_H\lesssim(\mathcal E^+)^4$
in the same way.  Integrating in time gives $T(\mathcal E^+)^4$.  No
weight-derivative term occurs, the weight being $1$.  For the low block,
$\|P_1^\rho(u\partial_xu)\|_2\le C\|u\|_2\|\partial_xu\|_\infty$.
After pairing with $P_1^\rho u$, the time integral is at most
$C\sqrt T\,(\mathcal E^+)^2\mathcal A^+$.
Adding it and summing in $H$ proves the assertion.
\end{proof}

\subsection{Combining the estimates}

We collect the bounds for the gradient, the maximal norm and
local smoothing. The choice of $\tau$ is different for the two
signs because the change of direction costs derivatives only in
the focusing case.

\begin{proposition}
\label{prop:coupled}
In the defocusing case assume $1\le\alpha<4/3$ and
$\ell>\ell_\alpha^+$; in the focusing case assume $s>s^-_\alpha$.
In the defocusing case choose $\eps_0>0$ with
$\ell_\alpha^++4\eps_0<\ell$ and $\mathsf K_\alpha+\eps_0<\ell_\alpha^+$, and
put $\tau=\ell-\eps_0$.  In the focusing case put
\begin{equation}
\label{eq:eps0-focusing}
 \tau=s-\tfrac12+\tfrac\alpha4,
\end{equation}
the largest value allowed in
Proposition~\ref{prop:foc-direct-commutator}. Choose
$0<\eps<(s-s^-_\alpha)/2$. For $\gamma=1/2+\eps$ we then have
\[
 \tau-(\gamma+\nal)=s-s^-_\alpha-\eps>0,\qquad
 s-\tau=(2-\alpha)/4>0.
\]
With these choices every smooth
solution on $[0,T]$ with $T\le1$, with the corresponding energy $\mathcal E^\pm(T)$ sufficiently
small, satisfies, with the superscript $\pm$ chosen according to the sign,
\begin{equation}
\label{eq:coupled}
\begin{aligned}
 \mathcal A^\pm&\lesssim\mathcal E^\pm+\mathcal M^\pm S^\pm_\tau
 +\mathcal E^\pm\mathcal A^\pm,\\
 \mathcal M^\pm&\lesssim\mathcal E^\pm
 +T^{1/2}\bigl(\mathcal E^\pm\mathcal A^\pm
                  +\mathcal M^\pm S^\pm_\tau\bigr),\\
 (S^+_\tau)^2&\lesssim(\mathcal E^+)^2
 \bigl(1+T+T^{1/2}\mathcal A^+\bigr)+T(\mathcal E^+)^3
 +T(\mathcal E^+)^4,\\
 (S^-_\tau)^2&\lesssim(\mathcal E^-)^2
 \bigl(1+T+T^{1/2}\mathcal A^-\bigr)+T(\mathcal E^-)^4 .
\end{aligned}
\end{equation}
\end{proposition}

\begin{proof}
For the first line in the defocusing case use \eqref{eq:refined-ell-opt}
with $\eps=\eps_0$ and $F=-u\partial_xu$; its forcing exponent is
$\ell_\alpha^+-\dal+2\eps_0$, and
Proposition~\ref{prop:ell-product} applies with
$\gamma=\ell_\alpha^+-\dal+2\eps_0$ because
$\gamma+\dal=\ell_\alpha^++2\eps_0<\tau$.  For the second, use
\eqref{eq:def-max-retarded} and sum in $H$. The homogeneous terms
sum to at most $C\mathcal E^+$ since $\ell>\kappa_\alpha$.
For the forcing terms, Cauchy--Schwarz and
$\sum_H H^{-2\eps_0}<\infty$ give
\[
 \sum_H H^{\kappa_\alpha}\|P_H^\rho F\|_{L^1_TL^2}
 \lesssim_{\eps_0}T^{1/2}
 \|F\|_{L^2_TE^{\kappa_\alpha+\eps_0}_\alpha}.
\]
The same product estimate then applies at
$\gamma=\kappa_\alpha+\eps_0$, admissible because
$\gamma+\dal=\mathsf K_\alpha+\eps_0<\ell_\alpha^+<\tau$ by
\eqref{eq:binding-ell}.  The third line is the proved estimate
of Proposition~\ref{prop:ell-smoothing}.
For the minus sign, the homogeneous term of \eqref{eq:refined-hyp-opt}
is controlled since $(3-\alpha)/2+\eps<\tau<s$.
The same choice bounds the initial term in the maximal estimate,
since $1/2+\eps\le(3-\alpha)/2+\eps$.
For both the forcing term and Proposition~\ref{prop:hyp-max}
we use Proposition~\ref{prop:hyp-product} with
$\gamma=\tfrac12+\eps$, so $\gamma+\nal=(3-\alpha)/2+\eps<\tau$.
The fourth line is Proposition~\ref{prop:hyp-smoothing} with the
value of $\tau$ in \eqref{eq:eps0-focusing}.
\end{proof}

\section{Proof of Theorem~\ref{thm:main}}
\label{sec:proofs}

We first obtain a uniform time of existence for small smooth data.
Scaling then gives a common interval for all smooth approximations
of a fixed datum. The $L^2$ estimate for differences identifies the
limit, and a frequency envelope gives convergence in the data norm.

\subsection{The estimate for small data}
\label{subsec:small-data-proof}

\begin{proposition}
\label{prop:smalldata}
There is $\eps_1>0$, depending only on $\alpha$ and on the chosen
regularity gaps, such that if $\|u_0\|_{E^\ell_\alpha}\le\eps_1$,
respectively $\|u_0\|_{H^s}\le\eps_1$, then every classical solution
on $[0,T]$, $T\le1$, satisfies
$\mathcal E^\pm(T)+\mathcal A^\pm(T)+\mathcal M^\pm(T)
+S^\pm_\tau(T)\lesssim\eps_1$.
\end{proposition}

\begin{proof}
Let $e_0$ denote the norm of the datum and set
\[
 X(T)=\mathcal E^\pm(T)+\mathcal A^\pm(T)+\mathcal M^\pm(T)
      +S^\pm_\tau(T).
\]
Proposition~\ref{prop:coupled} and the appropriate energy estimate,
Proposition~\ref{prop:ell-energy} or \eqref{eq:energy-exp}, imply for
$T\le1$ and $X(T)\le\eta_0$, where $\eta_0>0$ is fixed sufficiently small,
\begin{equation}
\label{eq:small-bootstrap}
 X(T)\le C_0e_0+C_1\bigl(X(T)^{3/2}+X(T)^2+X(T)^{5/2}\bigr).
\end{equation}
Indeed, the first two lines of \eqref{eq:coupled} control
$\mathcal A^\pm+\mathcal M^\pm$ by
$C(\mathcal E^\pm+X^2)$; taking square roots in its last two lines
controls $S^\pm_\tau$ by $C(\mathcal E^\pm+X^{3/2}+X^{5/2})$.
The defocusing modified energy gives
$\mathcal E^+\le C(e_0+X^{3/2}+X^2)$, while in the focusing case
\eqref{eq:energy-exp} gives
$\mathcal E^-\le e_0e^{CX}\le e_0(1+2CX)$ for small $X$.
At $T=0$ the spacetime $L^2$ quantities vanish, and the static maximal
norms are bounded by $Ce_0$ by Bernstein's inequality on blocks, since
$\ell>1/4$, respectively $s>1/2$; enlarging $C_0$ if necessary, we may
therefore assume that $X(0)\le C_0e_0$.  Choose $\eps_1>0$ with
$4C_0\eps_1\le\eta_0$ and
\[
 C_1\bigl(X^{1/2}+X+X^{3/2}\bigr)\le\tfrac12
 \qquad\text{for }0\le X\le4C_0\eps_1 .
\]
If $e_0\le\eps_1$ and $X(T)\le4C_0e_0$, then \eqref{eq:small-bootstrap}
gives $X(T)\le C_0e_0+\tfrac12X(T)$, that is $X(T)\le2C_0e_0$.  For
classical solutions with sufficiently high Sobolev regularity, $X$ is
continuous in $T$.  Indeed, the increments of the maximal norms in the
upper time limit are bounded in absolute value by the time integral of
the corresponding spatial mixed norm of $u_t$, which is finite by high
Sobolev regularity and Bernstein's inequality, and high Sobolev bounds
give uniformly summable tails for the spacetime block norms, in
particular for the series defining $\mathcal A^+(T)$, on each compact
interval of smooth existence.  Continuity in $T$ therefore closes the
bootstrap for $T\le1$ throughout that interval.
\end{proof}

The continuation argument in Section~\ref{subsec:construction-proof}
will extend the smooth solution to $T=1$.

\subsection{Large-data reduction and lifespan}
\label{subsec:large-data-proof}

Equation \eqref{eq:main} is invariant, for either sign, under
\begin{equation}
\label{eq:scaling}
 u\longmapsto u_\lambda(x,y,t)
 =\lambda^{\alpha}u\bigl(\lambda x,\lambda^{\alpha/2}y,
 \lambda^{\alpha+1}t\bigr),
 \qquad\lambda>0,
\end{equation}
and the homogeneous norms scale as
\begin{equation}
\label{eq:hom-scaling}
 \|u_\lambda(0)\|_{\dot E^\ell_\alpha}
 =\lambda^{\alpha \ell+\frac{3\alpha}4-\frac12}\|u_0\|_{\dot E^\ell_\alpha},
 \qquad
 \ell_c=\frac1{2\alpha}-\frac34<0 .
\end{equation}
For the inhomogeneous norms, which are the ones appearing in the
theorems, the low-frequency term must be retained.  For $0<\lambda\le1$,
\begin{align}
\label{eq:inhom-aniso}
 \|u_\lambda(0)\|_{E^\ell_\alpha}
 &\lesssim\lambda^{\frac{3\alpha}4-\frac12}\|u_0\|_{L^2}
 +\lambda^{\alpha \ell+\frac{3\alpha}4-\frac12}\|u_0\|_{\dot E^\ell_\alpha},\\
\label{eq:inhom-iso}
 \|u_\lambda(0)\|_{H^s}
 &\lesssim\lambda^{\frac{3\alpha}4-\frac12}\|u_0\|_{L^2}
 +\lambda^{\frac{3\alpha}4-\frac12+\frac{\alpha s}2}\|u_0\|_{\dot H^s},
\end{align}
the second because $\lambda^2\xi^2+\lambda^\alpha\eta^2
\le\lambda^\alpha(\xi^2+\eta^2)$ for $\lambda\le1$ and $\alpha\le2$.
Since $\ell,s>0$, the first exponent in \eqref{eq:inhom-aniso} and in
\eqref{eq:inhom-iso} is the smaller one.  It governs the large-data
reduction and determines the lifespan in Theorem~\ref{thm:main}.

For smooth data of norm at most $R$, both estimates give the
bound $C\lambda^{(3\alpha-2)/4}R$ in the respective data space.
We therefore choose
\begin{equation}
\label{eq:lambda-choice}
 \lambda=c_{\alpha,\varsigma}(1+R)^{-\frac4{3\alpha-2}},
\end{equation}
with $c_{\alpha,\varsigma}$ sufficiently small that the scaled
datum belongs to the ball of Proposition~\ref{prop:smalldata}.
The construction below gives the scaled solution on $[0,1]$, and undoing
\eqref{eq:scaling} gives existence for the original datum on $[0,T]$
with
\begin{equation}
\label{eq:lifespan}
 T_R\ge c_{\alpha,\varsigma}
 (1+R)^{-\frac{4(\alpha+1)}{3\alpha-2}},
\end{equation}
as claimed. At $\alpha=1$ the exponent is $8$.

\subsection{Construction and passage to the limit}
\label{subsec:construction-proof}

We work in the scaled variables of \eqref{eq:lambda-choice}, in which
the data are small.  Let $u_{0,n}=P_{\le n}u_0$, where the truncations
are smooth cutoffs with symbols of modulus at most one.  We recall how
the corresponding classical solutions $u_n$ are constructed.  Let $Q_L$ be the orthogonal projection onto
$\{|\zeta|\le L\}$, and solve the projected equation, with datum
$Q_Lu_{0,n}$ and nonlinearity $Q_L(u_L\partial_xu_L)$, on the range of
$Q_L$; for fixed $L$ this is a locally Lipschitz ODE in $L^2$ by
Bernstein's inequality.  Since $Q_L$ is self-adjoint and commutes with
$J^m$, the energy inequality \eqref{eq:energy-basic} holds uniformly in
$L$.  For a fixed integer $m_0\ge4$, Sobolev embedding then gives a
common interval of existence depending only on
$\|u_{0,n}\|_{H^{m_0}}$, on which the same estimate propagates every
higher Sobolev norm.  In the full equation the truncation error
satisfies
\[
 \|(1-Q_L)(u_L\partial_xu_L)\|_2
 \lesssim L^{-1}\|u_L\|_{H^{m_0}}^2 .
\]
For two projections, the $L^2$ difference estimate below acquires only
the sum of these error norms in the differential inequality for the
norm, so Gronwall's inequality and the convergence of the initial
projections give convergence in $C_TL^2$ and, by interpolation, in
every finite Sobolev norm.  This constructs $u_n$, which can be
restarted as long as its $H^{m_0}$ norm remains bounded.  The
small-data bounds above apply to $u_n$ on its interval of smooth
existence, uniformly in $n$.  The high-regularity energy inequality has
coefficient $\|\nabla u_n\|_\infty$.  In the
defocusing case, block multiplier bounds and the dyadic $\ell^1$
definition of $\mathcal A^+$ give
\[
 \|\nabla u_n\|_{L^2_TL^\infty}
 \lesssim\sum_H
 \|\la\varrho_\alpha(D)\ra^{1/\alpha}P_H^\rho u_n
 \|_{L^2_TL^\infty}
 =\mathcal A^+(T);
\]
in the focusing case this is the definition of $\mathcal A^-(T)$.
Thus Cauchy--Schwarz continues every $u_n$ to the common interval
$[0,T]$.  For $w_{n,m}=u_n-u_m$,
\[
 \partial_tw_{n,m}-\sigma D_x^\alpha\partial_xw_{n,m}
 +\partial_x\partial_y^2w_{n,m}
 =-\bigl(u_n\partial_xw_{n,m}+w_{n,m}\partial_xu_m\bigr),
\]
and the $L^2$ energy estimate gives
\begin{equation}
\label{eq:difference}
 \|w_{n,m}(t)\|_{L^2}\le\|u_{0,n}-u_{0,m}\|_{L^2}
 \exp\Bigl(C\int_0^t\bigl(\|\partial_xu_n(t')\|_{L^\infty}
 +\|\partial_xu_m(t')\|_{L^\infty}\bigr)\dd t'\Bigr),
\end{equation}
whose exponent is finite by Cauchy--Schwarz in time and the uniform
bound on $\mathcal A^\pm$.  Hence $(u_n)$ is Cauchy in $C([0,T];L^2)$.
Interpolation with the uniform energy bound produces a limit $u\in C([0,T];E^{\ell'}_\alpha)$ for every
$\ell'<\ell$, respectively $C([0,T];H^{s'})$ for every $s'<s$, which solves
\eqref{eq:main} distributionally. Indeed,
$u_n^2\to u^2$ in $C_TL^1$ by the $C_TL^2$ convergence.

For the minus sign, the bounds on $\nabla u_n$ give a uniform
$L^2$ bound on every bounded spacetime cylinder. Thus the
distributional limit $\nabla u$ belongs to $L^2_{\rm loc}$.
Let $\phi_\varepsilon$ be a nonnegative smooth spatial approximate identity
of mass one. For fixed $\varepsilon$, the $C_TL^2$ convergence implies
$\phi_\varepsilon*\nabla u_n\to\phi_\varepsilon*\nabla u$ in $C_TL^\infty$.
Consequently
\[
 \|\phi_\varepsilon*\nabla u\|_{L^2_TL^\infty}
 \le\liminf_n\|\nabla u_n\|_{L^2_TL^\infty}.
\]
Spatial Lebesgue differentiation and Fatou's lemma give the same
bound for $\nabla u$. For the plus sign, each fixed weighted
block converges in $C_TL^\infty$ by Bernstein's inequality. Fatou's
lemma for the dyadic sum gives \eqref{eq:def-class} at the level of
the spacetime norm. The full time continuity follows below.

\subsection{Uniqueness in the solution classes}
\label{subsec:uniqueness-proof}

Let $u,v$ solve
\eqref{eq:main} on $[0,T]$ with the same initial datum, in
\eqref{eq:foc-class} or \eqref{eq:def-class}, respectively.  Set $w=u-v$.
Both classes give $\nabla u,\nabla v\in L^2_TL^\infty$, by
Remark~\ref{rem:def-class} for the plus sign. In dimension two,
averaging on a ball of radius $\varepsilon$ gives
\[
 \|f\|_\infty\lesssim \varepsilon^{-1}\|f\|_2+\varepsilon\|\nabla f\|_\infty .
\]
Optimizing in $\varepsilon$ gives
$\|f\|_\infty^2\lesssim\|f\|_2\|\nabla f\|_\infty$.
Hence $u,v\in L^4_TL^\infty\cap L^1_TW^{1,\infty}$ and
$w\in C_TL^2$, including the range $1/2<s\le1$.
Distributionally,
\[
 w_t-\sigma D_x^\alpha w_x+w_{xyy}
  =-u w_x-w v_x.
\]
Spatial Friedrichs regularization justifies pairing
this identity with $w$: after applying a smooth mollifier $J_\epsilon$,
the commutator $[J_\epsilon,u]w_x$ is bounded in $L^2$ by
$C\|\nabla u\|_\infty\|w\|_2$, uniformly in $\epsilon$, while the
linear dispersive operator is skew-adjoint and commutes with
$J_\epsilon$.  Integrate the regularized identity in time and then let
$\epsilon\downarrow0$; the commutator converges to zero in $L^1_TL^2$
by approximation and the uniform bound.  Thus
\[
 \|w(t)\|_2\le \|w(0)\|_2
 \exp\!\left(C\int_0^t
  (\|\partial_xu(t')\|_\infty
   +\|\partial_xv(t')\|_\infty)\dd t' \right)=0.
\]

\subsection{Energy estimates for individual frequencies}

To prove continuity in the data norm, we need uniform control of
the high frequencies of the approximating solutions. The energy
bound controls the sum of their squares, but by itself says
nothing about how far out the sum is concentrated. We will
propagate a slowly varying majorant of the initial block norms.

For either dyadic scale write $K$ for $H$ or $N$, $q$ for $\ell$ or $s$,
and set $a_K=K^q\|P_Ku_0\|_2$.  For a small fixed $\delta>0$ define
\begin{equation}
\label{eq:frequency-envelope}
 c_K=\left(\sum_L2^{-2\delta|\log_2(K/L)|}a_L^2\right)^{1/2}.
\end{equation}
Then $a_K\le c_K$, $c_K/c_L\le2^{\delta|\log_2(K/L)|}$, and
$\sum_Kc_K^2\lesssim_\delta\sum_Ka_K^2$.  If $u_0\ne0$ then $c_K>0$ for
every $K$, directly from \eqref{eq:frequency-envelope}; the case
$u_0=0$ is trivial and is excluded from now on, so that $c_K^{-1}$ is
always defined.  Choose $\delta$ smaller than all strict dyadic
summability margins used in Sections~\ref{sec:smoothing} and
\ref{sec:closure}.

The frequency-envelope argument uses the energy blocks.  Set
\begin{equation}
\label{eq:block-quantities}
 y_K(t)=K^q\|P_Ku(t)\|_2 ,
 \qquad
 Y_K=\sup_{t\in[0,T]}y_K(t),
\end{equation}
where $P_K$ is $P^\rho_H$ in the defocusing case and $P_N$ in the
focusing case.  The supremum in time is taken after the time
integration.

\begin{proposition}
\label{prop:block-system}
Let $u$ be a smooth solution of \eqref{eq:main} on $[0,T]$, $T\le1$,
belonging to $C([0,T];H^m)$ for every $m$, and let
$X(T)=\mathcal E^\pm+\mathcal A^\pm+\mathcal M^\pm+S^\pm_\tau$ be as in
\S\ref{subsec:small-data-proof}, with $X(T)\le\eta_0$.  Put
\begin{equation}
\label{eq:Theta-def}
 \Theta_-:=C_1\bigl(T^{1/2}\mathcal A^-(T)+T\,\mathcal E^-(T)\bigr),
 \qquad
 \Theta_+:=C_1\bigl(\mathcal E^+(T)+T^{1/2}\mathcal A^+(T)
 +T\,\mathcal E^+(T)^2\bigr),
\end{equation}
and let $\gamma=s+1$ in the isotropic case, $\gamma=\ell$ in the
anisotropic case.  There are $C_0,C_\beta$ depending only on $\alpha$
and the fixed regularity gaps, and a kernel $B_\gamma$ with
\begin{equation}
\label{eq:beta-decay}
 0\le B_\gamma(K,L)\le C_\beta\,2^{-\gamma|\log_2(K/L)|},
\end{equation}
such that for every dyadic $K$
\begin{equation}
\label{eq:block-system}
 Y_K^2\ \le\ C_0\,a_K^2\ +\ \Theta_\pm\sum_{L}B_\gamma(K,L)\,Y_L^2 .
\end{equation}
\end{proposition}

\begin{proof}
\emph{The isotropic case, $q=s$, $\gamma=s+1$.}  Write $z_N=N^sP_Nu$,
so that $\|z_N(t)\|_2=y_N(t)$.  Pairing the equation with $z_N$ and
using that the linear part is skew-adjoint,
\begin{equation}
\label{eq:block-energy-identity}
 y_N(t)^2=a_N^2
 -2\int_0^t\bigl\la N^sP_N\bigl(\tfrac12\partial_x(u^2)\bigr),
 z_N\bigr\ra\dd\sigma ,
\end{equation}
and we bound the integrand for each fixed $\sigma$, decomposing $u^2$
by Bony's paraproduct.

\emph{Low--high and high--low.}  Set $v=P_{\ll N}u$. The two low--high terms are
\[
 -\la v\,\partial_xz_N,z_N\ra
 -\la N^s[P_N,v]\partial_xP_{\sim N}u,z_N\ra .
\]
The first term integrates by parts to $\tfrac12\int v_xz_N^2$ and is
bounded by $\|\nabla u\|_{L^\infty}y_N^2$.  If $K_N$ is the convolution kernel of $P_N$, then
\[
 \|[P_N,v]w\|_2
 \le \|\nabla v\|_\infty\|w\|_2
 \int_{\R^2}|z|\,|K_N(z)|\dd z
 \lesssim N^{-1}\|\nabla v\|_\infty\|w\|_2 .
\]
This follows by writing the difference $v(\cdot-z)-v(\cdot)$
under the integral and rescaling $K_N$. Taking
$w=\partial_xP_{\sim N}u$ gives the bound
$C\|\nabla u\|_\infty\sum_{L\sim N}y_L\,y_N$ for the second term.
The high--low term in \eqref{eq:focus-paraproduct}, now
with the isotropic multiplier $N^sP_N$, satisfies
$\|N^sP_N(v_xP_{\sim N}u)\|_2
 \lesssim\|\nabla u\|_\infty\sum_{L\sim N}y_L$.  By $2y_Ly_N\le y_L^2+y_N^2$
these terms are at most
$C\|\nabla u(\sigma)\|_{L^\infty}\sum_L\mathbf 1_{|\log_2(N/L)|\le C}
\,y_L(\sigma)^2$, a kernel for which \eqref{eq:beta-decay} is trivial.

\emph{High--high.}  Here $N_1\sim N_2=:M\gtrsim N$.  Since
$\|N^sP_N\partial_xF\|_2\le CN^{s+1}\|P_NF\|_2$ and, for $M\ge2$,
$\|P_{N_1}u\|_{L^\infty}\le CM^{-1}\|\nabla u\|_{L^\infty}$,
\[
 \begin{aligned}
 \bigl|\la N^sP_N\partial_x(P_{N_1}uP_{N_2}u),z_N\ra\bigr|
 &\le CN^{s+1}\|P_{N_1}u\|_{L^\infty}\|P_{N_2}u\|_{L^2}\,y_N\\
 &\le C\Bigl(\frac NM\Bigr)^{s+1}\|\nabla u\|_{L^\infty}\,y_M\,y_N ,
 \end{aligned}
\]
where the output weight $N^s$ has been kept on $z_N$ and
$\|P_Mu\|_2=M^{-s}y_M$.  The finitely many blocks with $M\lesssim1$ are
instead estimated by Bernstein, $\|P_{N_1}u\|_\infty\le C\|u\|_{H^s}$,
and contribute $C\mathcal E^-y_My_N$ with $M\sim N\lesssim1$.  Applying
$2y_My_N\le y_M^2+y_N^2$ and $\sum_{M\ge N}(N/M)^{s+1}\le C$ puts both
in the form \eqref{eq:block-system} with $\gamma=s+1$.

Insert these bounds into \eqref{eq:block-energy-identity}, use
$\int_0^T\|\nabla u\|_{L^\infty}\dd\sigma\le T^{1/2}\mathcal A^-(T)$ and
$\int_0^T\mathcal E^-\dd\sigma\le T\mathcal E^-(T)$, and only then
bound $y_L(\sigma)\le Y_L$ and take the supremum over $t$ on the left.
This gives \eqref{eq:block-system} with $\Theta_-$.

\emph{The anisotropic case, $q=\ell$, $\gamma=\ell$.}
Write $P_H=P^\rho_H$, $E=\mathcal E^+(T)$,
$y_H^*=\sum_{L\sim H}y_L$, and
$A(t)=\sum_JJ^{1/\alpha}\|P_Ju(t)\|_\infty$.
Then $\int_0^TA(t)\dd t\lesssim\sqrt T\,\mathcal A^+(T)$
and $\|u(t)\|_\infty\lesssim E$.
Choose $B_\ell(H,M)$ supported in $M\gtrsim H$, bounded on
comparable scales and proportional to $(H/M)^\ell$ for $M\gg H$;
finite enlargements preserve \eqref{eq:beta-decay}.
We use \eqref{eq:cancellation-computation} with the spatial weight
equal to one, together with \eqref{eq:long-exact}.

For $H\ge2$ let $v_H=P_{\ll H}u$,
$z_H=H^{\ell}P_Hu$, and $z'_H=H^{\ell}P_{\sim H}u$.  Set
\[
 C_H=-H^{-1}\int\Pi_H(v_H,z'_H)z_H,\qquad
 F_H=y_H^2+C_H.
\]
The Wiener bound gives
\begin{equation}\label{eq:block-cubic-boundary}
 |C_H(t)|\le CEH^{-1}y_H^*y_H
             \le CE\sum_{L\sim H}y_L(t)^2 .
\end{equation}
Since neighboring blocks may be larger than $y_H$, this does not make
$F_H$ comparable to $y_H^2$, so we retain both endpoint corrections.

The exact transverse cancellation leaves, up to fixed coefficients,
\[
 H^{-1}T[v_{yy},z'_x,z],\quad
 H^{-1}T[v_{yy},z',z_x],\quad
 H^{-1}T[v_x,z'_y,z_y],\quad
 H^{-1}T[v_{xy},z',z_y],
\]
where $T[f,g,h]=\int\Pi_H(f,g)h$ and $v=v_H$.
For a low block $J\ll H$, write $(j_x,j_y)$ for the derivative
counts on this block as in \eqref{eq:residual-count}. The bound is
\[
 C(J/H)^{(j_x-1)/\alpha+j_y/2}
       J^{1/\alpha}\|P_Ju\|_\infty\,y_H^*y_H.
\]
The possible pairs are $(0,2),(1,0),(1,1)$.
Their exponents are nonnegative for $\alpha\ge1$.
Sum the low blocks first to obtain $CA(t)y_H^*y_H$.
The transport, the other Taylor terms, and the longitudinal
cancellation have the same bound: they either carry $\partial_xv$,
or have the already displayed admissible $(0,2)$ pattern.
In the longitudinal identity, the factor $H$ from the phase
difference cancels the prefactor $H^{-1}$, leaving a low
$\partial_xv$ and a uniformly bounded Wiener multiplier.

For balanced and high--high quadratic terms, $M\gtrsim H$ and
the output derivative costs $H^{1/\alpha}$.
Write $A_M(t)=M^{1/\alpha}\|P_Mu(t)\|_\infty$, with finite
enlargements understood.  Their bound at output $H$ is
\begin{equation}\label{eq:block-aniso-hh}
 C y_H\sum_{M\gtrsim H}
       (H/M)^{\ell+1/\alpha}A_M(t)y_M^*
 \le CA(t)y_H\sum_{M\gtrsim H}
       (H/M)^{\ell+1/\alpha}y_M^* .
\end{equation}
This retains the output weight $H^\ell$ throughout.

It remains to localize all three quartic contributions.
Define $d_H(t)=H^\ell\|P_H(u^2)(t)\|_2$.
Bony's decomposition, the uniform $L^\infty$ bounds for the
projections, and $\|u\|_\infty\le CE$ give
\begin{equation}\label{eq:block-product}
 d_H(t)\le CE\sum_{M\gtrsim H}(H/M)^\ell y_M^*(t).
\end{equation}
For low--high terms only $M\sim H$ occurs and the low factor
has $L^\infty$ norm at most $CE$.
For high--high terms put one input in $L^\infty$ and one in
$L^2$, giving $CE(H/M)^\ell y_M^*$.
These are all possible paraproduct configurations.

For the nonlinearity in the low slot of $C_H$, the low-frequency
Bernstein bound gives
\[
 H^{-1}\|P_{\ll H}\partial_x(u^2)\|_\infty y_H^*y_H
 \le CH^{1/\alpha-1}E^2y_H^*y_H
 \le CE^2y_H^*y_H.
\]
For the two high slots it gives, respectively,
\[
 CEH^{1/\alpha-1}d_H^*y_H,\qquad
 CEH^{1/\alpha-1}y_H^*d_H .
\]
Here $H^{1/\alpha-1}\le1$ includes $\alpha=1$.
Insert \eqref{eq:block-product} and use weighted
Cauchy--Schwarz or $2ab\le a^2+b^2$.
Together with \eqref{eq:block-aniso-hh}, the result is
\begin{equation}\label{eq:block-modified-differential}
 |F'_H(t)|\le C(A(t)+E^2)
                   \sum_M B_\ell(H,M)y_M(t)^2 .
\end{equation}
All sums here are at a fixed time.

Use $y_H(t)^2=a_H^2+C_H(0)-C_H(t)+\int_0^tF'_H$.
Bound the two endpoints by \eqref{eq:block-cubic-boundary}, taking
$a_L\le Y_L$ at the initial endpoint; then integrate
\eqref{eq:block-modified-differential} and take the supremum in time.
This proves \eqref{eq:block-system} for $H\ge2$.
For $H=1$ use the ordinary projected energy: bounded-frequency
low--high terms cost $A(t)$, and high--high terms have the decay
in \eqref{eq:block-aniso-hh}.  Thus the same inequality holds for the
inhomogeneous low block without a cubic correction.
\end{proof}

\subsection{Convergence in the data norm and continuity of the flow}

Fix a ball of initial data and use the same $\lambda$ from
\eqref{eq:lambda-choice} throughout. All blocks and envelopes
in what follows refer to the scaled solutions. Since the initial truncations
commute with the blocks and have symbols of modulus at most one, their
initial block amplitudes are bounded by the amplitudes $a_K$ of the
full scaled datum.  Fix a dyadic $L_0$ with $a_{L_0}>0$, so that
$c_K\ge c\,2^{-\delta|\log_2(K/L_0)|}$ by
\eqref{eq:frequency-envelope}.  For the approximating solutions $u_n$
of \S\ref{subsec:construction-proof} the quantity $\sup_KY_K^2/c_K^2$
is then finite for each fixed $n$.  Indeed, $u_n\in C([0,T];H^m)$ for
every $m$.  In the isotropic case
$Y_K\le K^{q-m}\sup_t\|u_n\|_{H^m}$, so $m>q+\delta$ suffices.  The
anisotropic case requires more care: on the annulus $\rho_\alpha\sim H$
the isotropic frequency is only $|\zeta|\gtrsim H^{1/2}$, so $H^m$
regularity gives $Y_H\le CH^{\ell-m/2}\sup_t\|u_n\|_{H^m}$, and one needs
\begin{equation}
\label{eq:envelope-finiteness}
 m>2(\ell+\delta).
\end{equation}
With that choice $Y_K/c_K\to0$ as $K\to\infty$.  This uses persistence
of high regularity for each fixed approximation, not band limitation of
$u_n$, which the nonlinear evolution does not preserve.

Now divide \eqref{eq:block-system} by $c_K^2$, use $a_K\le c_K$ and
$c_L^2/c_K^2\le2^{2\delta|\log_2(K/L)|}$, and choose
\begin{equation}
\label{eq:delta-gamma}
 2\delta<\gamma
\end{equation}
so that the kernel $2^{(2\delta-\gamma)|\log_2(K/L)|}$ is summable.
Then
\[
 \frac{Y_K^2}{c_K^2}\le C_0+C'\Theta_\pm\,\sup_L\frac{Y_L^2}{c_L^2},
\]
and the supremum on the right is finite by the previous paragraph, so
that once the scaling reduction of \S\ref{subsec:large-data-proof} has
made $C'\Theta_\pm\le\tfrac12$,
\begin{equation}
\label{eq:envelope-propagation}
 \sup_{t\in[0,T]}K^q\|P_Ku_n(t)\|_2\le 2C\,c_K
 \qquad\text{for every dyadic }K,
\end{equation}
with $C$ independent of $K$ and of $n$.

Under \eqref{eq:envelope-propagation}, the tail estimate
\[
 \sup_t\sum_{K\ge K_1}K^{2q}\|P_Ku_n(t)\|_2^2
 \le4C^2\sum_{K\ge K_1}c_K^2\longrightarrow0
\]
is uniform in $n$.  Together with convergence at lower regularity, it
gives convergence in the full energy norm.

It remains to prove continuous dependence. Let $v_{0,n}\to u_0$
in the data norm and write $c_{K,n}$ for the envelope of $v_{0,n}$.
The sequence of data together with its limit is compact, so the
tails of its Littlewood--Paley sums tend to zero uniformly. The
same holds for the envelopes. Indeed, splitting the sum in
\eqref{eq:frequency-envelope} at $L=K_1^{1/2}$ gives
\[
 \sum_{K\ge K_1}c_{K,n}^2
 \lesssim_\delta
 \sum_{L\ge K_1^{1/2}}a_{L,n}^2+
 K_1^{-\delta}\sum_L a_{L,n}^2,
 \qquad a_{L,n}=L^q\|P_Lv_{0,n}\|_2.
\]
Both terms tend to zero uniformly in $n$. The bound
\eqref{eq:envelope-propagation} passes to each solution by
$C_TL^2$ convergence on each fixed block. Thus the tails of the
solutions are uniformly small as well. On the finitely many
remaining blocks the difference estimate \eqref{eq:difference},
justified for the limiting solutions as in
Section~\ref{subsec:uniqueness-proof}, gives convergence. This is
the Bona--Smith argument \cite{BonaSmith1975}, with the comparison
provided by Proposition~\ref{prop:block-system}.

Undoing the fixed dilation preserves convergence in either data
space. In the focusing case the gradient condition follows by
scaling. For the defocusing case each high annulus meets a bounded
number of rescaled annuli for fixed $\lambda$. The localized
multiplier ratios have integrable kernels and the low frequency
range involves only finitely many blocks. Thus the sum in
\eqref{eq:def-class} remains finite. This completes the proof
of Theorem~\ref{thm:main}.

\ack{%
\begingroup
\let\section\subsection
\section*{Declaration of generative AI and AI-assisted technologies
in the manuscript preparation process}

The author used Claude (Anthropic) and ChatGPT (OpenAI)
for language revision, bibliographic checks, preparation of the
\LaTeX{} source and assistance with the Lean~4 and Python code.
Codex (OpenAI) helped reorganize the exposition, check calculations
in the linear estimates, and write the
plotting code for Figure~\ref{fig:regularity}.

Claude and ChatGPT also assisted in developing and checking
the Wiener algebra estimates near $\xi=0$ in
Lemmas~\ref{lem:wiener} and~\ref{lem:wiener-phase}, the kernel
bounds \eqref{eq:whole-decay}--\eqref{eq:whole-max} in
Lemma~\ref{lem:whole-shell}, the wave packet construction
\eqref{eq:packet-box} and the lower bound \eqref{eq:ray-lower}
in Proposition~\ref{prop:packet}, and the summation over frequencies
leading to \eqref{eq:summed-majorant} in the proof of
Corollary~\ref{cor:full-maximal}.
Those tools also helped determine
the range of the smoothing index $\tau$ in
\eqref{eq:tau-constraints}, which yields the threshold
$s>2-3\alpha/4$ in Theorem~\ref{thm:main}\textup{(i)}.

The author checked each of these arguments line by line and
consulted every cited source. The author has reviewed and edited
the manuscript, approves the final version and takes full
responsibility for its content.
\endgroup
}

\funding{The author received no specific funding for this work.}

\section*{Conflict of interest}
The author declares no competing interests.

\data{No experimental or observational data were generated or analyzed in this
work. The curves in Figure~\ref{fig:regularity} are given by
\eqref{eq:zk-answer} and \eqref{eq:rq}.

A companion Lean~4 project is publicly available at
\url{https://github.com/ailtoncnascimento/dgbozk-lean}, branch
\nolinkurl{main}, at commit\\
\texttt{366919a76e40afd2929f416cfdbf4df59ecf3162}.
It is pinned to Lean~4.22.0 and to Mathlib revision\\
\texttt{79e94a093aff4a60fb1b1f92d9681e407124c2ca}.

The estimates of this paper formalized there are the Wiener
algebra bounds stated in Lemmas~\ref{lem:wiener}
and~\ref{lem:wiener-phase}, which are proved from Mathlib without
additional hypotheses. The project also contains elementary algebraic
checks, among them the identities for the Hessian and the fold and the
polynomial calculation in Lemma~\ref{lem:trilinear}. The
\href{https://github.com/ailtoncnascimento/dgbozk-lean/actions/runs/36460302130}{verification log}
records the build at the cited commit.

Theorems~\ref{thm:intro-maximal} and~\ref{thm:main} and
Corollary~\ref{cor:full-maximal} are not formalized. Apart from the two
lemmas above, neither are the estimates used in their proofs. In
particular, the threshold in Theorem~\ref{thm:main}\textup{(i)} rests
only on the proof given here. The project was written for an earlier
version of this paper, and the parameter calculations it contains for
the focusing sign refer to that version.}

\end{document}